\documentclass[10pt]{amsart} 
\usepackage[a4paper, bottom = 3cm, top= 2.5cm, left= 2.1 cm, right= 2.1 cm]{geometry}
\usepackage[T1]{fontenc}
\usepackage{graphicx}
\usepackage{indentfirst,csquotes} 
\usepackage{amssymb,amsthm,amsmath}
\usepackage{hyperref} 
\usepackage[nameinlink]{cleveref}
\usepackage{xcolor,paralist,titlesec,fancyhdr,etoolbox} 
\newtheorem{theorem}{Theorem}[section]
\newtheorem{definition}[theorem]{Definition}

\newtheorem{lemma}[theorem]{Lemma}
\newtheorem{proposition}[theorem]{Proposition}
\newtheorem{corollary}[theorem]{Corollary}
\newtheorem{remark}[theorem]{Remark}

\numberwithin{equation}{section}
\usepackage{mathrsfs}
\usepackage{mathtools}
\usepackage{empheq}
\newcommand{\R}{\mathbb{R}}
\newcommand{\Rd}{\mathbb{R}^d}
\newcommand{\di}[1]{\mathrm{d}\mathrm{#1}}
\newcommand\X{\mathbf{X}}
\newcommand\Y{\mathbf{Y}}
\newcommand\Xm{\mathcal{X}}
\newcommand\XA{\widetilde{\mathbf{X}}}
\newcommand{\A}{\mathcal{A}}
\newcommand{\At}{\mathcal{A}_{\tau}}
\newcommand{\Ao}{\mathcal{A}_{0}}
\newcommand{\ol}{\mathcal{L}}
\newcommand{\olt}{\mathcal{L}_{\tau}}
\newcommand{\Bt}{\mathcal{B}_{\tau}}
\newcommand{\Bo}{\mathcal{B}_{0}}
\newcommand{\smallbullet}{\vbox{\hbox{\scalebox{0.7}{$\mathbin{\bullet}$\ }}}}
\newcommand{\smallbulletII}{\vcenter{\hbox{\scalebox{0.45}{$\mathbin{\bullet}$\ }}}}
\newcommand{\smallsquare}{\vbox{\hbox{\scalebox{0.5}{$\mathbin{\blacksquare}$\, }}}} 
\usepackage{scrextend} 
\usepackage{enumitem}
\newlist{theoremnum}{enumerate}{1} 
\setlist[theoremnum]{label=\textbf{\emph{(\alph*)}},left=0cm,itemsep=0.1cm, topsep=0.2cm,ref=\thetheorem(\alph*),wide,labelindent=0pt}
\crefalias{theoremnumi}{theorem} 
\newlist{lemmanum}{enumerate}{1} 
\setlist[lemmanum]{label=\textbf{\emph{(\alph*)}},left=0.1cm,itemsep=0.1cm, topsep=0.2cm,ref=\thelemma(\alph*),wide,labelindent=0pt} 
\crefalias{lemmanumi}{lemma} 
\newlist{corollarynum}{enumerate}{1}
\setlist[corollarynum]{label=\textbf{\emph{(\alph*)}},left=0cm,itemsep=0.25cm, topsep=0.2cm,ref=\thecorollary(\alph*),wide,labelindent=0pt}
\crefalias{corollarynumi}{corollary} 
\newlist{propositionnum}{enumerate}{1} 
\setlist[propositionnum]{label=\textbf{\emph{(\alph*)}},left=1pt,itemsep=0.1cm, topsep=0.2cm,ref=\theproposition(\alph*),wide,labelindent=0pt}
\crefalias{propositionnumi}{proposition}
\numberwithin{equation}{section}
\usepackage{xfrac}
\hypersetup{
    colorlinks=true,
    linkcolor=blue,
    filecolor=magenta,      
    urlcolor=blue,
    citecolor=green!30!black,
    pdftitle={On the parabolic-elliptic limit of the parabolic-parabolic Fractional Keller-Segel system},
    pdfauthor={Andrade, Crystianne L. De, and Planas, Gabriela},
    pdfsubject={},
    pdfkeywords={Keller-Segel model, fractional Laplacian, nonlinear parabolic-parabolic system, parabolic-elliptic limit, global well-posedness,  mild solutions, anomalous diffusion.}
}
\usepackage[sorting=nyt,  
    autocite=inline, 
    labelnumber=true,
    style = numeric-comp, 
    natbib=true,		    
    backend=biber,		    
    sortcites=true,		    
    maxbibnames=99,
    maxcitenames=1,
    uniquename=init,
    uniquelist=false,
    giveninits=true,  
    useprefix=true,    
    isbn=false,
    url=false,
    abbreviate=true,
    doi=true]{biblatex}
\usepackage{changepage}
\RequirePackage{xspace}
\newcommand{\ie}{i.\,e.,\xspace}
\usepackage{comment}
\titleformat{\section}{\normalfont\bfseries}{\thesection}{0.2cm}{} 
\titleformat{\subsection}{\normalfont\bfseries}{\thesubsection}{0.2cm}{}
\titleformat{\paragraph}[runin]{\normalfont\bfseries}{\theparagraph}{1em}{}
\titlespacing*{\paragraph}{0pt}{8pt plus 1ex minus .2ex}{4pt} 
\let\origmaketitle\maketitle
\def\maketitle{
  \begingroup
  \let\MakeUppercase\relax 
  \origmaketitle
  \endgroup
}

\begin{document}
\thispagestyle{empty}
\title{On the parabolic-elliptic limit of the parabolic-parabolic Fractional Keller-Segel system} 
\author{Crystianne L. de Andrade$^1$}
\address{Departamento de Matemática, Universidade Estadual de Campinas, Brazil.} 
\email{c264386@dac.unicamp.br}
\author{Gabriela Planas$^2$}
\address{Departamento de Matemática, Universidade Estadual de Campinas, Brazil.}
\email{gplanas@unicamp.br}
{\let\thefootnote\relax
\footnotemark 
\footnotetext{$^{1,2}$ Departamento de Matemática, Universidade Estadual de Campinas, Brazil.}
\footnotemark 
\footnotetext{$^1$\href{mailto:c264386@dac.unicamp.br}{c264386@dac.unicamp.br}}
\footnotemark 
\footnotetext{$^2$\href{mailto:gplanas@unicamp.br}{gplanas@unicamp.br}}
}
\date{\today}

\begin{abstract}
We consider the fractional Keller-Segel system in $\Rd$ for $d \geq 2$, in its parabolic-parabolic and parabolic-elliptic forms. 
These models generalize the classical one by replacing the Laplace operator with the fractional Laplacian $\Lambda^\alpha = (-\Delta)^{\alpha/2}$, $\alpha \in (1,2]$, in both cell and chemical diffusion, to account for superdiffusion, $\alpha<2$, where particle/cell diffusion exhibits a nonlocal character. 
This generalization introduces significant technical challenges, which we address by constructing a common scaling-critical Banach framework adapted to the fractional diffusion.  
Within this framework, and under a suitable smallness condition on the initial data, we first establish global well-posedness of mild solutions to both systems.  
We then justify the parabolic-elliptic limit by showing that the cell density solutions of the fractional parabolic-parabolic system converge to those of the fractional parabolic-elliptic model as a relaxation parameter tends to zero. 
When $d\neq\alpha$, we further characterize the chemical initial layer generated by the incompatibility between the prescribed initial chemical gradient and the elliptic response associated with the initial cell density. 
We establish convergence of the chemical gradients in a family of interpolated scaling-critical spaces that suppress the fast initial-layer contribution.
Moreover, we show that, after subtracting the corresponding fast-time profile, the chemical-gradient discrepancy converges to zero in a functional critical space with a pure spatial weight control sensitive to the initial layer.  
In particular, for compatible initial data, the initial-layer profile vanishes, and the chemical gradients converge in the full critical space.
These results extend the singular-limit theory to arbitrary dimensions and a fractional-diffusion setting and clarify the role of incompatible chemical initial data in the fast-signal diffusion limit.
\end{abstract} 
\maketitle
\vspace{0.35cm} 

\vspace{0.35cm} 

\section{Introduction} 

The Keller-Segel model, introduced in \cite{Keller1970Initiation}, provides a canonical mathematical framework for studying chemotaxis -- the directed motion of cells or organisms in response to a chemical signal, known as a chemoattractant. This process is fundamental to numerous biological phenomena.  

The model couples the cell density $u=u(x,t)$ with the concentration $\varphi=\varphi(x,t)$ of a chemoattractant through a system of partial differential equations that combines classical Brownian diffusion with an advective chemotactic drift. It describes two main mechanisms: (1) cell movement, driven by random diffusion and directed advection toward regions of higher chemical concentration; (2) chemoattractant dynamics, including secretion by cells, diffusion in the environment,  and degradation proportional to the local concentration \citep{KS-Review-2020, Bournaveas-2010-one-dimensional-fractional, book-base, PDE-Models}.  The interplay between diffusion and chemotactic aggregation gives rise to a rich mathematical structure and leads to fundamental questions concerning global existence, regularity, finite-time blow-up, and long-time behavior; see \citep{Childress,KS-Review-2020,Horstmann03from1970,book-base} and the references therein.

In several biological settings, however, the motion of cells or organisms may exhibit nonlocal or long-range features that are not adequately described by classical diffusion.
In environments where resources such as chemoattractants, food, or other targets are sparse or rare, the movement patterns of cells or organisms are often consistent with a Lévy process, an efficient search strategy characterized by a non-negligible probability of long runs.
In this context, cells or organisms persist in a single direction of motion for longer periods than in standard random walks, leading to superdiffusive spreading.  
To describe these nonlocal diffusion processes mathematically, fractional differential operators in space are employed \citep{Escudero-2006-Fractional-model, Estrada-Rodriguez-2018, Guo-2015-Partial-Differential-Equations}. 
In Keller-Segel models, this is achieved by replacing the classical Laplacian with the fractional Laplacian $\Lambda^{\alpha}=(-\Delta)^{\alpha/2}$, with $\alpha\in(1,2]$, where $\alpha=2$ recovers the classical Keller-Segel model. Motivated by this formulation, we study the following fractional Keller-Segel systems in $\Rd$, $d\geq2$
\begin{equation}
    \tag{PP}
    \label{eq:parabolic-parabolic}
    \left\{\begin{aligned}
    &\partial_{t} u =- \Lambda^{\alpha} u-\nabla \cdot \left(u \nabla \varphi\right)  & x \in \Rd,  & \quad t>0, \\
    &\tau \partial_{t} \varphi =- \Lambda^{\alpha} \varphi+ u -\lambda \varphi  \qquad & x \in \Rd,  & \quad t>0, \\
    & u(t=0)=u_0, \quad   \varphi(t=0)= \varphi_{0}    \qquad & x \in \Rd, & \, 
    \end{aligned}\right.
\end{equation}
Here all physical constants have been normalized, leaving the dimensionless quantities $\tau>0$, the relaxation parameter, and $\lambda\geq0$, representing the damping rate.
In this work, we restrict our analysis to the case $\lambda = 0$,  since the additional term $-\lambda \varphi$, which models the degradation of the chemoattractant, has a regularizing effect.   
In particular, the presence of this term in the equation can prevent blow-up in the parabolic-elliptic system even for large initial data; for related results in the classical case, see \citep{PDE-Models, Bournaveas-2010-one-dimensional-fractional,Biler-fractional-2017}.  
The inverse relaxation parameter $\tau^{-1}$ stands for the relative speed of chemical diffusion, which means that, for a sufficiently small parameter $0<\tau \ll 1$, the chemical field evolves on a faster time scale than the species dynamics. 

The parabolic-elliptic version of this model arises under the assumption that the production and diffusion of the chemical signal occur on time scales much shorter (on faster time scales)  than those associated with the cell dynamics.  
As pointed out by \citet{Biler-On-parabolic-elliptic-limit-doubly-parabolic}, this reduction reflects the instantaneous response of the chemical concentration to the cell density, in contrast with the time-dependent response in the parabolic-parabolic system. 
Formally letting $\tau$ tend to zero in \eqref{eq:parabolic-parabolic} yields the parabolic-elliptic formulation 
\begin{equation}
    \tag{PE} 
    \label{eq:parabolic-elliptic}
    \left\{\begin{aligned}
    &\partial_{t} u =- \Lambda^{\alpha} u- \nabla \cdot \left(u \nabla \varphi\right)  & x \in \Rd,  & \quad t>0, \\
    & \Lambda^{\alpha} \varphi= u -\lambda \varphi  \qquad & x \in \Rd,  & \quad t>0, \\
    & u(t=0)=u_0   \qquad & x \in \Rd. & \, 
    \end{aligned}\right.
\end{equation}

A central issue in the analysis of these formulations is to understand how solutions of the parabolic-parabolic system behave as $\tau \to 0$, and whether they converge, in the fast-signal diffusion regime, to solutions of the corresponding parabolic-elliptic problem. 
This question is motivated by the fact that the parabolic-elliptic model often serves as a guide for analyzing the more complex parabolic-parabolic system. Establishing their convergence ensures that the solutions of both systems share some similar properties, enabling one to develop strategies for deriving properties of the full model \cite{Small-data-parabolic-parabolic-and-parabolic-elliptic,The-fast-signal-diffusion-limit}.

For classical diffusion, the parabolic-elliptic limit has been studied in several functional settings; see, for instance, \citep{Stability-property-of-the-two-dimensional, Kurokiba-Singular-limit-I, Kurokiba-Singular-limit-II, Biler-On-parabolic-elliptic-limit-doubly-parabolic, Maximal-regularity-and-a-singular-limit-problem-I, Maximal-regularity-and-a-singular-limit-problem-II,Small-data-parabolic-parabolic-and-parabolic-elliptic}. 
Of particular relevance to the present work is \citet*{Biler-On-parabolic-elliptic-limit-doubly-parabolic}, who considered the two-dimensional system with $\varphi_0\equiv0$ and established global existence for small data together with convergence of the parabolic-parabolic cell density to its parabolic-elliptic counterpart as $\tau \to 0$ in a scaling-critical space-time framework. 
%
The influence of the initial chemical data on the singular limit has also been studied in scaling-critical settings.  
\citet*{Kurokiba-Singular-limit-I,Kurokiba-Singular-limit-II} 
considered nontrivial initial chemical data and established strong convergence in scaling-critical Lebesgue-Bochner spaces, analyzing the appearance of an initial layer generated by the mismatch between the prescribed initial chemical data and the corresponding elliptic equilibrium, $\nabla\varphi_0\neq\nabla(\Delta^{-1})u_0$, in both higher-dimensional and two-dimensional settings. 
The critical two-dimensional endpoint was further treated through $BMO$-based maximal regularity in \cite{Maximal-regularity-and-a-singular-limit-problem-I}. 
\citet*{Maximal-regularity-and-a-singular-limit-problem-II} 
subsequently extended this analysis to uniformly local Lebesgue and Morrey-type spaces. 

In the presence of fractional diffusion, the corresponding singular-limit theory is considerably less developed. 
The nonlocality of the fractional diffusion operator and the algebraic decay of its heat kernel make the analysis of systems with this anomalous diffusion particularly challenging.  
While the classical heat kernel exhibits exponential (Gaussian) spatial decay, the fractional heat kernel exhibits algebraic (power-law) spatial decay, which requires estimates that differ from those available for the Gaussian heat flow and affect both the well-posedness analysis and the singular-limit argument.
In particular, these weaker dissipative properties make the competition between diffusion and chemotactic aggregation more delicate in the fractional Keller-Segel system,  which may render the system more susceptible to blow-up than in the classical model \citep{Escudero-2006-Fractional-model,Jan-2017}.
To the best of our knowledge, the first singular-limit result for a fractional Keller-Segel system was obtained by \citet{Small-data-parabolic-parabolic-and-parabolic-elliptic}.
He considered the case with $\varphi_0\equiv0$ in $\Rd$, $d\geq1$, and established global existence for small data in critical Morrey spaces and the convergence of the parabolic-parabolic cell density to the corresponding parabolic-elliptic solution. 
More recently, \citet*{stability-2025} studied the fractional singular-limit problem in $\Rd$, $d\geq1$, in a Fourier-based, scale-invariant pseudomeasure framework.   

\paragraph{Main contribution. }
In the present paper, we establish, under a smallness assumption on the initial data, global well-posedness of both systems \eqref{eq:parabolic-parabolic} and \eqref{eq:parabolic-elliptic} in a common scaling-critical Banach framework and then justify the parabolic-elliptic limit.
Our approach requires suitable refinements of classical analytical tools, including semigroup methods, fractional heat-kernel estimates, and weighted convolution estimates, in order to accommodate the nonlocal diffusion of both the cell density and the chemical concentration.
It extends aspects of the physical-space strategy used by \citet*{Biler-On-parabolic-elliptic-limit-doubly-parabolic} to arbitrary dimensions  $d\geq2$ and fractional diffusion exponents.  In particular, at the level of the cell-density convergence for the classical case on $d=2$, we recover their findings. 

We develop a scaling-critical space-time topology, formulated in the physical variables, that provides explicit pointwise control of the spatial and temporal behavior of both the cell density and the chemical gradient. This functional framework depends naturally on the fractional exponent $\alpha$, and covers the classical case $\alpha=2$ as well as the fractional range $\alpha\in(1,2)$ in arbitrary dimension $d\geq2$, with a logarithmic modification in the exceptional classical planar case $d=\alpha=2$.  

Within this framework, we prove convergence not only of the cell densities in the critical solution space but also, when $d\neq\alpha$, of the corresponding chemical gradients in a family of interpolated scaling-critical spaces. In both cases, the analysis yields explicit algebraic convergence rates.  
We emphasize that the convergence of the chemical gradients is an independent conclusion and does not follow directly from convergence of the cell densities, since the parabolic and elliptic representations of the chemical field involve different temporal and spatial structures. 
Note that the parabolic chemical gradient formulation contains both a fast initial contribution and a time-dependent response operator, whereas the elliptic chemical field is determined instantaneously by the density.  
The proof therefore requires the analysis of the convergence of the parabolic chemical-response operator and of the contribution produced by the initial chemical datum to the elliptic chemical-response.

A further key feature of our analysis is that, in contrast to \cite{Biler-On-parabolic-elliptic-limit-doubly-parabolic,Stability-property-of-the-two-dimensional,Small-data-parabolic-parabolic-and-parabolic-elliptic}, we allow for nontrivial initial chemical gradients, i.e., $\nabla \varphi_0 \neq 0$. 
Moreover, we do not impose the compatibility condition between the prescribed initial chemical gradient and the elliptic response associated with the initial cell density,  \ie we do not require $\nabla\varphi_0=\nabla\Lambda^{-\alpha}u_0$.
This presents a substantial analytical challenge, since the absence of this compatibility condition generates an initial layer evolving on the fast time scale $t=O(\tau)$ that could destabilize the singular limit.  
This phenomenon is particularly delicate in the pointwise weighted critical topology considered here. 
Indeed, this topology permits exact scaling-critical algebraic tails for which the fractional heat semigroup is bounded but, in general, not strongly stable in the spatial endpoint norm.  
Consequently, the initial layer remains visible at the critical spatial level,  which creates an obstruction to convergence at the spatial endpoint of the critical topology.

To deal with this difficulty, we first build, for the chemical gradient, a family of interpolated norm that balances temporal and spatial weights so that the initial layer becomes negligible in the convergence norm. 
These spaces remain scaling-critical topologies, but their positive temporal weight makes them insensitive, in the singular limit, to discrepancies concentrated on the fast initial time scale (discrepancies concentrated near $t=0$).  
Consequently, under the appropriate smallness assumptions on the initial density $u_0$, the limiting chemical gradient in these interpolated topologies is independent of the admissible initial chemical data. 

Moreover, we go beyond convergence in the interpolated spaces and provide a precise characterization of the chemical initial layer.  
More specifically, we show that the discrepancy between the parabolic-parabolic and parabolic-elliptic chemical gradients can be decomposed into an explicit fast-time profile generated by the incompatibility of the initial chemical data and a remainder that vanishes in the full critical space as $\tau \to 0$. 
So, in contrast to \cite{Kurokiba-Singular-limit-I,Kurokiba-Singular-limit-II,Maximal-regularity-and-a-singular-limit-problem-I}, rather than proving chemical convergence away from the initial time, we identify and characterize the structure profile of the initial layer that forms due to incompatibility of the initial chemical gradient. 
In particular, when the compatibility condition $\nabla\varphi_0=\nabla\Lambda^{-\alpha}u_0$ holds, the initial-layer profile disappears, and the chemical gradients converge in the full critical space. 
Conversely, for general incompatible data, the endpoint topology detects the nonvanishing fast profile, explaining why convergence in the pure spatial critical weight control cannot in general hold without subtracting the initial layer.
The interpolated convergence and the endpoint initial-layer characterization provide complementary descriptions of the same singular-limit mechanism.

Taken together, our results provide a unified description of the classical and fractional parabolic-elliptic limit, including global well-posedness, quantitative convergence estimates that make explicit the dependence on the relaxation parameter, and the mechanism by which incompatible initial chemical data affect the chemical dynamics. 
We show that this limit remains valid under anomalous diffusion and in the presence of nontrivial, potentially incompatible, initial chemical data, within a scaling-critical physical-space framework that retains the space-time structure of both components of the system. 
Our approach complements the critical-space theory developed by \citet*{Kurokiba-Singular-limit-I,Kurokiba-Singular-limit-II,Maximal-regularity-and-a-singular-limit-problem-I} by extending the analysis to fractional diffusion and by providing a comprehensive description of the effect of the generated initial layer in a pointwise weighted critical setting. 
In this framework, the convergence in the interpolated critical topologies and the endpoint asymptotic characterization of the initial layer describe two complementary aspects of the same singular-limit mechanism. These results extend the existing singular-limit theory, which was previously confined to more restrictive settings, and offer new insights into the interplay between nonlocal diffusion, chemotactic aggregation, and the dynamics generated by incompatible initial chemical data. 
 
\paragraph{Outline of the paper.}  
In \Cref{sec:Main-results}, we introduce the specific type of solution under study and present our main results: \Cref{Theorem1} provides global well-posedness for systems \eqref{eq:parabolic-elliptic} and \eqref{eq:parabolic-parabolic}, while \Cref{Theorem2} provides the parabolic-elliptic limit. 
In \Cref{sec:Preliminaries}, we outline the overall approach to proving the existence of solutions and collect the necessary analytical tools, including results on fractional heat kernels, Lorentz spaces, and the functional framework necessary to establish our main results.  
\Cref{sec:Existence} is devoted to the proof of global existence and uniqueness. In  \Cref{sec:Properties-Solutions}, we present various properties of the constructed solutions.  
In \Cref{sec:Stability}, we analyze the parabolic-elliptic limit as the relaxation parameter tends to zero.  
Moreover, we discuss strengthening this convergence result by establishing it in stronger topologies.   

\section{Main Results} \label{sec:Main-results}

In this section, we specify the notion of mild solutions, introduce the functional framework used throughout the paper, and state our main results on global well-posedness and the parabolic-elliptic limit.
\paragraph{Notation.}
The symbol $C$ denotes a generic positive constant whose value may change from line to line. Unless explicitly stated otherwise, such constants are independent of $u$,  of the variables $x$ and $t$, and of the relaxation parameter $\tau$. To emphasize the dependence of a constant on a given parameter “$*$”, we write $C = C(*)$. \medskip

\paragraph{Mild solution to the Keller-Segel system.}
We rewrite systems  \eqref{eq:parabolic-parabolic} and \eqref{eq:parabolic-elliptic} in integral form using the Duhamel formula.
For this purpose, we define, via the inverse Fourier transform, the kernels $K_t^\alpha$ and $\Phi_\alpha$, which are the fundamental solutions of the fractional heat equation and the fractional Laplacian, respectively: 
\begin{equation}
    \label{Definition-kernel}
     K^{\alpha}_{t}(x)=\mathscr{F}^{-1}\!\left(\mathrm{e}^{-t(2\pi|\xi|)^{\alpha}}\right) \qquad \text{ and } \qquad \Phi_\alpha (x)=\mathscr{F}^{-1}\!\left((2\pi|\xi|)^{-\alpha}\right), 
\end{equation}
where the latter representation holds for $d>\alpha$. In the exceptional case $d=\alpha=2$, we take $\Phi_2(x)=-\frac{1}{2\pi}\log|x|$.

While $K^{\alpha}_t$ lacks a simple closed form unless $\alpha = 2$, $\Phi_\alpha$ is explicit. In particular, its gradient admits the following representation, valid throughout the parameter  range under consideration: 
\begin{equation}
    \label{Definition-kernel-nabla-Phi_alpha}
    \nabla \Phi_\alpha (x)=-\frac{ \Gamma\left((d-\alpha+2) / 2\right)}{\pi^{d / 2} 2^{\alpha-1}\Gamma\left(\alpha/2\right)} \frac{x}{|x|^{d-\alpha+2}}. 
\end{equation}

From these kernels, we define the linear operator acting on the cell density $u$.
\begin{definition}[\textbf{Chemical-response operators $\boldsymbol{\Bt}$}] \label[definition]{Definition-Bt-B0}
For $\tau \geq 0$, we define the linear operator $\mathcal{B}_\tau$  by 
\begin{equation*}
    \Bt(u)(x, t)\coloneqq
    \int_{0}^{t} \frac{1}{\tau} \left(\nabla K^{\alpha}_{\frac{t-s}{\tau}}* u\right)(x, s) \di{s}, \quad \tau>0,
\end{equation*}
with the convention  
\begin{equation*}
    \Bo(u)(x, t)\coloneqq \left(\nabla \Phi_\alpha*u\right)(x, t), \quad \tau=0.
\end{equation*}    
\end{definition}

Now, we can define mild solutions to \eqref{eq:parabolic-parabolic} and \eqref{eq:parabolic-elliptic} as:  
\begin{enumerate}[label=\textbf{(\alph*)},left=-0.15cm, topsep=0.15cm,wide,labelindent=0pt]
    \item For initial datum $u_0$, a pair $(u, \nabla  \varphi)$ is a mild solution to the parabolic-elliptic system \eqref{eq:parabolic-elliptic} if it satisfies 
    \begin{subequations}
        \label{eq:Mild-solution-elliptic}
        \begin{empheq}[left={\empheqlbrace}]{alignat = 2}
            &u(x, t) = (K^{\alpha}_t * u_0)(x)-\int_0^t [\nabla K^{\alpha}_{t-s} * (u \nabla \varphi)](x,s)\, \di{s}, \label{eq:Mild-solution-elliptic-u} \\[0.5ex] 
            &\nabla \varphi(x, t) = \Bo(u)(x, t).
            \label{eq:Mild-solution-elliptic-phi}
        \end{empheq}
    \end{subequations}
    \item Let $\tau \in (0, \infty)$. For initial data $(u_0, \nabla \varphi_0)$, a pair $(u, \nabla  \varphi)$ is a  mild solution of the parabolic-parabolic system \eqref{eq:parabolic-parabolic} if it satisfies the following system of integral equations 
    \begin{subequations}
        \label{eq:Mild-solution-parabolic}
        \begin{empheq}[left={\empheqlbrace}]{alignat = 2}
            &u(x, t) = (K_t^{\alpha} * u_0)(x)
            -   \int_0^t [\nabla K^{\alpha}_{t-s} * (u \nabla \varphi)](x,s)\, \di{s}, \label{eq:Mild-solution-parabolic-u} \\[0.5ex] 
            &\nabla \varphi(x, t) = (K^{\alpha}_{t/\tau} * \nabla \varphi_{0})(x)+ \Bt(u)(x, t). 
            \label{eq:Mild-solution-parabolic-phi}
        \end{empheq}
    \end{subequations}
\end{enumerate}
\medskip

We next introduce the Banach spaces that form the functional framework for our analysis. 
\paragraph{Functional framework for the analysis.}
Systems \eqref{eq:parabolic-parabolic} and \eqref{eq:parabolic-elliptic} are invariant under the scaling transformations
\begin{equation}
    \label{scaling-KS}
    u_{\lambda}(x,t)= \lambda^{2(\alpha-1)}u(\lambda x,\lambda^{\alpha}t), \qquad \nabla \varphi_{\lambda}(x,t)=\lambda^{\alpha-1}(\nabla \varphi)(\lambda x,\lambda^{\alpha}t), \quad \lambda>0.
\end{equation}
Accordingly, we work in scaling-critical spaces whose norms are invariant under this natural scaling of the equations. 

We first define the solution space $\X \times \Y$ as the Banach space of pairs of functions $(u, \nabla \varphi) = (u(x,t), \nabla \varphi(x,t))$ with finite norms 
\begin{equation}
    \label{Definition:Norm-space-X}
    \|u\|_\X= \operatorname*{ess\,sup}_{t>0, \; x \in \Rd} \, \big(t^{\frac{2(\alpha-1)}{\alpha}}+|x|^{2(\alpha-1)}\big)\, |u(x,t)|,
\end{equation}
\begin{equation}
    \label{Definition:Norm-space-Y} 
    \|\nabla \varphi\|_\Y= \operatorname*{ess\,sup}_{t>0, \; x \in \Rd} \, \big(t^{\frac{\alpha-1}{\alpha}}+|x|^{\alpha-1}\big)\, |\nabla \varphi(x,t)|.
\end{equation}

In the exceptional parabolic-elliptic case $d=\alpha=2$, the recovered chemical gradient generally requires a logarithmically weighted space. We therefore redefine the chemical gradient solution space as $\Y_{\!(2,2)}$ through the norm 
\begin{equation}
    \label{Definition:Norm-space-Y-log} 
    \|\nabla \varphi\|_{\Y_{\!(2,2)}}= \operatorname*{ess\,sup}_{t>0,\;x\in \R^2}\frac{t^{\frac12}+|x|}{1+ \ln{\left(1+\frac{|x|^{2}}{t}\right)}}|\nabla\varphi(x,t)|.
\end{equation}

The corresponding initial data space $\X_0 \times \Y_0$ consists of tempered distributions $(u_0, \nabla \varphi_0) \in \mathcal{S}'(\Rd) \times [\mathcal{S}'(\Rd)]^d$ for which the fractional heat evolution belongs to the solution spaces $\X \times \Y$. More precisely, 
\begin{equation*}
    \|u_0\|_{\X_0}=\|K^{\alpha}_{t}* u_0\|_{\X} \quad \text{ and } \quad \|\nabla \varphi_{0}\|_{\Y_0}=\|K^{\alpha}_{t}* \nabla \varphi_{0}\|_{\Y}.
\end{equation*}
\begin{remark}[\textbf{Initial data spaces}]  
~
\begin{itemize}[topsep=0.15cm,left=0.15cm,itemsep=0.15cm]
     \item A direct computation using \eqref{scaling-KS} shows that $\|u_\lambda\|_\X=\|u\|_\X$ and $\|\nabla\varphi_\lambda\|_\Y=\|\nabla\varphi\|_\Y$.  Hence, as previously mentioned, $\X\times\Y$ provides a scaling-critical functional framework for the system.
    \item In the classical case, $\alpha=2$, the initial data spaces  $\X_0$ and $\Y_0$ are continuously embedded into the weak Hardy spaces $\mathcal{H}^{d/2}_w(\Rd)$ and $\mathcal{H}^{d}_w(\Rd)$, respectively.  
    \item The logarithmically weighted space $\Y_{\!(2,2)}$ is used only for the recovered chemical gradient in the parabolic-elliptic system when $d=\alpha=2$. Since the parabolic-elliptic problem has no independent initial datum for the chemical field, no corresponding initial-data space associated with $\Y_{\!(2,2)}$ is required. 
    \item The definition of the initial data spaces is motivated by the mild formulation of the parabolic-parabolic system. For the cell density, the natural condition is $K_t^\alpha * u_0 \in \X$. 
    For the chemical gradient, however, the mild formulation contains the term $K_{t/\tau}^\alpha*\nabla\varphi_0$, which depends explicitly on $\tau$. Although a $\tau$-dependent initial norm would suffice for a fixed value of $\tau$, it is not suitable for the singular limit $\tau \to 0$. 
    We therefore define $\|\nabla\varphi_0\|_{\Y_0}=\|K_t^\alpha*\nabla\varphi_0\|_{\Y}$, obtaining a $\tau$-independent initial-data space suitable for uniform estimates.
\end{itemize}
\end{remark}
\begin{remark}[\textbf{The classical planar endpoint}] 
As observed by \citet*{Biler-On-parabolic-elliptic-limit-doubly-parabolic}, in the classical planar case $d=\alpha=2$, the behavior of the chemical gradient differs between systems \eqref{eq:parabolic-elliptic} and \eqref{eq:parabolic-parabolic}.   
This distinction is reflected in the spaces used to control the chemical gradient in the two regimes.   
In the parabolic-elliptic case, \eqref{Definition:Norm-space-Y-log} yields $|\nabla \varphi_e(x, t)| \leq  C (t^{1/2}+|x|)^{-1} (1+ \ln{\!(1+|x|^{2}t^{-1})})$,   
whereas in the parabolic-parabolic case, \eqref{Definition:Norm-space-Y} gives the stronger pointwise $|\nabla \varphi_p(x, t)| \leq  C\left(t^{1 / 2}+|x|\right)^{-1}$, reflecting improved decay and regularity. 
Consequently, although $\nabla \varphi_p \in \Y$ for each fixed $\tau>0$, the limiting parabolic-elliptic gradient need not belong to $\Y$, and convergence of $\nabla\varphi_p$ to $\nabla\varphi_e$ in the $\Y$-norm cannot, in general, be expected as $\tau \to 0$.
Nevertheless, this discrepancy does not prevent convergence of the cell densities, as we show below. 
\end{remark}

To describe the convergence of the chemical gradient in the singular limit, we also introduce a family of interpolated critical spaces. For $\theta\in[0,1)$, let $\Y^{(\theta)}$ be the Banach space of measurable vector fields $v:\R^d\times(0,\infty)\to\R^d$ with finite norm 
\begin{equation*}
    \|v\|_{\Y^{(\theta)}}= \operatorname*{ess\,sup}_{t>0, \; x \in \Rd} \, t^{(1-\theta)\frac{\alpha-1}{\alpha}} |x|^{\theta(\alpha-1)} |v(x,t)|.
\end{equation*}

Each $\Y^{(\theta)}$ remains scaling-critical under \eqref{scaling-KS}. The parameter $\theta$ changes only the distribution of the critical weight between the temporal and spatial variables. 
Moreover, the full space $\Y$ continuously embeds into each $\Y^{(\theta)}$, $\theta\in[0,1)$. Thus, the spaces $\Y^{(\theta)}$ provide weaker scaling-critical topologies for the chemical gradient.

\paragraph{Global well-posedness and the parabolic-elliptic limit.}
We are now in a position to state our main results. 
\begin{theorem}[\textbf{Global well-posedness}]
\label{Theorem1} 
Let $d \ge 2$, $\alpha \in (1,2]$, and $\tau \geq 0$.  
\begin{theoremnum}
    \item  \label{Theorem1(a)}
    For $\tau = 0$, consider the parabolic-elliptic system \eqref{eq:parabolic-elliptic} with initial datum $u_0 \in \X_0$. There exists a constant $\epsilon>0$ such that if 
    \begin{equation}
        \label{condition-geral-elliptic-II}
         \|u_0\|_{\X_{0}}  < \epsilon,
    \end{equation}
    then \eqref{eq:parabolic-elliptic} admits a unique global mild solution $(u, \nabla \varphi) \in \X \times \Y$, if $d\neq\alpha$, and $(u, \nabla \varphi) \in \X \times \Y_{\!(2,2)}$, if $d=\alpha=2$. Moreover, the cell density satisfies
    \begin{equation*}
        \|u\|_\X \leq  C \|u_0\|_{\X_{0}}, 
    \end{equation*}
    and the corresponding chemical gradient satisfies
    \begin{equation*}
        \begin{cases}
            \|\nabla\varphi\|_{\Y}
            \leq C\|u_0\|_{\X_0},
                & \text{if }d\neq\alpha,\\[1mm]
            \|\nabla\varphi\|_{\Y_{\!(2,2)}}
            \leq C\|u_0\|_{\X_0},
                & \text{if }d=\alpha=2
        \end{cases}
    \end{equation*}
    for some constant $C>0$.  
    \item  \label{Theorem1(b)}
    For $\tau>0$, consider the parabolic-parabolic system \eqref{eq:parabolic-parabolic} with initial data $(u_0, \nabla \varphi_0) \in \X_0 \times \Y_0$. There exists a constant $\epsilon>0$ such that, if 
    \begin{equation}
        \label{condition-geral}
         \|u_0\|_{\X_{0}} + \|\nabla \varphi_{0}\|_{\Y_{0}} < \epsilon,
    \end{equation}
    then \eqref{eq:parabolic-parabolic} admits a unique global mild solution $(u, \nabla \varphi) \in \X \times \Y$  satisfying
    \begin{equation*}
        \|u\|_\X \leq  C \|u_0\|_{\X_{0}}, 
    \end{equation*}
    and 
    \begin{equation*}
        \begin{cases}
            \|\nabla \varphi \|_{\Y}  \leq  C \|u_0\|_{\X_{0}} + C (1+\tau^{\frac{\alpha-1}{\alpha}}) \|\nabla \varphi_{0}\|_{\Y_{0}}, & \text{if }d\neq\alpha,\\[2mm]
            \|\nabla \varphi \|_{\Y}  \leq  C \tau^{-\frac{1}{4}} \|u_0\|_{\X_{0}} + C (1+\tau^{\frac{1}{2}}) \|\nabla \varphi_{0}\|_{\Y_{0}}, & \text{if }d=\alpha=2
        \end{cases}
    \end{equation*}
    for some constant $C>0$ independent of $\tau$.  
\end{theoremnum}
\end{theorem}
\begin{theorem}[\textbf{Parabolic-elliptic limit}]
\label{Theorem2} 
Let $d \ge 2$ and $\alpha \in (1,2]$. 
Let $(u_{e}, \nabla \varphi_{e})$ and  $(u_{p}, \nabla \varphi_{p})$ denote the unique global mild solutions of \eqref{eq:parabolic-elliptic} and \eqref{eq:parabolic-parabolic}, respectively, both constructed in \Cref{Theorem1} with the same initial cell density $u_0$, and let $\nabla\varphi_0$ denote the initial chemical gradient for the parabolic-parabolic system.
There exists $\epsilon^\prime>0$, with $\epsilon^\prime \leq  \epsilon$, where $\epsilon$ is the constant from \Cref{Theorem1(a)},  such that if $~\|u_0\|_{\X_{0}}< \epsilon^{\prime}$, the following conclusions hold. 
\begin{theoremnum}
    \item \textup{\textbf{Singular limit.}} \label{Theorem2(a)} 
    As $\tau \to 0$, 
    \begin{equation*}
        \|u_p-u_e\|_{\X}\longrightarrow0. 
    \end{equation*}
    Moreover, if $\alpha\neq d$, then, for every $\theta\in[0,1)$,
    \begin{equation*}
        \|\nabla\varphi_p-\nabla\varphi_e\|_{\Y^{(\theta)}}
        \longrightarrow0. 
    \end{equation*}
    \item \textup{\textbf{Quantitative convergence rates.}} \label{Theorem2(b)}
    For every $\kappa\in(0,1/2)$, there exists a constant
    $C_\kappa>0$ such that, for $0<\tau<1$, 
    \begin{equation*}
        \|u_p-u_e\|_{\X}\leq C_\kappa \tau^{\kappa\frac{\alpha-1}{\alpha}}.
    \end{equation*}
    If, in addition, $\alpha\neq d$, then, for every $\theta\in[0,1)$, there exists a constant $C_{\kappa,\theta}>0$ such that, for $0<\tau<1$,
    \begin{equation*}
        \|\nabla\varphi_p-\nabla\varphi_e\|_{\Y^{(\theta)}}\leq C_{\kappa,\theta}\tau^{(1-\theta)\kappa\frac{\alpha-1}{\alpha}}.
    \end{equation*} 
    \item \textup{\textbf{Initial-layer characterization.}} \label{Theorem2(c)}
    Assume $\alpha\neq d$ and define the incompatibility of the initial data by 
    \begin{equation*}
        h_0:=\nabla \varphi_0-\Bo(u_0).
    \end{equation*}
    Then
    \begin{equation*}
        \|\nabla\varphi_p-\nabla\varphi_e- K^{\alpha}_{t/\tau} * h_0\|_{\Y}\longrightarrow 0 \qquad\text{as }\tau \to  0.
    \end{equation*}
    Thus, $h_0$ determines the initial mismatch, while  $K^\alpha_{t/\tau}*h_0$ describes the corresponding initial-layer profile on the fast time scale. 
    In particular, for compatible initial data, $\nabla\varphi_0=\Bo(u_0)$, the initial-layer profile vanishes, and therefore
    \begin{equation*}
        \|\nabla\varphi_p-\nabla\varphi_e\|_{\Y}\to0.
    \end{equation*}
\end{theoremnum}
\end{theorem}
\begin{remark}[\textbf{Chemical-gradient convergence in interpolated spaces and the initial layer}] \label[remark]{Chemical-gradient-convergence}
The convergence of the chemical gradients in the interpolated spaces $\Y^{(\theta)}$, $\theta\in[0,1)$ (\Cref{Theorem2(b)}), and the endpoint asymptotic characterization in $\Y$ (\Cref{Theorem2(c)}) describe two complementary aspects of the same singular-limit mechanism. 
The former shows that the initial layer becomes negligible in topologies carrying a positive temporal weight, whereas the latter identifies explicitly the profile that remains visible at the critical spatial level.

To clarify this interpretation, recall that the elliptic chemical-response operator $\Bo$ can be written as
\begin{equation}
    \label{Def:B0}
    \Bo(u_e)(x,t)= \int_0^{\infty} \nabla K^{\alpha}_{\sigma} * u_e(t)\, \di{\sigma}. 
\end{equation}
This identity follows formally from the Fourier-transform characterization of the fractional heat kernel in \eqref{Definition-kernel}, since integration of $e^{-\sigma(2\pi|\xi|)^\alpha}$ over $\sigma\in(0,\infty)$ yields $(2\pi|\xi|)^{-\alpha}$, which is the multiplier associated with $\Lambda^{-\alpha}$. 
Moreover, by combining \eqref{Def:B0} with the semigroup property $K_{t_*}^\alpha*K_\sigma^\alpha=K_{t_*+\sigma}^\alpha$, we obtain, for every $t_*>0$,
\begin{equation}
    \label{Def:K*B0}
    \int_{t_*}^{\infty} \nabla K_\sigma^\alpha * u_e(t) \di{\sigma}=K_{t_*}^\alpha * \Bo\left(u_e(t)\right).
\end{equation}

In turn, after the change of variables $\sigma = (t-s)/\tau$, the parabolic chemical-response operator becomes
\begin{equation}
    \label{Def:Bt}
    \Bt(u_p)(x,t)= \int_0^{t/\tau} \nabla K^{\alpha}_{\sigma}*  u_p\left(t-\tau \sigma\right) \di{\sigma}.
\end{equation}

Hence, on the fast time scale $t=\tau t_*$, 
\begin{equation*}
    (\Bt(u_p)-\Bo(u_e))(x,\tau t_*)= 
    \int_0^{t_*} \nabla K^{\alpha}_{\sigma}* \left[u_p(\tau(t_*- \sigma))-u_e(\tau t_*)\right] \di{\sigma}-\int_{t_*}^{\infty} \nabla K^{\alpha}_{\sigma}* u_e(\tau t_*) \di{\sigma}.
\end{equation*}

Formally, if the time slices appearing in the preceding expression converge to $u_0$ as $\tau\to0$ in a topology strong enough to pass to the limit under the integral operators, then \eqref{Def:K*B0} yields  
\begin{equation*}
    (\Bt(u_p)-\Bo(u_e))(x,\tau t_*)\longrightarrow - K_{t_*}^\alpha*\Bo(u_0). 
\end{equation*}
Combining this with the initial chemical contribution $K_{t/\tau}^\alpha*\nabla\varphi_0$ gives
\begin{equation*}
    \nabla\varphi_p(x,\tau t_*)-\nabla\varphi_e(x,\tau t_*)\underset{\tau \to 0}{\longrightarrow} K_{t_*}^\alpha*h_0.
\end{equation*}
Hence the initial mismatch $h_0=\nabla\varphi_0-\Bo(u_0)$ determines the initial-layer datum, while $K_{t/\tau}^\alpha*h_0$ describes its evolution on the fast time scale $t=O(\tau)$. 

This representation also explains the different convergence behavior of the interpolated and endpoint topologies. 
In the $\Y^{(\theta)}$-norm, the positive temporal weight plays a decisive role in suppressing the initial-layer contribution, as it results in estimates featuring a factor $\tau$. 
Indeed, on the scale $t=\tau t_*$, the temporal factor appearing in $\Y^{(\theta)}$-norm is $t^{(1-\theta)\frac{\alpha-1}{\alpha}}=(\tau t_*)^{(1-\theta)\frac{\alpha-1}{\alpha}}$, which tends to zero whenever $0\leq \theta<1$.
Thus, an order-one discrepancy concentrated on the fast time scale $t=O(\tau)$ becomes negligible in $\Y^{(\theta)}$, explaining the convergence $\|\nabla\varphi_p-\nabla\varphi_e\|_{\Y^{(\theta)}} \underset{\tau \to 0}{\longrightarrow}0,$ for arbitrary admissible initial chemical data.

At the endpoint $\theta=1$, however, the temporal factor disappears, leaving the purely spatial critical weight $|x|^{\alpha-1}$, which detects the profile $K_{t/\tau}^\alpha*h_0$. Consequently, full convergence in $\Y$ cannot happen when $h_0 \neq 0$. 
Accordingly, \Cref{Theorem2} shows that this loss is not merely a limitation of the estimates; actually, the initial-layer profile, $K_{t/\tau}^\alpha*h_0$, is exactly the obstruction to convergence in $\Y$, since, after subtracting it, the remainder converges to zero in the $\Y$-norm.

In particular, when the initial data are compatible, $\nabla\varphi_0=\Bo(u_0)$, one has $h_0=0$, the initial-layer profile vanishes, and the chemical gradients convergence is restored in the full critical space $\Y$.
\end{remark}
\paragraph{Simplified system.} 
When $\nabla\varphi_0\equiv0$ in the parabolic-parabolic problem, both \eqref{eq:parabolic-parabolic} and \eqref{eq:parabolic-elliptic} can be reduced to a single nonlocal evolution equation for the cell density given by  
\begin{equation}
    \label{eq:simplified}
    \left\{\begin{aligned}
    &\partial_t u=- \Lambda^{\alpha} u-\nabla \cdot\left(u \Bt( u)\right) & x \in \Rd,  & \quad t>0, \\
    &u(x, 0)=u_0(x)  \qquad & x \in \Rd, & \, 
    \end{aligned}\right.
\end{equation}
since in this case $\Bt(u)(x, t)=\nabla \varphi(x, t)$, for $\tau\ge0$. 
Thus, the corresponding mild formulation is 
\begin{equation*}
    u(x, t)=(K^{\alpha}_{t}* u_0)(x)-\int_{0}^{t} [\nabla K^{\alpha}_{t-s} *(u \Bt(u))](x,s) ~\di{s}.
\end{equation*}

As a direct consequence of the previous theorems -- combining the global well-posedness and singular limit results -- we obtain the following corollary for the simplified equation \eqref{eq:simplified}. 
\begin{corollary} \label[corollary]{Corollary:simplified-system}
    Consider the nonlocal equation \eqref{eq:simplified} with initial datum $u_0 \in \X_0$, and let $d\geq 2$, $\alpha \in(1,2]$ and $\tau\geq 0$.     
    \begin{corollarynum}
        \item There exists $\epsilon>0$ such that, if ~$\|u_0\|_{\X_0}<\epsilon$, then \eqref{eq:simplified} admits a unique global mild solution $u \in \X$        
        satisfying $\|u\|_\X \leq  C \|u_0\|_{\X_0}$, for some constant $C>0$.   
        \item Let $u_p$ and $u_e$ denote the solutions of \eqref{eq:simplified} corresponding to $\tau>0$ and $\tau=0$, respectively, both constructed in part~ \textnormal{(a)} from the same initial datum $u_0$. There exists $\epsilon^{\prime}>0$, with $\epsilon^\prime \leq  \epsilon$, where $\epsilon$ is the constant from part~\textnormal{(a)}, such that, if ~$\|u_0\|_{\X_0}<\epsilon^\prime$, then for every $\kappa\in(0,1/2)$, there exists a constant $C_\kappa>0$ such that, for $0<\tau<1$, 
        \begin{equation*}
            \|u_p-u_e\|_{\X}\leq C_\kappa\tau^{\kappa\frac{\alpha-1}{\alpha}}.
        \end{equation*}
        Consequently, as $\tau \to 0$, 
        \begin{equation*}
            \|u_p-u_e\|_{\X}\longrightarrow 0. 
        \end{equation*}
    \end{corollarynum}
\end{corollary}
\begin{remark}
In the classical planar case $d=\alpha=2$, results of \cref{Corollary:simplified-system} recover those of \citet*{Biler-On-parabolic-elliptic-limit-doubly-parabolic}.     
\end{remark}

\section{Preliminaries} \label{sec:Preliminaries}

In this section, we collect the definitions and preliminary results used throughout the paper. We begin by outlining the general strategy for proving global existence, which is based on a fixed-point argument in a suitable Banach space. 

\subsection{Contraction Mapping Principle} 

By expressing systems \eqref{eq:parabolic-elliptic} and \eqref{eq:parabolic-parabolic}  in their integral form \eqref{eq:Mild-solution-elliptic} and \eqref{eq:Mild-solution-parabolic}, respectively, the construction of solutions can be converted into a fixed-point problem in a suitable Banach space. The following lemma provides the abstract framework used in our analysis.
\begin{lemma}[\textbf{Modified from \cite{Recent-developments-Navier-Stokes-BOOK}}] \label[lemma]{Lemma:Contraction}
Let $(\Xm, \|\, \cdot \, \|_{\Xm})$ be a Banach space.
Suppose that $\A:\Xm \times \Xm \rightarrow \Xm$ is a bounded bilinear map and $\ol:\Xm \rightarrow \Xm$  that is a bounded linear operator, \ie, there exist constants $C_\A  \geq 0$ and $C_{\ol}\geq 0$ such that 
\begin{align*}
    \|\A(w,v)\|_{\Xm} & \leq   C_{\A}\|w\|_{\Xm}\|v\|_{\Xm} \quad \text{for all } \, w, \, v \in \Xm, \\
    \|\ol(w)\|_{\Xm} &\leq  C_{\ol}\|w\|_{\Xm} \quad \text{for all } \, w \in \Xm. 
\end{align*}
Assume, additionally, that $C_\A>0$ and  $C_{\ol}<1/2$. 
Then, for $w_{0} \in \Xm$ satisfying $\|w_{0}\|_{\Xm} < \delta$, where $0 < \delta <(1-2C_{\ol})/(4C_\A)$, the sequence defined iteratively by 
\begin{equation*}
    w_{n+1}=w_{0}+\A\left(w_{n}, w_{n}\right)+\ol\left(w_{n}\right)
\end{equation*}
converges in $\Xm$ to a solution $w$ of the equation $ w = w_0+\A(w, w)+\ol\left(w\right).$ 
Moreover, this solution satisfies $\|w\|_{\Xm} \leq   2\delta$ and is unique in the closed ball $\overline{B}_{\Xm}(0,2\delta)$.  
\end{lemma}
\medskip

We now identify the operators arising when \Cref{Lemma:Contraction} is applied to the mild formulation of the cell-density equation.  In both the parabolic-elliptic and parabolic-parabolic cases, we take the corresponding components of the fixed-point framework as follows:
\begin{itemize}[topsep=-0.5pt,left=0cm, label=\raisebox{0.25ex}{\tiny$\bullet$}] 
    \item the Banach space $(\Xm, \|\, \cdot \, \|_{\Xm})$ is taken to be $(\X, \|\, \cdot \, \|_{\X})$ as introduced in \eqref{Definition:Norm-space-X};
    \item the initial element of the sequence $(w_n)_{n\in\mathbb{N}}$ is set to be $w_0(x,t)=K^{\alpha}_{t}* u_0(x)$;
    \item the bilinear operator $\A$ is set to be $\At:\X \times \X \rightarrow \X$, for $\tau \geq 0$, defined by
    \begin{equation}
        \label{Definition-At}
        \At(u,v)(t)\coloneqq -\int_{0}^{t}  \nabla K^{\alpha}_{t-s}*(u(s) \Bt(v)(s))\di{s}, 
    \end{equation}
\end{itemize}
 where $\Bt$ is given by \Cref{Definition-Bt-B0}, and, when $\tau=0$, we set $\At=\A_0$; 
\begin{itemize}[topsep=-0.5pt,left=0cm, label=\raisebox{0.25ex}{\tiny$\bullet$}] 
    \item the linear operator $\ol$ is set to be $\olt: \X \to \X$, for $\tau \geq 0$, defined by 
    \begin{equation}
        \label{Definition-L}
        \olt(u)(t)=
        \begin{cases}
            \displaystyle 0 & \text { if } \tau=0 \\
            \displaystyle -\int_{0}^{t} \nabla K^{\alpha}_{t-s} *
        \Big[u(s)\, (K^{\alpha}_{s/\tau} * \nabla \varphi_{0})\Big]\, \di{s} & \text { if } \tau>0.
        \end{cases}
    \end{equation} 
\end{itemize}
This operator captures the effect of the non-zero initial chemical gradient in the parabolic-parabolic system \eqref{eq:parabolic-parabolic}. Thus, $\nabla \varphi_0$ contributes linearly to the cell density dynamics through $\olt$, whereas the nonlinear interaction between the cell density and the chemical response generated by the density itself is captured by the bilinear operator $\At$.  

With these choices, the integral formulation of the cell density in both systems can be written as a fixed-point problem of the form  
\begin{equation}
    \label{eq:iterative-solution}
    u  = w_0 +\At(u, u) +\olt(u). 
\end{equation}
Consequently, the existence and uniqueness of $u$ follow from the contraction mapping principle stated in \Cref{Lemma:Contraction} once suitable bounds for $\At$ and $\olt$ are established and the initial data are sufficiently small.

Once the existence of the cell density $u$ is established, the associated chemical gradient $\nabla \varphi$ is obtained directly from its mild formulation, since $u$ appears as a source term in the chemical equation. 
Hence the well-posedness argument naturally separates into two steps: first, we construct $u$ through the fixed-point problem \eqref{eq:iterative-solution}; second, we prove that the recovered chemical gradient $\nabla \varphi$ belongs to the corresponding solution space, \ie $\nabla \varphi \in \Y$.

\subsection{Useful Lemmas} 

The estimates for $\At$ and $\olt$, as well as those for the recovered chemical gradient, rely on suitable bounds for convolution kernels and the associated space-time integrals appearing in their definitions.  
We begin by recalling three integral identities that will be used repeatedly throughout the analysis. 
\begin{lemma}[\textbf{Elementary integral identities}]
The following identities hold. 
\begin{lemmanum}
    \item \label[lemma]{Lemma:Integral-Estimate-x}
    Let $0<\lambda_1$, $\lambda_2<d$ and $\lambda_1+\lambda_2>d$. Then, for every $x\in\Rd\setminus\{0\}$,
    \begin{equation*}
        \int_{\Rd} |x-y|^{-\lambda_1}|y|^{-\lambda_2} \di{y} =\pi^{\frac{d}{2}} \displaystyle \frac{\Gamma\left(\frac{d-\lambda_1}{2}\right) \Gamma\left(\frac{d-\lambda_2}{2}\right) \Gamma\left(\frac{\lambda_1+\lambda_2-d}{2}\right)}{\Gamma\left(\frac{\lambda_1}{2}\right) \Gamma\left(\frac{\lambda_2}{2}\right) \Gamma\left(d-\frac{\lambda_1+\lambda_2}{2}\right)}|x|^{d-\lambda_1-\lambda_2}.
    \end{equation*}
    This is the classical convolution identity for Riesz kernels; see \cite[Ex.~2.4.9]{Grafakos-Classical-Fourier-analysis}.
    \item \label[lemma]{Lemma:Integral-Estimate-t}
    Let $a,b<1$. Then, for every $t>0$, 
    \begin{equation*}
        \int_{0}^{t}(t-s)^{-a} s^{-b} \di{s} =   \frac{\Gamma(1-a)\Gamma(1-b)}{\Gamma(2-a-b)} t^{1-a-b}.
    \end{equation*}
    This identity follows directly from the definition of the Beta function. 
    \item \label[lemma]{Lemma:Table-of-integrals} 
    Let $0<\mu/\nu<m+1$, $a_1 > 0$, $a_2 > 0$. Then, 
    \begin{equation*}
        \int_0^{\infty} \frac{s^{\mu-1} }{\left(a_1 s^\nu+a_2\right)^{m+1}}\di{s}=\frac{\Gamma\left(\mu/\nu\right) \Gamma\left(m+1-\mu/\nu\right)}{\Gamma(m+1)} \frac{1}{|\nu| a_2^{m+1}}\left(\frac{a_2}{a_1}\right)^{\frac\mu\nu}.
    \end{equation*}
    See \cite[Formula~3.241.4]{Table-of-integrals}.
\end{lemmanum}
\end{lemma} 

We next record pointwise and weak-$L^q$ estimates that follow directly from the definitions of the spaces $\X$ and $\Y$. 
\begin{lemma}[\textbf{Estimates in the spaces $\X$ and $\Y$}] \label[lemma]{Lemma:Estimates-X-Y}
    Let $u \in \X$. Then, for a.e. $(x,t)\in \Rd\times (0,\infty)$ and for every $1 \leq  p \leq  \infty$, the pointwise bound 
    \begin{equation}
        \label{Es:module-u} 
        |u(x,t)| \leq   \|u\|_\X ~ |x|^{-\frac{2(\alpha-1)}{p}}t^{-\frac{2(\alpha-1)}{\alpha}\left(1-\frac{1}{p}\right)}
    \end{equation} 
    holds.
    Moreover, for every $d/[2(\alpha-1)]\leq   q \leq   \infty$, the following weak-$L^q$ estimate holds, for a.e. $t>0$, 
    \begin{equation}
        \label{Es:u-Lpq}
        \|u(\cdot,t)\|_{L^{q,\infty}}\leq   C\|u\|_\X t^{-\frac{2(\alpha-1)}{\alpha}+\frac{d}{\alpha}\frac{1}{q}}, 
    \end{equation}
    where $C>0$ depends only on $d$, $\alpha$, and $q$. 
    
    Similarly, if $v\in\Y$, then, for a.e. $(x,t)\in \Rd\times (0,\infty)$ and for every $1 \leq  p \leq  \infty$,
    \begin{equation*} 
        |v(x,t)| \leq  \|v\|_\Y ~ |x|^{-\frac{\alpha-1}{p}}t^{-\frac{\alpha-1}{\alpha}\left(1-\frac{1}{p}\right)}.
    \end{equation*}
    Moreover, for every $d/(\alpha-1)\leq   q \leq   \infty$, we have, for a.e. $t>0$, 
    \begin{equation*}
        \|v(\cdot,t)\|_{L^{q,\infty}}\leq   C\|v\|_\Y t^{-\frac{\alpha-1}{\alpha}+\frac{d}{\alpha}\frac{1}{q}},
    \end{equation*}
    where $C>0$ depends only on $d$, $\alpha$, and $q$. 
\end{lemma}
\begin{proof}
By the definition of $\X$, it follows from the essential supremum for a.e. $(x,t)\in \Rd\times (0,\infty)$
\begin{equation*}
    |u(x,t)| \leq  \|u\|_\X \big(t^{\frac{2(\alpha-1)}{\alpha}}+|x|^{2(\alpha-1)}\big)^{-1}.
\end{equation*}
The weighted arithmetic-geometric mean inequality gives, for $1\leq p \leq \infty$, 
\begin{equation*}
    t^{\frac{2(\alpha-1)}{\alpha} \left(1-\frac1p\right)} |x|^{\frac{2(\alpha-1)}p} \leq t^{\frac{2(\alpha-1)}{\alpha}} + |x|^{2(\alpha-1)},
\end{equation*}
which proves \eqref{Es:module-u}. 

Now let $d/[2(\alpha-1)]\leq   q \leq   \infty$ and choose $p=2(\alpha-1)q/d$. Then $p\geq1$, and \eqref{Es:module-u} becomes
\begin{equation*}
    |u(x,t)| \leq \|u\|_\X t^{-\frac{2(\alpha-1)}{\alpha} +\frac{d}{\alpha q}} |x|^{-\frac{d}{q}}.
\end{equation*}
Since $|x|^{-d/q}\in L^{q,\infty}(\Rd)$, with $\big\||x|^{-d/q}\big\|_{L^{q,\infty}}=\omega_d^{1/q}$, where $\omega_d$  is the volume of the unit ball in $\Rd$, we obtain \eqref{Es:u-Lpq}. 

The proof of the corresponding estimates for $v\in\Y$ follows the same argument as above and is therefore omitted.
\end{proof}

We now record the corresponding decay estimates for the linear evolution of the initial data $(u_0, \nabla \varphi_0) \in \X_0 \times \Y_0$. 
\begin{remark}[\textbf{Estimates for linear evolution of initial data}] 
    Let $(u_0, \nabla \varphi_0) \in \X_0 \times \Y_0$. By definition of the initial data spaces, the space-time functions $(x,t)\longmapsto (K_t^\alpha*u_0)(x)$ and $(x,t)\longmapsto (K_t^\alpha*\nabla\varphi_0)(x)$ belong to $\X$ and $\Y$, respectively.  
    Then, applying \Cref{Lemma:Estimates-X-Y} yields the following estimates. 
    \begin{itemize}[wide,labelindent=0pt,topsep=0.05cm, labelsep=1pt, label=\raisebox{0.25ex}{\tiny$\bullet$}]
        \item \textbf{Pointwise estimates.} For a.e. $(x,t)\in \Rd\times (0,\infty)$, and for every $\mu>0$ and $1\leq p\leq\infty$  
        \begin{align}
            |K^{\alpha}_{\mu t}* u_0| &\leq   \|u_0\|_{\X_{0}} ~ |x|^{-\frac{2(\alpha-1)}{p}}(\mu t)^{-\frac{2(\alpha-1)}{\alpha}\left(1-\frac{1}{p}\right)}, \nonumber\\[0.1em]
            \label{Es:module-Ktv0-mu} 
            |K^{\alpha}_{\mu t}* \nabla \varphi_{0}| &\leq   \|\nabla \varphi_{0}\|_{\Y_{0}} ~ |x|^{-\frac{\alpha-1}{p}}(\mu t)^{-\frac{\alpha-1}{\alpha}\left(1-\frac{1}{p}\right)}.
        \end{align}
        \item \textbf{Weak-$\boldsymbol{L^q}$ estimates.} 
        For every $\mu>0$, a.e. $t>0$
        \begin{align}
            \label{Es:Lpq-Ktu0}
            \|K^{\alpha}_{\mu t}* u_0\|_{L^{q,\infty}} 
            &\leq   C\|u_0\|_{\X_{0}} (\mu t)^{-\frac{2(\alpha-1)}{\alpha}+\frac{d}{\alpha}\frac{1}{q}},  
            \hspace{1.25cm} \frac{d}{2(\alpha-1)} \leq   q \leq   \infty,  
            \\[0.1em]
            \label{Es:Lpq-Ktv0} 
            \|K^{\alpha}_{\mu t}* \nabla \varphi_{0}\|_{L^{q,\infty}} 
            &\leq   C\|\nabla \varphi_{0}\|_{\Y{_0}} (\mu t)^{-\frac{\alpha-1}{\alpha}+\frac{d}{\alpha}\frac{1}{q}},   \hspace{1.3cm}  \frac{d}{\alpha-1} \leq   q \leq   \infty,  
        \end{align}
        where $C>0$ depends only on $d$, $\alpha$, and $q$.
    \end{itemize}
\end{remark}

\subsection{\texorpdfstring{Properties of the Fractional Heat Kernel $\boldsymbol{K_t^\alpha}$}{Properties of the Fractional Heat Kernel Ktα}} 

We collect here key estimates for the fractional heat kernel $K_t^\alpha$ and its derivatives that will be used throughout the paper.   
We begin by recalling the scaling relation $K^{\alpha}_{t}(x)= t^{-d/\alpha} K^{\alpha}(t^{-1/\alpha} x)$ where the rescaled kernel $K^{\alpha}$ is given by $K^{\alpha}(x)=\mathscr{F}^{-1}\!\left(\mathrm{e}^{-(2\pi|\xi|)^{\alpha}}\right)$ and satisfies the classical pointwise bounds  
\begin{align*}
    |K^{\alpha}(x)| &\leq   C(1+|x|)^{-d-\alpha},  \\ 
    |\Lambda^\nu D^\gamma K^\alpha(x)| &\leq C(1+|x|)^{-d-\nu-|\gamma|},
    \qquad \nu\geq0,\quad \nu+|\gamma|>0, 
\end{align*}   
where $\gamma$ is a multi-index and $C>0$ is independent of $x$; see, for instance, \citep{Guo-2015-Partial-Differential-Equations,Miao-2008-Well-posedness}.  
These bounds imply that $K^\alpha$, $\Lambda^\nu D^\gamma K^\alpha$ belong to $L^1(\Rd)\cap L^\infty(\Rd)$. Consequently, by interpolation, they also belong to $L^{p,q}(\Rd)$ for every $1\leq p<\infty$ and $1\le q\le\infty$. In particular, these kernels belong to the Lorentz space $L^{p,1}(\Rd)$ for every $1<p<\infty$, a fact that will be used in the endpoint convolution estimate below. 

The scaling relation yields the following pointwise estimates, for every $1\leq p \leq\infty$, 
\begin{align}
    |K^{\alpha}_t(x)| 
    &\leq  C\, t^{\frac{1}{p}\left(1+\frac{d}{\alpha}\right)-\frac{d}{\alpha}} \, |x|^{-\frac{d+\alpha}{p}}, \nonumber\\
    |\Lambda^\nu D^\gamma K^{\alpha}_t(x)| 
    &\leq  C\, t^{-\frac{d+\nu+|\gamma|}{\alpha}\left(1-\frac{1}{p}\right)} \, |x|^{-\frac{d+\nu+|\gamma|}{p}}, \qquad \nu\geq0,\quad \nu+|\gamma|>0, \label{Es:Lambda-nu-D-gamma_K} 
\end{align}
where $C>0$ is independent of $x$ and $t$.
We further obtain that, for all $t>0$,  $K_t^\alpha$ and $\Lambda^\nu D^\gamma K^{\alpha}_t$ belong to $L^1(\Rd)\cap L^\infty(\Rd)$ and to $L^{p,q}(\Rd)$, for $1\leq p<\infty$ and $1\leq q\leq\infty$. 

To derive estimates for the fractional heat semigroup in weak Lebesgue spaces, we use the following Young-type convolution inequalities in Lorentz spaces.
\begin{lemma}[{\textbf{Convolution of Lorentz spaces} \textit{\parencites[Prop. 2.4]{Recent-developments-Navier-Stokes-BOOK}[Thm. 1.2.13.]{Grafakos-Classical-Fourier-analysis}}}] \label[lemma]{Lemma:Convolution-of-Lorentz-spaces}
The convolution defines a bounded bilinear operator:  
\begin{lemmanum}
    \item from $L^{p,\infty}(\Rd) \times L^q(\Rd)$ to $L^{r,\infty}(\Rd)$, where $1<p,r<\infty$ and $1\leq q<\infty$ satisfy $1 / r+1=1 / p+1 / q$; 
    \item from $L^{p,\infty}(\Rd) \times L^{p^{\prime}, 1}(\Rd)$ to $L^{\infty}(\Rd)$, where $1<p<\infty$ and $1 / p^{\prime}+1 / p=1$; 
    \item from $L^{p_1,\infty}(\Rd) \times L^{p_2,\infty}(\Rd)$ to $L^{p,\infty}(\Rd)$, where $1<p_1,$ $p_2,$ $p<\infty$, $1 / p_1+1 / p_2>1$, and $1+1 / p=1 / p_1 +1 / p_2$. \label{Lemma:Convolution-of-Lorentz-spaces(c)}
\end{lemmanum}
\end{lemma}
\begin{lemma}[\textbf{Fractional heat semigroup estimates in weak-$\boldsymbol{L^p}$ spaces}] 
    Let $K_t^\alpha$ be defined by \eqref{Definition-kernel}, $\gamma$ be a multi-index, $\nu\geq0$, and $w\in L^{p,\infty}(\Rd)$ with $1<p\leq\infty$. Then, for every $p\leq r\leq\infty$ and $t>0$, 
    \begin{equation}
        \label{Es:general-K-convolution-Lpq}
        \|\Lambda^\nu D^\gamma K_t^\alpha*w\|_{L^{r,\infty}}
        \leq C \|w\|_{L^{p,\infty}}
        t^{ -\frac d\alpha  \left(\frac1p-\frac1r\right) -\frac{\nu+|\gamma|}{\alpha} },
    \end{equation}
    where $C>0$ depends only on $d$, $\alpha$, $p$, $r$, $\nu$, and $\gamma$. 

    In particular, taking $(\nu,\gamma)=(0,0)$ and, respectively, $\nu=0$ with $|\gamma|=1$, we obtain 
    \begin{align} 
         \| K_t^\alpha*w\|_{L^{r,\infty}} & \leq  C\|w\|_{L^{p,\infty}}\, t^{-\frac{d}{\alpha} \left(\frac{1}{p}-\frac{1}{r}\right)}, \label{Es:K-convolution-Lpq}  \\[0.1ex] 
         \|\nabla K_t^\alpha*w\|_{L^{r,\infty}} & \leq  C\|w\|_{L^{p,\infty}}\, t^{-\frac{d}{\alpha} \left(\frac{1}{p}-\frac{1}{r}\right)- \frac{1}{\alpha}}. \label{Es:nabla_K-convolution-Lpq}  
    \end{align}
\end{lemma}
\begin{proof}
The scaling of the fractional heat kernel gives
\begin{equation*}
    \Lambda^\nu D^\gamma K_t^\alpha(x) = t^{-\frac{d+\nu+|\gamma|}{\alpha}} \big(\Lambda^\nu D^\gamma K^\alpha\big)(t^{-1/\alpha}x).
\end{equation*}
Hence, using the homogeneity of Lorentz norms, $\|f(\lambda\,\cdot)\|_{L^{p_1,q_1}}=\lambda^{-d/p_1}\|f\|_{L^{p_1,q_1}}$, we obtain, for $1\leq p_1 < \infty$ and $1\leq q_1\leq\infty$, 
\begin{equation}
    \label{Es:general-derivative-K-Lpq}
    \|\Lambda^\nu D^\gamma K_t^\alpha\|_{L^{p_1,q_1}} \leq C t^{-\frac d\alpha\left(1-\frac{1}{p_1}\right) -\frac{\nu+|\gamma|}{\alpha}}.
\end{equation}
where the limiting case $p_1=\infty$ is by definition $L^{\infty}(\Rd)$. 

Suppose first that $1<p<\infty$. Using \Cref{Lemma:Convolution-of-Lorentz-spaces} together with
\eqref{Es:general-derivative-K-Lpq}, we have 
\begin{equation*}
    \begin{split}
        \|\Lambda^\nu D^\gamma  K_t^\alpha * w\|_{L^{r,\infty}} 
        &\leq C  \| \Lambda^\nu D^\gamma K_t^\alpha\|_{L^{p_1,q_1}} \|w\|_{L^{p,\infty}} \\
        &\leq C t^{-\frac{d}{\alpha} \left(1-\frac{1}{p_1}\right)-\frac{\nu+|\gamma|}{\alpha}} \|w\|_{L^{p,\infty}}, 
    \end{split}   
\end{equation*}
where $1<r<\infty$ and  $p_1=q_1$  such that  $1\leq p_1<\infty$ satisfying $1 / p_1=1-1 / p+1 / r$; or $r=\infty$, $q_1=1$,  and $p_1$ is the Hölder conjugate exponent of $p$, \ie $1 / p_1=1-1 / p$. In each case, replacing $1/p_1$, we obtain \eqref{Es:general-K-convolution-Lpq}.  

Finally, if $p=\infty$, then necessarily $r=\infty$, and the usual Young inequality together with \eqref{Es:general-derivative-K-Lpq} gives the desired estimate. 
\end{proof}
We also recall the following weighted estimate for space and time derivatives of the fractional heat kernel.
\begin{lemma}[{\citep[Lemma 6]{inequality-2005}}] \label[lemma]{Lemma:Inequality-2005} 
    Let $\gamma, \, \vartheta$ be multi-indices such that $|\vartheta|<|\gamma|+\alpha \max(j,1)$, for $j\in\mathbb{N}_0$. Then, for every $1\leq p\leq\infty$,
    \begin{equation*}
        \|x^{\vartheta} D_{t}^{j} D^{\gamma}K^{\alpha}_t \|_{L^p}= Ct^{\frac{|\vartheta|-|\gamma|}{\alpha}-j-\frac{d}{\alpha}\left(1-\frac{1}{p}\right)}
    \end{equation*} 
    where $C>0$ depends only on $d$, $\alpha$, $\gamma$, $\vartheta$, $j$, and $p$.
\end{lemma}
\subsection{\texorpdfstring{Analysis of the Linear Operator $\boldsymbol{\Bt}$}{Analysis of the linear operator Bτ}} 

We now turn to the analysis of the operator $\Bt$.  
\begin{lemma}[\textbf{Estimate for $\boldsymbol{\Bt}$}] \label[lemma]{Lemma:Bt0-L-infty}
    Let $u \in \X$, and consider the linear operator $\Bt$ introduced in \Cref{Definition-Bt-B0}. 
    Then, there exists a constant $C>0$, independent of $u$, $\tau$, and $t$, such that 
    \begin{equation*}
        \|\Bt(u)(t)\|_{L^\infty}\leq  C\|u\|_\X \, t^{-\frac{\alpha-1}{ \alpha}}.
    \end{equation*}
\end{lemma}
\begin{proof}
Without loss of generality, assume $\|u\|_\X = 1$. We consider the cases $\tau = 0$ and $\tau > 0$ separately. 

\bigskip\noindent$\smallsquare$\textbf{Case $\boldsymbol{\tau = 0}$.}
By the definition of the linear operator $\Bo$ and the $\X$-norm, we have 
\begin{equation*}
    |\Bo(u)(x,t)| \leq C\|u\|_{\X}\int_{\Rd}\frac{|x-y|^{-(d-\alpha+1)}}
{t^{\frac{2(\alpha-1)}{\alpha}}+|y|^{2(\alpha-1)}}\,\di{y}.
\end{equation*}
Both functions in the convolution are nonnegative and radially nonincreasing, and hence their convolution is also radially nonincreasing \cite{Hardy-Littlewood-Sobolev}. Therefore, it attains its maximum at the origin, and consequently,
\begin{equation*}
    |\mathcal B_0(u)(x,t)|\leq C\|u\|_{\X} \int_0^\infty \frac{r^{\alpha-2}} {t^{\frac{2(\alpha-1)}{\alpha}}+r^{2(\alpha-1)}}\,\di{r} =C\|u\|_{\X} t^{-\frac{\alpha-1}{\alpha}} \int_0^\infty \frac{\ell^{\alpha-2}}{1+\ell^{2(\alpha-1)}}\,\di{\ell}= C\|u\|_{\X} t^{-\frac{\alpha-1}{\alpha}},
\end{equation*}
where the last integral is finite since $\alpha>1$.

\bigskip\noindent$\smallsquare$\textbf{Case $\boldsymbol{\tau > 0}$.}
Combining estimates \eqref{Es:u-Lpq} and \eqref{Es:nabla_K-convolution-Lpq}, we obtain that 
\begin{equation}
    \label{estimate-operator-Bt}
    \left\|\frac{1}{\tau} \big( \nabla K^{\alpha}_{\frac{t-s}{\tau}} * u \big)\!\big(\cdot, s\big)\right\|_{L^\infty} \leq   C \tau^{\frac{1}{\alpha} \left(\frac{d}{p}+1 \right)-1} (t-s)^{- \frac{1}{\alpha} \left(\frac{d}{p}+1 \right)}s^{-\frac{2(\alpha-1)}{\alpha}+\frac{d}{\alpha}\frac{1}{p}}, 
\end{equation}
for all $d/[2(\alpha-1)]\leq   p \leq   \infty$, where $C > 0$ is a constant depending only on $d$, $p$, and $\alpha$.  
Then, we decompose $\|\Bt(u)(t)\|_{L^\infty}$ into two parts, $I_1(t)$ and $I_2(t)$, by splitting the time interval at $t/2$, and use \eqref{estimate-operator-Bt} to estimate each term separately. 
\begin{addmargin}[\parindent]{0pt}
\medskip\noindent\smallbullet\textbf{Estimate for $\boldsymbol{I_1}$.} 
Choosing $p=d/(\alpha-1)$ in \eqref{estimate-operator-Bt}, we obtain the bound
\begin{equation*}
    I_1(t) \leq   C \int_{0}^{t/2} (t-s)^{-1}s^{-\frac{\alpha-1}{\alpha}}   \di{s} \leq   C t^{-\frac{\alpha-1}{\alpha}}. 
\end{equation*}

\medskip\noindent\smallbullet\textbf{Estimate for $\boldsymbol{I_2}$.} 
We divide our analysis into two cases based on the value of $\tau$.
\begin{itemize}[left=0.2cm,label=\raisebox{0.25ex}{\tiny$\boldsymbol{-}$},labelsep=2.5pt]
    \item \textbf{Case} $\boldsymbol{\tau \geq 1/2.}$ Choosing $p=\infty$ in \eqref{estimate-operator-Bt}, we obtain, with $C$  depending only on $d$, and $\alpha$,
    \begin{equation*}
        I_2(t) \leq  C \tau^{-\frac{\alpha-1}{\alpha}} \int_{t/2}^t (t-s)^{-\frac{1}{\alpha}} s^{-\frac{2(\alpha-1)}{\alpha}} \di{s} \leq  C t^{-\frac{\alpha-1}{\alpha}}. 
    \end{equation*} 
    \item \textbf{Case} $\boldsymbol{ 0 < \tau < 1/2.}$  
    We further decompose $I_2$ as $I_2= I_{2,1}+I_{2,2}$, where $I_{2,1}(t)$ and $I_{2,2}(t)$ are the integral over the intervals $[t/2,\, t-\tau t]$ and $[t-\tau t,\, t]$, respectively. 
    \begin{itemize}[left=0cm, label=$\smallbulletII$,labelsep=1pt]
        \item \textbf{Estimate for $\boldsymbol{I_{2,1}}$.} Choosing $p=(3/4)[d/(\alpha-1)]$  in \eqref{estimate-operator-Bt}, we get 
        \begin{equation*}
            I_{2,1}(t)\leq  C\tau^{\left(\frac{4}{3}\frac{\alpha-1}{\alpha}+\frac{1}{\alpha}\right)-1} t^{-\frac{2(\alpha-1)}{3\alpha}}  \int_{t/2}^{t-\tau t}\left(t-s\right)^{-\left(\frac{4}{3}\frac{\alpha-1}{\alpha}+\frac{1}{\alpha}\right)}\di{s}\leq  Ct^{-\frac{\alpha-1}{\alpha}}. 
        \end{equation*}
        \item \textbf{Estimate for $\boldsymbol{I_{2,2}}$.} Taking again $p = \infty$ in \eqref{estimate-operator-Bt}, we obtain
        \begin{equation*}
            I_{2,2}(t)\leq  C\tau^{-\frac{\alpha-1}{\alpha}}  \int_{t-\tau t}^{t}  (t-s)^{-\frac{1}{\alpha}} s^{-\frac{2(\alpha-1)}{\alpha}} \di{s}\leq  Ct^{-\frac{\alpha-1}{\alpha}}. 
        \end{equation*}
    \end{itemize}
\end{itemize}
\end{addmargin}

Combining the estimates for $I_{1}(t)$  and $I_{2}(t)$, we conclude the proof.
\end{proof}

Finally, we estimate the product $u \Bt(v)$, which appears in the bilinear form $\At$.
\begin{remark}[\textbf{Bilinear estimates I}] \label[remark]{Remark:Bilinear-Estimates-I}
A direct consequence of \Cref{Lemma:Bt0-L-infty} and H\"older's inequality in weak spaces or in $L^{\infty}(\Rd)$ is that
\begin{equation}
    \label{eq:bilinear-1}
    \left\|u(t)\Bt(v)(t)\right\|_{L^{p,\infty}} \leq  C \left\|u(t)\right\|_{L^{p,\infty}} \|v\|_{\X}\, t^{-\frac{\alpha-1}{\alpha}}, 
\end{equation}
where $1\leq  p\leq \infty$, $u(\cdot, t) \in L^{p,\infty}(\Rd)$ and  $v \in\X$.
In addition, using estimate \eqref{Es:u-Lpq}, if $u \in \X$, we have
\begin{equation}
    \label{eq:bilinear-2}
    \left\|u(t)\Bt(v)(t)\right\|_{L^{p,\infty}}\leq  C \|u\|_\X \|v\|_\X \, t^{\frac{d}{\alpha}\frac{1}{p}-\frac{3(\alpha-1)}{\alpha}}, 
\end{equation}
for $p$ such that $d/[2(\alpha-1)]\leq   p \leq  \infty$. 
\end{remark}
\begin{definition}[\textbf{Auxiliary functional framework}] \label[definition]{Definition:Functional-spaces-Auxiliary}
    Let $d \ge 2$ and $\alpha \in (1,2]$. 
    \begin{enumerate}[label=\textbf{(\alph*)},topsep=0pt, itemsep=-0.25cm, ref=\Cref{Definition:Functional-spaces-Auxiliary}(\alph*)] 
        \item \textbf{Admissible exponent.} The exponent $r$ is defined by 
        \begin{equation}
            \label{Definition:Value-r}
            \begin{cases}
              \displaystyle 1<r<2, & \text{if } d=\alpha=2; \\[1ex] 
              \displaystyle \frac{d}{2(\alpha-1)}\leq  r<\frac{d}{\alpha-1}, & \text{otherwise}.
            \end{cases}
        \end{equation}
        \item \textbf{Auxiliary functional space.} Let $r$ be as in \textbf{(a)}. We define the Banach space $\XA$ by 
        \begin{equation*}
            \XA=\left\{v:(0,\infty)\to L^{r,\infty}(\Rd) \colon \exists\,C>0 \text{ such that } \|v(t)\|_{L^{r,\infty}}\leq  C t^{\frac{d}{\alpha} \frac{1}{r}-\frac{2\alpha-1}{\alpha}}  \ \text{ for a.e. } \, t>0 \right\},
        \end{equation*}
        equipped with the norm 
        \begin{equation*}
            \|v\|_{\XA} \coloneqq \operatorname*{ess\,sup}_{t>0} ~ t^{-\left(\frac{d}{\alpha} \frac{1}{r}-\frac{2\alpha-1}{\alpha}\right)} \| v(t)\|_{L^{r,\infty}}.
        \end{equation*}
    \end{enumerate}
\end{definition} 
\begin{lemma}[\textbf{Bilinear estimates II}] 
    Let $\Bt$ be as in \Cref{Definition-Bt-B0}, and let $\XA$ and $r$ be as in \Cref{Definition:Functional-spaces-Auxiliary}.
    Then, for any $\, u \in\X$ and $ v \in \XA$, and for a.e. $t>0$, the following estimate holds
    \begin{equation}
        \label{eq:bilinear-3}
        \|u(t)\Bt(v)(t)\|_{L^{r,\infty}}
        \leq  C \|u\|_{\X} \left\|v\right\|_{\XA} \, t^{\frac{d}{\alpha}\frac{1}{r}-\frac{3\alpha-2}{\alpha}},
    \end{equation}
    where $C>0$ is a constant independent of $u$, $v$, $\tau$ and $t$.
\end{lemma}
\begin{remark}
    The restriction on $r$ in \Cref{Definition:Functional-spaces-Auxiliary} can be relaxed: it is enough to require $1 < r < d/(\alpha-1)$ for the estimate \eqref{eq:bilinear-3} to hold.
\end{remark}
\begin{proof}
From H\"older's inequality for weak spaces, for $ u \in L^{r_2,\infty}(\Rd)$ it holds
\begin{equation*}
    \left\|u\Bt(v)(t)\right\|_{L^{r,\infty}}\leq  C \left\|\Bt(v)(t)\right\|_{L^{r_1,\infty}} \left\|u(t)\right\|_{L^{r_2,\infty}},
\end{equation*}
for any $1< r_1 <\infty$ and $1\leq r_2 \leq \infty$ satisfying $1/r=1/r_1+1/r_2$.
Moreover, if $u \in \X$, from estimate \eqref{Es:u-Lpq} for $d/[2(\alpha-1)]\leq  r_2 \leq  \infty$, we obtain
\begin{equation}
    \label{in:1}
    \left\|u\Bt(v)(t)\right\|_{L^{r,\infty}}\leq  C \left\|u\right\|_{\X} \left\|\Bt(v)(t)\right\|_{L^{r_1,\infty}} t^{-\frac{2(\alpha-1)}{\alpha}+\frac{d}{\alpha}\left(\frac{1}{r}-\frac{1}{r_1}\right)}.
\end{equation}

Now, we consider the cases $\tau = 0$ and $\tau > 0$ separately. 

\bigskip\noindent$\smallsquare$\textbf{Case $\boldsymbol{\tau = 0}$.}
It follows from \eqref{Definition-kernel-nabla-Phi_alpha} that
\begin{equation}
    \label{Estimate:nabla-Phi-alpha}
    |\nabla \Phi_\alpha (x)|=C_{\alpha,d} |x|^{-(d-\alpha+1)}, 
\end{equation}
where $C_{\alpha,d}$ is a constant depending on $d$ and $\alpha$.
Since $|x|^{-d/q}\in L^{q,\infty}(\Rd)$ for every $q\in(0,\infty)$, taking $q=d/[d-(\alpha-1)]$ in \eqref{Estimate:nabla-Phi-alpha} yields $\nabla \Phi_\alpha \in L^{\frac{d}{d-\alpha+1},\infty}(\Rd)$.   
    
Then, by \Cref{Lemma:Convolution-of-Lorentz-spaces(c)} applied to $\Bo(v)$, we get 
\begin{equation}
    \label{in:2}
    \|\Bo(v)(t)\|_{L^{r_1,\infty}}
    \leq  C\|\nabla\Phi_\alpha \|_{L^{\frac{d}{d-(\alpha-1)},\infty}} \|v (t)\|_{L^{r,\infty}}, 
\end{equation}    
for any $v \in L^{r,\infty}(\Rd)$, $1<r_1 < \infty$ and $1<  r< d/(\alpha-1)$ satisfying $1/r_1=1/r-(\alpha-1)/d$. 
Then, from \eqref{in:1}, we obtain \eqref{eq:bilinear-3}. 

\bigskip\noindent$\smallsquare$\textbf{Case $\boldsymbol{\tau > 0}$.}
From \eqref{Es:nabla_K-convolution-Lpq} and assuming $v \in \XA$, we obtain 
\begin{equation*}
    \left\|\frac{1}{\tau}\big( \nabla K^{\alpha}_{\frac{t-s}{\tau}} * v \big)\!\big(\cdot, s\big)\right\|_{L^{r_1,\infty}} \leq   C \|v\|_{\XA} \tau^{\frac{1}{\alpha} \left(\frac{d}{r_2}+1\right)-1} (t-s)^{-\frac{1}{\alpha} \left(\frac{d}{r_2}+1\right)} s^{\frac{d}{\alpha} \frac{1}{r}-\frac{2\alpha-1}{\alpha}},
\end{equation*}
where we use the relation $1/r-1/r_1=1/r_2$.
Then, \eqref{in:1} can be rewritten as
\begin{equation}
    \label{in:3}
    \left\|u\Bt(v)(t)\right\|_{L^{r,\infty}}\leq  C \left\|u\right\|_{\X} \|v\|_{\XA} \tau^{\frac{1}{\alpha} \left(\frac{d}{r_2}+1\right)-1} t^{-\frac{2(\alpha-1)}{\alpha}+\frac{d}{\alpha}\frac{1}{r_2}} \int_0^t (t-s)^{-\frac{1}{\alpha} \left(\frac{d}{r_2}+1\right)} s^{\frac{d}{\alpha} \frac{1}{r}-\frac{2\alpha-1}{\alpha}} \di{s}.
\end{equation}
    
We now proceed as in the proof of \Cref{Lemma:Bt0-L-infty}. Specifically, we split the time integral in \eqref{in:3} into two parts, and estimate each term 
\begin{equation*}
    I_i(t) := \tau^{\vartheta-1} t^{\vartheta-\left(1+\frac{\alpha-1}{\alpha}\right)} \int_{(i-1)t/2}^{it/2} (t-s)^{-\vartheta} s^{\frac{d}{\alpha}\frac{1}{r} - \frac{2\alpha-1}{\alpha}} \di{s}, 
\end{equation*}
where $\vartheta=(1/\alpha)(d/r_2+1)$ and $i=1,\, 2$. 

\begin{addmargin}[\parindent]{0pt}
\medskip\noindent\smallbullet\textbf{Estimate for $\boldsymbol{I_1}$.} 
Choosing $r_2=d/(\alpha-1)$, as $r<d/(\alpha-1)$, we obtain the bound
\begin{equation*}
    I_1(t) = t^{-\frac{\alpha-1}{\alpha}} \int_{0}^{t/2} (t-s)^{-1}s^{\frac{d}{\alpha} \frac{1}{r}-\frac{2\alpha-1}{\alpha}}    \di{s} \leq   C t^{\frac{d}{\alpha} \frac{1}{r}-\frac{3\alpha-2}{\alpha}}.
\end{equation*}

\medskip\noindent\smallbullet\textbf{Estimate for $\boldsymbol{I_2}$.} 
We divide our analysis into two cases based on the value of $\tau$.
\begin{itemize}[left=0.2cm,label=\raisebox{0.25ex}{\tiny$\boldsymbol{-}$},labelsep=2.5pt]
    \item \textbf{Case} $\boldsymbol{\tau \geq 1/2.}$ 
    Choosing  $r_2=\infty$, we obtain, with $C$  depending only on $d$, and $\alpha$,  
    \begin{equation*}
        I_2(t)= \tau^{-\frac{\alpha-1}{\alpha}} t^{-\frac{2(\alpha-1)}{\alpha}}  \int_{t/2}^t (t-s)^{-\frac{1}{\alpha}} s^{\frac{d}{\alpha} \frac{1}{r}-\frac{2\alpha-1}{\alpha}} \di{s} \leq  C t^{\frac{d}{\alpha} \frac{1}{r}-\frac{3\alpha-2}{\alpha}}. 
    \end{equation*} 
    \item \textbf{Case} $\boldsymbol{ 0 < \tau < 1/2.}$  
    We further decompose $I_2$ as $I_2= I_{2,1}+I_{2,2}$, where $I_{2,1}$  is the integral from $t/2$ to $t-\tau t$ and $I_{2,2}$ is the integral from $t-\tau t$ to $t$.
    \begin{itemize}[left=0cm, label=$\smallbulletII$,labelsep=1pt]
        \item \textbf{Estimate for $\boldsymbol{I_{2,1}}$.} 
        Choosing $r_2=(r+d/(\alpha-1))/2$, we obtain 
        \begin{equation*}
            I_{2,1}(t)\leq C\tau^{\vartheta-1} t^{\vartheta-1-\frac{\alpha-1}{\alpha} +\frac{d}{\alpha r}-\frac{2\alpha-1}{\alpha}} \int_{t/2}^{t-\tau t} (t-s)^{-\vartheta}\di{s}\leq C t^{\frac{d}{\alpha r} -\frac{3\alpha-2}{\alpha}}.
        \end{equation*}
        \item \textbf{Estimate for $\boldsymbol{I_{2,2}}$.} 
        \textbf{Estimate for $\boldsymbol{I_{2,2}}$.} Taking again $r_2 = \infty$, we obtain 
        \begin{equation*} 
            I_{2,2}(t) = \tau^{-\frac{\alpha-1}{\alpha}} t^{-\frac{2(\alpha-1)}{\alpha}} \int_{t-\tau t}^{t}  (t-s)^{-\frac{1}{\alpha}} s^{\frac{d}{\alpha} \frac{1}{r}-\frac{2\alpha-1}{\alpha}} \di{s}  
            \leq  C t^{\frac{d}{\alpha} \frac{1}{r}-\frac{3\alpha-2}{\alpha}}.
        \end{equation*}
    \end{itemize}
\end{itemize}
\end{addmargin}

Combining the estimates above, we conclude the proof.
\end{proof}
\begin{remark}
    Consider inequality \eqref{in:2}, and let $r$ be such that $d/[2(\alpha-1)]<r<d/(\alpha-1)$. Define $p$ by $1/p=1/r-(\alpha-1)/d$. If $v \in \X$, then estimate \eqref{Es:u-Lpq} yields, a.e. $t>0$,  
    \begin{equation}
        \label{Es:Bo-p_infty-to-X} 
        \|\Bo(v)(t)\|_{L^{p,\infty}} \leq  C\|v\|_{\X} \, t^{-\frac{\alpha-1}{\alpha} + \frac{d}{\alpha}\frac{1}{p}}, 
    \end{equation}
    where $C>0$ is independent of $t$ and $v$, and $p$ satisfies $d/(\alpha-1)< p<\infty$. 
\end{remark}
\section{Global Well-Posedness} \label{sec:Existence}
Here, we prove \Cref{Theorem1}, which establishes the global well-posedness of the mild solution for small initial data in $\X_0 \times \Y_0$. 
The strategy is to apply the contraction mapping principle (\Cref{Lemma:Contraction}) to the integral equation \eqref{eq:iterative-solution} in the space $\X$.  
The basis of this argument is the following boundedness results for operators $\At$ and $\olt$.
\begin{lemma}[\textbf{Continuity of $\boldsymbol{\At}$}] \label[lemma]{Lemma:Continuity-A}
    The bilinear operator $\At:\X \times \X \to \X$, defined in \eqref{Definition-At}, is bounded, \ie there exists a constant $C_{\At} > 0$ such that 
    \begin{equation*}
     \|\At(u,v)\|_\X\leq  C_{\At}\|u\|_\X\|v\|_\X \; \text{ for all $u, v \in \X$}.
    \end{equation*}
    Moreover, $C_{\At}$ is independent of $\tau$. 
\end{lemma}
\begin{proof}
We begin by splitting the operator $\At$ into two parts: 
\begin{equation*}
    \At(u,v)(x,t) =-\int_0^t \!\!\int_{\Rd} \nabla K^{\alpha}_{t-s}(x-y)(u\Bt(v))(y,s)\di{y}\di{s} \equiv J_1+J_2,
\end{equation*} 
where $J_1$ and $J_2$ correspond to integration over the regions $|y| \leq   |x|/2$ and $|y| > |x|/2$, respectively. 

From  \Cref{Lemma:Bt0-L-infty} and estimate \eqref{Es:module-u}, we obtain the following pointwise bound for the integrand
\begin{equation}
    \label{geral-inequality}
    \left|(u\Bt(v))(y,s)\right| \leq  C \|u\|_\X \|v\|_\X \, |y|^{-\frac{2(\alpha-1)}{p}}s^{\frac{2(\alpha-1)}{\alpha}\left(-\frac{3}{2}+\frac{1}{p}\right)},
\end{equation}
which holds for any $\tau \geq 0$ and $1 \leq  p \leq  \infty$. 

We first estimate $J_1$ by combining \eqref{geral-inequality} with the kernel estimate \eqref{Es:Lambda-nu-D-gamma_K}. For $1 \leq p_1, \; q_1 \leq \infty$, we have
\begin{equation*}
    |J_1(x,t)|\leq   C \|u\|_\X \|v\|_\X \,  \left(\int_0^t (t-s)^{-\frac{d+1}{\alpha}\left(1-\frac{1}{p_1}\right)} s^{\frac{2(\alpha-1)}{\alpha}\left(-\frac{3}{2}+\frac{1}{q_1}\right)}\di{s}\right) \left(\int_{|y|\leq  |x|/2}|x-y|^{-\frac{d+1}{p_1}} |y|^{-\frac{2(\alpha-1)}{q_1}}  \di{y}\right). 
\end{equation*}
Using the fact that $|y|\leq |x|/2$ implies $|x-y|\ge |x|/2$, and applying \Cref{Lemma:Integral-Estimate-t}, we obtain 
\begin{equation}
    \label{Lemma-A-proof-eq-1}
    |J_1(x,t)| \leq   C \|u\|_\X \|v\|_\X \, t^{-\frac{2(\alpha-1)}{\alpha}\left(1-\frac{1}{q_1}\right)-\frac{1}{\alpha}\left(d-\frac{d+1}{p_1}\right)}  |x|^{d-\frac{d+1}{p_1}-\frac{2(\alpha-1)}{q_1}}, 
\end{equation}
provided that $p_1<(d+1)/(d+1-\alpha)$ and, when $\alpha\geq 3/2$, $q_1<2(\alpha-1)/(2\alpha-3)$, so that the time integral converges; moreover, when $d=\alpha=2$, we also require $q_1>1$ for the spatial integral to converge.

We next estimate $J_2$ by combining \eqref{geral-inequality} with the convolution estimate \eqref{Es:nabla_K-convolution-Lpq}. For $1 \leq q_2 \leq \infty$, we obtain
\begin{equation*}
    \begin{split}
        |J_2(x,t)|
        & \leq   C \int_0^t\!(t-s)^{-\frac{1}{\alpha}} \left\|\chi_{|y|> |x|/2} (u\Bt(v))(s)\right\|_{L^{\infty}} \di{s} \\
        & \leq   C \|u\|_\X \|v\|_\X \,  \left( \int_0^t\! (t-s)^{-\frac{1}{\alpha}} s^{\frac{2(\alpha-1)}{\alpha}\left(-\frac{3}{2}+\frac{1}{q_2}\right)} \di{s} \right)\underset{|y|> |x|/2}{\operatorname{ess\,sup}}  |y|^{-\frac{2(\alpha-1)}{q_2}}, 
    \end{split}
\end{equation*}
Applying again \Cref{Lemma:Integral-Estimate-t}, we obtain 
\begin{equation}
    \label{Lemma-A-proof-eq-2}
    |J_2(x,t)|\leq   C \|u\|_\X \|v\|_\X \, t^{-\frac{2(\alpha-1)}{\alpha}\left(1-\frac{1}{q_2}\right)} |x|^{-\frac{2(\alpha-1)}{q_2}} 
\end{equation}
where the time integral converges provided $q_2<2(\alpha-1)/(2\alpha-3)$  when $\alpha\geq 3/2$. 

Now, choosing $p_1$, $q_1$ and $q_2$ as 
\begin{equation*}
    (p_1,q_1)=
    \begin{cases}
        (6/5,\; 4/3), & d=\alpha=2,\\[2ex]
        (1+1/d, \; 1), & \text{otherwise},
    \end{cases}
    \qquad\text{and}\qquad q_2=1.
\end{equation*}
we deduce from \eqref{Lemma-A-proof-eq-1} and \eqref{Lemma-A-proof-eq-2}  the spatial decay estimate
\begin{equation}
    \label{Lemma-A-proof-eq-3}
    |\At(u,v)(x,t)|\leq   C \|u\|_\X \|v\|_\X \,  |x|^{-2(\alpha-1)},  
\end{equation}
where $C>0$ is a constant  independent of $u$ and $v$.  

To obtain the time decay, we can combine \eqref{Es:nabla_K-convolution-Lpq} with \eqref{eq:bilinear-2} and apply \Cref{Lemma:Integral-Estimate-t} to obtain, if $\alpha<3/2$, 
\begin{equation*}
    \begin{split}
        |\At(u,v)(x,t)|&\le C\|u\|_{\X}\|v\|_{\X}
        \int_0^t (t-s)^{-\frac{1}{\alpha}} s^{-\frac{3(\alpha-1)}{\alpha}} \di{s} \\
        &\le C\|u\|_{\X}\|v\|_{\X}\,t^{-\frac{2(\alpha-1)}{\alpha}}, 
    \end{split}
\end{equation*}
where, combining with the spatial decay \eqref{Lemma-A-proof-eq-3}, we conclude the proof. 
Otherwise, we split the operator $\At$ once more as 
\begin{equation*}
    |\At(u,v)(x,t)| \leq \int_0^{t/2} \nabla K^{\alpha}_{t-s}*(u\Bt(v))(s) \di{s}+\int_{t/2}^t \nabla K^{\alpha}_{t-s}*(u\Bt(v))(s) \di{s}\equiv I_1+I_2.
\end{equation*}

For $I_1$, the semigroup property of $K^{\alpha}_t$ yields 
\begin{equation*}
    I_1(x,t)=\int_0^{t/2}  K^{\alpha}_{t/2}*\left( \nabla K^{\alpha}_{t/2-s}*(u\Bt(v))(s)\right) \di{s}=  K^{\alpha}_{t/2}*\At(u,v)(x,t/2).
\end{equation*}
Using \eqref{Es:K-convolution-Lpq}, we see that
\begin{equation*}
    |I_1(x,t)|\leq   C \|\At(u,v)(x,t/2)\|_{L^{\frac{2d}{3(\alpha-1)},\infty}} t^{-\frac{3}{2}\frac{\alpha-1}{\alpha}}. 
\end{equation*}
%
Then, taking $p_1=(d+1)/d$ and $q_1= q_2=4/3$ in \eqref{Lemma-A-proof-eq-1} and \eqref{Lemma-A-proof-eq-2}, we obtain 
 \begin{equation*}
    |\At(u,v)(x,t)|\leq  C \|u\|_\X \|v\|_\X \,  t^{-\frac{\alpha-1}{2\alpha}} |x|^{-\frac{3(\alpha-1)}{2}},  
\end{equation*} 
which implies
\begin{equation*}
    \|\At(u,v)(t)\|_{L^{\frac{2d}{3(\alpha-1)},\infty}}\leq  C \|u\|_\X \|v\|_\X \,  t^{-\frac{\alpha-1}{2\alpha}}.  
\end{equation*} 
Consequently,  
\begin{equation*}
    |I_1(x,t)|\leq  C \|u\|_\X \|v\|_\X \,  t^{-\frac{2(\alpha-1)}{\alpha}}.  
\end{equation*}

For $I_2$, using estimates \eqref{Es:nabla_K-convolution-Lpq} and \eqref{eq:bilinear-2}, we obtain
\begin{equation*}
    \begin{split}
        |I_2(x,t)|
        & \leq  C \|u\|_\X \|v\|_\X \,  \int_{t/2}^t \! (t-s)^{-\frac{1}{\alpha}} s^{-\frac{3(\alpha-1)}{\alpha}} \di{s} \\
        & \leq  C \|u\|_\X \|v\|_\X \,   t^{-\frac{2(\alpha-1)}{\alpha}}.
    \end{split}
\end{equation*}

Combining the estimates for $I_1$ and $I_2$ yields 
\begin{equation}
    \label{Lemma-A-proof-eq-4}
    |\At(u,v)(x,t)|\leq  C \|u\|_\X \|v\|_\X \,  t^{-\frac{2(\alpha-1)}{\alpha}},
\end{equation}
with $C > 0$ independent of $u$ and $v$.  
Finally, combining the space decay \eqref{Lemma-A-proof-eq-3} and the time decay  \eqref{Lemma-A-proof-eq-4}, we conclude. 
\end{proof}
\begin{lemma}[\textbf{Continuity of $\boldsymbol{\olt}$}] \label[lemma]{Continuity-L}
    Let $\nabla \varphi_0 \in \Y_0$. Then, the linear operator $\olt: \X \to \X$, defined in \eqref{Definition-L}, is bounded. More precisely, there exists a constant $\widetilde{C}_{\olt}> 0$ independent of $u$, $\nabla \varphi_0$, and $\tau$ such that, for all $u \in \X$, 
    \begin{equation*}
        \|\olt(u)\|_\X\leq  \widetilde{C}_{\olt} \tau^{\frac{\alpha-1}{\alpha}}  \|\nabla \varphi_0\|_{\Y_0} \|u\|_\X.
    \end{equation*}
\end{lemma}
\begin{proof}
Using estimate \eqref{Es:Lpq-Ktv0}, it follows that
\begin{equation}
    \label{Estimate-K-nabla-varphi-0-t}
    |K^{\alpha}_{s/\tau} * \nabla \varphi_{0}| \leq  C \tau^{\frac{\alpha-1}{\alpha}} \|\nabla \varphi_{0}\|_{\Y{_0}} s^{-\frac{\alpha-1}{\alpha}}.
\end{equation}
Now, combining estimate \eqref{Estimate-K-nabla-varphi-0-t} with the pointwise bound for $u \in \X$ given in \eqref{Es:module-u}, we obtain 
\begin{equation*}
    \big|u\, (K^{\alpha}_{s/\tau} * \nabla \varphi_{0})\big|(x,s) \leq  C \tau^{\frac{\alpha-1}{\alpha}}  \|u\|_\X \|\nabla \varphi_{0}\|_{\Y{_0}}  \, |x|^{-\frac{2(\alpha-1)}{p}}s^{\frac{2(\alpha-1)}{\alpha}\left(-\frac{3}{2}+\frac{1}{p}\right)},
\end{equation*}
where $1 \leq  p \leq  \infty$, and $C$ is independent of $\tau$, $t$, and $u$. 

Note that this bound is structurally identical to the one established for the product $u\Bt(v)$ in the proof of \Cref{Lemma:Continuity-A} (see \eqref{geral-inequality}), differing only in the constant, which now includes the factor $\tau^{\frac{\alpha-1}{\alpha}}  \|\nabla \varphi_0\|_{\Y_0}$. 
%
Then, since the subsequent steps -- involving the application of the fractional heat semigroup $\nabla K^{\alpha}_{t-s}$ and time integration -- rely solely on this pointwise structure, the argument from \Cref{Lemma:Continuity-A} applies unchanged here. Carrying out these identical steps leads to the final estimate.
\end{proof}
\medskip
\begin{proof}[Proof of \Cref{Theorem1}] 
The proof is divided into two main parts: first, we establish the existence and uniqueness of $u \in \X$ via the contraction mapping principle; 
second, we prove that the corresponding chemical gradient $\nabla \varphi$ belongs to $\Y$. 
Recall that since the chemical gradient $\nabla \varphi$ is functionally determined by the cell density $u$ (and, in the parabolic-parabolic case, also by the initial datum $\nabla \varphi_0$), the construction of $u$ naturally induces a corresponding chemical field. 

\medskip\noindent\smallbullet\textbf{Existence and uniqueness of $\boldsymbol{u}$.}
Let $C_{\At}$ and $C_{\olt}$ be the continuity constants of the bilinear operator $\At$ (see \Cref{Lemma:Continuity-A}) and the linear operator $\olt$, where $C_{\olt} = \widetilde{C}_{\olt} \tau^{\frac{\alpha-1}{\alpha}}\|\nabla \varphi_0\|_{\Y_0}$, (see \Cref{Continuity-L}), respectively.  

Choose $\epsilon > 0$ such that
\begin{equation*}
    \epsilon=\frac{1}{2 \max \left\{3C_{\At}, \widetilde{C}_{\olt} \tau^{\frac{\alpha-1}{\alpha}} \right\}}.
\end{equation*}
Then, under assumption \eqref{condition-geral} for \eqref{eq:parabolic-parabolic}, or assumption \eqref{condition-geral-elliptic-II} for \eqref{eq:parabolic-elliptic}, this choice of $\epsilon$ ensures that
\begin{equation}
    \label{condition-geral-II}
    4C_{\At}\! \left(\frac{3}{2} \|u_0\|_{\X_{0}}\!\right) + 2 \widetilde{C}_{\olt} \tau^{\frac{\alpha-1}{\alpha}} \|\nabla \varphi_{0}\|_{\Y_{0}} < 1.
\end{equation}

Setting $\delta = (3/2) \|u_0\|_{\X_{0}}$, we have 
\begin{equation}
    \label{condition-1}
    \|u_0\|_{\X_{0}} < \delta.
\end{equation}
Then, conditions \eqref{condition-1} and \eqref{condition-geral-II} imply
\begin{equation}
    \label{condition-2}
    0 < \delta <\frac{1-2C_{\olt}}{4C_{\At}}.
\end{equation}

By the definition of the norm in $\X_0$ and the choice $w_0 = K_t^\alpha * u_0$, we verify that conditions \eqref{condition-1} and \eqref{condition-2} are the hypotheses of \Cref{Lemma:Contraction}, guaranteeing that equation \eqref{eq:iterative-solution} admits a unique solution $ u \in \X$, which satisfies $\|u\|_{\X}\leq  2 \delta=3\|u_0\|_{\X_0}$.  

\medskip\noindent\smallbullet\textbf{Regularity of the chemical gradient.}
It remains to verify that the recovered chemical gradient belongs to the appropriate solution space. This is proved separately for the parabolic-elliptic and parabolic-parabolic systems. 
\begin{proof}[Proof of \Cref{Theorem1(a)}] 
From the definition of $\Bo$ and $\X$, we have 
\begin{equation*}
    \left|\Bo(u)(x,t) \right|
    \leq  C\|u\|_{\X}\int_{\mathbb{R}^d} |x-y|^{-(d-\alpha+1)} \big(t^{\frac{2(\alpha-1)}{\alpha}}+|y|^{2(\alpha-1)}\big)^{-1}  \di{y}. 
\end{equation*}
When $d=\alpha=2$, we decompose the integral above into three regions 
\begin{equation*}
    \begin{split}
        \left|\Bo(u)(x,t) \right|
        &\leq  C \|u\|_{\X}\Bigg( |x|^{-2} \int_{|x-y| \leq  |x|/2} |x-y|^{-1} \di{y} + |x|^{-1}  \int_{\{|x-y| > |x|/2\} \cap  \{|y| \leq  |x|/2\}}  \big(t+|y|^{2}\big)^{-1}\; \di{y} \\
        &\hspace{2.5cm}+\int_{\{|x-y| > |x|/2\} \cap  \{|y| >  |x|/2\}} |x-y|^{-3} \di{y}\Bigg) 
        \leq  C \|u\|_{\X} |x|^{-1}\left(1+ \ln{\left(1+\frac{|x|^{2}}{t}\right)}\right).
    \end{split}
\end{equation*}
Then, the temporal bound from \Cref{Lemma:Bt0-L-infty} and the above calculation yield 
\begin{equation*}
    \begin{split}
        \left|\Bo(u)(x,t) \right|
        &\leq  C \|u\|_{\X} \min\!\left\{t^{-\frac{1}{2}},\,|x|^{-1} \right\}\left(1+ \ln{\left(1+\frac{|x|^{2}}{t}\right)}\right)\\
        & \leq  C \|u\|_{\X} (t^{\frac{1}{2}}+|x|)^{-1}\left(1+ \ln{\left(1+\frac{|x|^{2}}{t}\right)}\right),
    \end{split}
\end{equation*}
from which follows 
\begin{equation*}
    \|\Bo(u)\|_{\Y_{\!(2,2)}}  \leq  C \|u\|_{\X}.
\end{equation*}

Otherwise, the bound $\big(t^{\frac{2(\alpha-1)}{\alpha}}+|y|^{2(\alpha-1)}\big)^{-1}\! \leq  |y|^{-2(\alpha-1)}$ together with  \Cref{Lemma:Integral-Estimate-x} gives 
\begin{equation}
    \label{Bound-B0-x}
    \left|\Bo(u)(x,t) \right|\leq  C\|u\|_{\X} |x|^{-(\alpha-1)}.
\end{equation}
Then, combining this spatial decay with the temporal estimate from \Cref{Lemma:Bt0-L-infty}, we obtain 
\begin{equation*}
    \|\Bo(u)\|_{\Y}  \leq  C \|u\|_{\X}.
\end{equation*}
Therefore, using the mild formulation \eqref{eq:Mild-solution-elliptic-phi} together with  $\|u\|_\X \leq  C \|u_0\|_{\X_0}$, we complete the proof.  
\end{proof} 
\begin{proof}[Proof of \Cref{Theorem1(b)}]
Combining the temporal estimate from \Cref{Lemma:Bt0-L-infty} with $\|u\|_\X \leq  C \|u_0\|_{\X_0}$, and estimate \eqref{Estimate-K-nabla-varphi-0-t}, we obtain 
\begin{equation}
    \label{Bound-nabla-varphi-t}
    |\nabla \varphi(x, t)|\leq   C \big(\|u_0\|_{\X_0}+\tau^{\frac{\alpha-1}{\alpha}} \|\nabla \varphi_{0}\|_{\Y{_0}}\big) t^{-\frac{\alpha-1}{\alpha}},
\end{equation}
where $C$ is a constant independent of $x$, $t$, and $\tau$. 

It remains to show the spatial decay $|\nabla \varphi(x, t)|\leq  C |x|^{-(\alpha-1)}$, for some constant $C$ independent of $x$ and $t$. 
For the first term in \eqref{eq:Mild-solution-parabolic-phi}, we use directly time-rescaled estimate \eqref{Es:module-Ktv0-mu} with $p=1$ to obtain
\begin{equation}
    \label{Bound-nabla-varphi0}
    |K^{\alpha}_{t/\tau} * \nabla \varphi_{0}| \leq  C  \|\nabla \varphi_{0}\|_{\Y_{0}} |x|^{-(\alpha-1)},
\end{equation}
with $C$ independent of $x$, $t$ and $\tau$. 

We next estimate the nonlinear contribution $\Bt(u)$. We distinguish the exceptional case $d=\alpha=2$ from the remaining cases.

Assume first that $d=\alpha=2$. Using \eqref{Es:module-u} and \eqref{Es:Lambda-nu-D-gamma_K} with $\nu+|\gamma|=1$, we obtain
\begin{equation*}
    \left|\Bt(u)(x,t)\right| \leq  C \|u\|_\X \bigg(\int_{0}^{t} \frac{1}{\tau} \left(\frac{t-s}{\tau}\right)^{-\frac{3}{2}\left(1-\frac{1}{p}\right)} \, s^{-1+\frac{1}{q}} \di{s}\bigg) \bigg(\int_{\Rd} |x-y|^{-\frac{3}{p}} |y|^{-\frac{2}{q}} \di{y}\bigg),
\end{equation*}
which holds for any $\tau >0$ and $1 \leq  p$, $q \leq  \infty$.  
Choosing $p=2$, $q=4/3$, and applying \Cref{Lemma:Integral-Estimate-t,Lemma:Integral-Estimate-x}, we obtain 
\begin{equation}
    \label{Bound-Bt-x-1}
     \left|\Bt(u)\right|(x,t) \leq  C \tau^{-1/4} \|u\|_\X  |x|^{-1}.
\end{equation}

We now consider the remaining cases, using the kernel estimate 
\begin{equation*}
    |\nabla K^{\alpha}_{(t-s)/\tau}(x)|\leq C \left(\tau^{-1/\alpha}\left(t-s\right)^{1/\alpha}+|x|\right)^{-(d+1)}
\end{equation*}
together with \eqref{Es:module-u} with $p=1$, to obtain 
\begin{equation}
    \label{eq:Bound-Bt-estimate-1}
    \left|\Bt u(x, t)\right| \leq C \|u\|_\X \int_{0}^{t} \int_{\Rd} \tau^{-1}  \left(\tau^{-1/\alpha}\left(t-s\right)^{1/\alpha}+|x-y|\right)^{-(d+1)} |y|^{-2(\alpha-1)} \di{y} \di{s}.
\end{equation}
Since $0<\alpha<d+1$, \Cref{Lemma:Table-of-integrals} gives
\begin{equation}
    \label{eq:Bound-Bt-estimate-2}
    \int_{0}^{\infty} \tau^{-1}\left(\tau^{-1/\alpha}|s|^{1/\alpha}+|x-y|\right)^{-(d+1)} \di{s}
    =\frac{\Gamma\left(\alpha\right) \Gamma\left(1+d-\alpha\right)}{\Gamma(1+d)} \frac{\alpha}{|x-y|^{d-(\alpha-1)}}.
\end{equation}
In particular, the right-hand side is independent of $\tau$.

Therefore, by Fubini's theorem, we first integrate the right-hand side of \eqref{eq:Bound-Bt-estimate-1} with respect to $s$, and, by the positivity of the integrand, we extend the time integral to $(0,\infty)$ and apply \eqref{eq:Bound-Bt-estimate-2}.  This yields 
\begin{equation*}
    \left|\Bt u(x, t)\right| \leq C \|u\|_\X \int_{\Rd} |x-y|^{-d+(\alpha-1)} |y|^{-2(\alpha-1)} \di{y}.
\end{equation*}
Finally, applying \Cref{Lemma:Integral-Estimate-x}, we obtain 
\begin{equation}
    \label{Bound-Bt-x-2}
     \left|\Bt(u)\right|(x,t) \leq  C \|u\|_\X  |x|^{-(\alpha-1)},
\end{equation}
where $C$ is independent of $x$, $t$, and $\tau$.

Then, recalling again that $\|u\|_\X \leq  C \|u_0\|_{\X_0}$, we conclude from \eqref{Bound-nabla-varphi0} and \eqref{Bound-Bt-x-1} that, when $d=\alpha=2$, 
\begin{equation}
    \label{Bound-nabla-varphi-x-1}
     \left|\nabla \varphi(x,t)\right| \leq  C \big(\tau^{-1/4} \|u_0\|_{\X_0} +\|\nabla \varphi_{0}\|_{\Y_{0}}\big) |x|^{-1}.  
\end{equation}
For the remaining cases, combining \eqref{Bound-nabla-varphi0} and \eqref{Bound-Bt-x-2} gives
\begin{equation}
    \label{Bound-nabla-varphi-x-2}
     \left|\nabla \varphi(x,t)\right| \leq  C \big(\|u_0\|_{\X_0} +\|\nabla \varphi_{0}\|_{\Y_{0}} \big) |x|^{-(\alpha-1)}.  
\end{equation}

Finally, combining the temporal estimate \eqref{Bound-nabla-varphi-t} with the corresponding spatial estimate \eqref{Bound-nabla-varphi-x-1} or \eqref{Bound-nabla-varphi-x-2}, we conclude that $\nabla\varphi\in\Y$ and obtain the bound stated in \Cref{Theorem1(b)}.
\end{proof}
This completes the proof of \Cref{Theorem1}.  
\end{proof}
\section{Regularity Properties of Solutions} \label{sec:Properties-Solutions}

To complete the analysis of systems~\eqref{eq:parabolic-elliptic} and \eqref{eq:parabolic-parabolic}, we now investigate the regularity properties of their solutions constructed in \Cref{Theorem1}. 
We begin by examining their spatial regularity and subsequently study their behavior in time. 
The results obtained in this section extend those established by \citet{Biler-On-parabolic-elliptic-limit-doubly-parabolic}.
\begin{proposition}[\textbf{Spatial regularity of solutions}] \label[proposition]{Prop:Spatial-Regularity}
    Let $d \ge 2$, $\alpha \in (1,2]$, and let $r$ be as in \eqref{Definition:Value-r}.  
    There exists $\epsilon_r>0$, with $0<\epsilon_r\leq  \epsilon$ (where $\epsilon$ is the constant from \Cref{Theorem1}), such that the following holds. 
    \begin{propositionnum}
        \item \label{prop1-elliptic}
        If ~$\|u_0\|_{\X_0} < \epsilon_r$, then the solution $u$ of the parabolic-elliptic system \eqref{eq:parabolic-elliptic} constructed in \Cref{Theorem1(a)} satisfies, for every $t>0$, 
        \begin{align}
            \label{Es:nabla_u-Lpq-PE}
             \left\|\nabla u(t)\right\|_{L^{r,\infty}}\leq  C \|u_0\|_{\X_0} t^{\frac{d}{\alpha} \frac{1}{r}-\frac{2\alpha-1}{\alpha}},
        \end{align}
        where $C=C(r,\alpha,d)$ is independent of $t$ and $\tau$.
        \item \label{prop1-parabolic}
        If ~$\|u_0\|_{\X_0} + \|\nabla \varphi_0\|_{\Y_0} < \epsilon_r$, then the solution $(u,\nabla\varphi)$ of the parabolic-parabolic system \eqref{eq:parabolic-parabolic} constructed in \Cref{Theorem1(b)} satisfies, for every $t>0$,
        \begin{equation}
            \label{Es:nabla_u-Lpq-PP}
            \left\|\nabla u(t)\right\|_{L^{r,\infty}}\leq  C \|u_0\|_{\X_0} t^{\frac{d}{\alpha} \frac{1}{r}-\frac{2\alpha-1}{\alpha}},
        \end{equation}
        where $C=C(r,\alpha, d)$ is independent of $t$ and $\tau$. 
        \item[] \quad Moreover, for every $q$ satisfying $d/(\alpha-1)<q<\infty$, there exists $\epsilon_{r,q}>0$, with $0<\epsilon_{r,q}\leq\epsilon_r$, such that, if $\|u_0\|_{\X_0} +\|\nabla\varphi_0\|_{\Y_0} <\epsilon_{r,q}$, then, for every $t>0$, 
        \begin{equation}
            \label{Es:nabla_nabla-varphi}
            \left\|\Delta \varphi(t)\right\|_{L^{q,\infty}}\leq  C[(1+\tau^{\frac{2-\alpha}{\alpha}})\|u_0\|_{\X_0} +\tau^{1-\frac{d}{\alpha} \frac{1}{q}} \|\nabla \varphi_{0}\|_{\Y{_0}} ] t^{\frac{d}{\alpha}\frac{1}{q}-1}, 
        \end{equation}
        where $C=C(q,\alpha,d)$ is independent of $t$ and $\tau$.
    \end{propositionnum}
\end{proposition}
\begin{proof}
The estimates \eqref{Es:nabla_u-Lpq-PE} and \eqref{Es:nabla_u-Lpq-PP} are obtained via a contraction mapping argument, following the same strategy as in the proof of \Cref{Theorem1}, in a function space that additionally controls the spatial gradient of the solution. 
To this end, we introduce the subspace $\X_r\subset \X$ defined by $\X_r=\left\{v\in \X \colon \nabla v \in \XA \right\}$, equipped with the norm $\|v\|_{\X_r} \coloneqq \|v\|_{\X} + \|\nabla v\|_{\XA}$, where $\XA$ and its norm are as in \Cref{Definition:Functional-spaces-Auxiliary}.

\medskip\noindent\smallbullet\textbf{Estimate of the initial datum evolution.} 
We use the semigroup property of $K^{\alpha}_t$ together with estimates \eqref{Es:nabla_K-convolution-Lpq} and \eqref{Es:Lpq-Ktu0} to deduce 
\begin{align}
    \|\nabla K^{\alpha}_{t}* u_0\|_{L^{r,\infty}} &= \|\nabla K^{\alpha}_{t/2} *( K^{\alpha}_{t/2}* u_0)\|_{L^{r,\infty}} \nonumber \\
    &\leq  C t^{\frac{d}{\alpha} \frac{1}{r}-\frac{2\alpha-1}{\alpha}}\|u_0\|_{\X_{0}}. \label{eq:nabla-Kt-u0-Lr-norm}
\end{align}
Hence $w_0=K^{\alpha}_{t}* u_0$ belongs to $\X_r$.

\medskip\noindent\smallbullet\textbf{Continuity of  $\At$.}
We next prove that the bilinear operator $\At$ defined in \eqref{Definition-At} extends continuously as $\At \colon \X_r \times \X_r \to \X_r$. Since the $\X$-norm of $\At$ is already provided by \Cref{Lemma:Continuity-A}, it remains to control the $\XA$-norm of $\nabla \At(u,v)(t)$ for $u$, $v\in \X_r$.
Splitting the time interval at $t/2$, we obtain, for $1<r< \infty$,
\begin{equation*}
    \begin{split}
        \|\nabla \At(u,v)(t)\|_{L^{r,\infty}} & \leq  \int_{0}^{t/2}  \left\|\nabla \nabla K^{\alpha}_{t-s} u(s) (\Bt(v)(s))\right\|_{L^{r,\infty}}\di{s} \\
        & \qquad \qquad + \int_{t/2}^{t}  \left\| \nabla K^{\alpha}_{t-s} \nabla (u(s) \Bt(v)(s)) \right\|_{L^{r,\infty}} \di{s}  
        = I_1+I_2. 
    \end{split}
\end{equation*}

To estimate $I_1$,  we use \eqref{Es:general-K-convolution-Lpq} combined with the product estimate \eqref{eq:bilinear-2}  to get
\begin{equation*}
    \begin{split}
        I_1 &\leq  C \int_{0}^{t/2}  (t-s)^{-\frac{2}{\alpha}} s^{\frac{d}{\alpha}\frac{1}{r}-\frac{3(\alpha-1)}{\alpha}} \|u\|_\X \|v\|_\X \di{s} \\
        &  \leq  C t^{\frac{d}{\alpha} \frac{1}{r}-\frac{2\alpha-1}{\alpha}}  \|u\|_{\X_r} \|v\|_{\X_r}, 
    \end{split}
\end{equation*}
where the time integral is finite since $r< d/(\alpha-1)$.

To estimate $I_2$, we use $ \nabla (u\Bt(v))= (\nabla u)\Bt(v) + u \nabla\Bt(v)$, together with $\nabla \Bt(u) = \Bt(\nabla u)$.
Applying estimates \eqref{eq:bilinear-1} and \eqref{eq:bilinear-3}, we obtain 
\begin{align*}
    \| \nabla  (u\Bt(v))(s) \|_{L^{r,\infty}} 
    & \leq   C \left(\left\| \nabla u\right\|_{L^{r,\infty}} \|v\|_{\X}s^{-\frac{\alpha-1}{\alpha}} +\|u\|_{\X} \left\|  \nabla v\right\|_{\XA} s^{\frac{d}{\alpha}\frac{1}{r}-\frac{3\alpha-2}{\alpha}}  \right) \\
    &\leq   C s^{\frac{d}{\alpha} \frac{1}{r}-\frac{3\alpha-2}{\alpha}} \left(\left\| \nabla u \right\|_{\XA} \|v\|_{\X}+\|u\|_{\X} \left\|  \nabla v\right\|_{\XA} \right), 
\end{align*}
which implies 
\begin{equation}
    \label{eq:1}
    \| \nabla (u\Bt(v))(s) \|_{L^{r,\infty}} 
    \leq   C s^{\frac{d}{\alpha} \frac{1}{r}-\frac{3\alpha-2}{\alpha}} \left\|  u\right\|_{\X_r} \left\| v\right\|_{\X_r}.  
\end{equation}

Now, combining this inequality with estimate \eqref{Es:nabla_K-convolution-Lpq}, we find 
\begin{equation*}
    \begin{split}
        I_2 &\leq  C \int_{t/2}^{t}  (t-s)^{-\frac{1}{\alpha}} s^{\frac{d}{\alpha} \frac{1}{r}-\frac{3\alpha-2}{\alpha}}  \|u\|_{\X_r} \|v\|_{\X_r} \di{s} \\
        &  \leq  C t^{\frac{d}{\alpha} \frac{1}{r}-\frac{2\alpha-1}{\alpha}}  \|u\|_{\X_r} \|v\|_{\X_r}. 
    \end{split}
\end{equation*}
Hence, we obtain
\begin{equation*}
    \operatorname*{ess\,sup}_{t>0} ~ t^{-\left(\frac{d}{\alpha} \frac{1}{r}-\frac{2\alpha-1}{\alpha}\right)} \|\nabla \At(u,v)(t)\|_{L^{r,\infty}} \leq  C\|u\|_{\X_r} \|v\|_{\X_r}.
\end{equation*}
Therefore, together with the bound on $\| \At(u,v) \|_{\X}$ from \Cref{Lemma:Continuity-A}, this estimate proves the claim on $\At$. 

\medskip\noindent\smallbullet\textbf{Continuity of  $\olt$.} 
When $\tau=0$, we have $\olt\equiv0$, and there is nothing to prove. Then, suppose now that $\tau>0$. We now show that the linear operator $\olt$, defined in \eqref{Definition-L}, extends continuously to $\olt \colon \X_r \to \X_r$. For that, we estimate the norm of ~$\nabla \olt(u)(t)$ for $u \in \X_r$.  
For such $u$, analogously to \Cref{Remark:Bilinear-Estimates-I}, H\"older's inequality in weak spaces combined with estimate \eqref{Estimate-K-nabla-varphi-0-t} yields
\begin{align}
    & \left\|u(s)\, (K^{\alpha}_{s/\tau} * \nabla \varphi_{0})(s)\right\|_{L^{r,\infty}} \leq  C \tau^{\frac{\alpha-1}{\alpha}} \|\nabla \varphi_{0}\|_{\Y{_0}} \, \left\|  u\right\|_{\X}  s^{\frac{d}{\alpha}\frac{1}{r}-\frac{3(\alpha-1)}{\alpha}}, \label{eq:bilinear-L-1} \\[0.4ex]
    &\left\|\nabla u(s)\, (K^{\alpha}_{s/\tau} * \nabla \varphi_{0})(s)\right\|_{L^{r,\infty}} \leq  C \tau^{\frac{\alpha-1}{\alpha}} \|\nabla \varphi_{0}\|_{\Y{_0}} \, \left\|\nabla  u(s)\right\|_{L^{r,\infty}}  s^{-\frac{\alpha-1}{\alpha}}, \label{eq:bilinear-L-2}
\end{align}
where, for the last inequality, we also used estimate \eqref{Es:u-Lpq}.

Next,  using the semigroup property of the fractional heat kernel $K^{\alpha}_t$ and \eqref{Es:nabla_K-convolution-Lpq}, we deduce
\begin{equation*}
    \begin{split}
         \|\nabla K^{\alpha}_{s/\tau} * \nabla \varphi_{0} \|_{L^{\infty}} &= \|\nabla K^{\alpha}_{s/(2\tau)} *K^{\alpha}_{s/(2\tau)}* \nabla \varphi_{0}\|_{L^{\infty}}\\ 
         &\leq  C   \| K^{\alpha}_{s/(2\tau)}* \nabla \varphi_{0}\|_{L^{\infty}} \left(\frac{s}{\tau}\right)^{-\frac{1}{\alpha}}.
    \end{split}
\end{equation*}
Hence, from \eqref{Es:Lpq-Ktv0}, we obtain
\begin{equation}
    \label{Estimate-nabla-k-nabla-varphi0}
    \|\nabla K^{\alpha}_{s/\tau} * \nabla \varphi_{0} \|_{L^{\infty}}\leq  C \tau \|\nabla \varphi_{0}\|_{\Y{_0}}  s^{-1}.
\end{equation}
 
Now, from H\"older's inequality for weak spaces and estimates \eqref{Estimate-nabla-k-nabla-varphi0} and \eqref{Es:u-Lpq}, we obtain 
\begin{equation*}
    \begin{split}
        \big\| (u \nabla K^{\alpha}_{s/\tau} * \nabla \varphi_{0} )(s)\big \|_{L^{r,\infty}} & \leq  C \big\|\nabla K^{\alpha}_{s/\tau} * \nabla \varphi_{0}\big\|_{L^{\infty}} \big\|u(s)\big\|_{L^{r,\infty}} \\
        &\leq  C \tau \|\nabla \varphi_{0}\|_{\Y{_0}} \|u\|_\X s^{\frac{d}{\alpha}\frac{1}{r}-\frac{3\alpha-2}{\alpha}}. 
    \end{split}
\end{equation*}
Then, combining this with estimate \eqref{eq:bilinear-L-2}, we obtain 
\begin{equation}
    \label{eq:bilinear-L-3}
    \big\| \nabla(u K^{\alpha}_{s/\tau} * \nabla \varphi_{0} )(s)\big \|_{L^{r,\infty}} \leq  C \! \left(\tau+\tau^{\frac{\alpha-1}{\alpha}}\right) \|\nabla \varphi_{0}\|_{\Y{_0}} \|u\|_{\X_r} s^{\frac{d}{\alpha}\frac{1}{r}-\frac{3\alpha-2}{\alpha}}. 
\end{equation} 

Note that bound \eqref{eq:bilinear-L-1} and \eqref{eq:bilinear-L-3} share the same structure as those above for $\|u(s) (\Bt(v)(s))\|_{L^{r,\infty}}$ and $\|\nabla (u(s) \Bt(v)(s))\|_{L^{r,\infty}}$, respectively, differing only in the constant.  

Since the subsequent steps -- involving the application of the fractional heat semigroup $\nabla K^{\alpha}_{t-s}$ and time integration -- rely solely on these pointwise structures, the argument above applies unchanged here. Carrying out these identical steps, we conclude the claim.

\medskip\noindent\smallbullet\textbf{Existence and uniqueness of $\boldsymbol{u}$.} 
The preceding estimates show that the fixed-point map used in the proof of \Cref{Theorem1} is well defined on $\X_r$. 
Then, proceeding as in the proof of \Cref{Theorem1}, we set $\delta_r=(3/2)\|w_0\|_{\X_r}$. For $\epsilon_r>0$ sufficiently small, the smallness assumptions of the proposition ensure that $\|w_0\|_{\X_r}<\delta_r <(1-2C_{\olt,r})/4C_{\At,r}$,  where $C_{\At,r}$ and $C_{\olt,r}$ denote the continuity constants of $\At$ and $\olt$ in $\X_r$, respectively, established above. 
Thus, \Cref{Lemma:Contraction} yields a unique fixed point $u\in \X_r\hookrightarrow\X$ of \eqref{eq:iterative-solution}, satisfying $\|u\|_{\X_r} \leq 3\|w_0\|_{\X_r}$.   

Finally, by \eqref{eq:nabla-Kt-u0-Lr-norm} and the definition of $\X_r$, we have $\|w_0\|_{\X_r}\leq C_{0,r}\|u_0\|_{\X_0},$ where $C_{0,r}>0$ depends only on $r$, $\alpha$, and $d$, yielding \eqref{Es:nabla_u-Lpq-PE} and \eqref{Es:nabla_u-Lpq-PP}.

\medskip\noindent\smallbullet\textbf{Regularity of the chemical gradient.} 
Considering the mild formulation \eqref{eq:Mild-solution-parabolic-phi},  we prove estimate \eqref{Es:nabla_nabla-varphi}.
Fix $q>d/(\alpha-1)$ and choose $\wp$ such that $1/\wp=(\alpha-1)/d+1/(2q)$. Taking $\epsilon_{r,q} = \min\{\epsilon_r,\epsilon_{\wp(q)}\}$, the preceding argument also yields the gradient estimate for $u$ in $L^{\wp,\infty}$ and  
\begin{equation}
    \label{eq:nabla-u-p(q)}
    \|\nabla u(s)\|_{L^{\wp,\infty}}\leq C\|u_0\|_{\X_0} s^{-1+\frac{d}{2\alpha q}}.
\end{equation}
First, arguing as in \eqref{Estimate-nabla-k-nabla-varphi0}, we obtain  
\begin{equation}
    \label{Estimate-nabla-k-nabla-varphi0-2}
    \|\nabla \cdot  K^{\alpha}_{t/\tau} * \nabla \varphi_{0} \|_{L^{q,\infty}} \leq  C \tau^{1-\frac{d}{\alpha} \frac{1}{q}} \|\nabla \varphi_{0}\|_{\Y{_0}}  t^{\frac{d}{\alpha} \frac{1}{q}-1}.
\end{equation}

Next, we split the time integral of $~ \nabla \cdot  \Bt(u)$ into two parts: 
\begin{equation*}
    \nabla \cdot  \Bt(u)  =   \int_{0}^{t/2} \frac{1}{\tau}  \Delta K^{\alpha}_{\frac{t-s}{\tau}}*u(s) \di{s} + \int_{t/2}^{t} \frac{1}{\tau}  \nabla K^{\alpha}_{\frac{t-s}{\tau}}*\nabla u(s)\di{s}  \equiv I_1+I_2.  
\end{equation*}

To estimate $\|\,I_1 \,\|_{L^{q,\infty}}$,  we use \eqref{Es:general-K-convolution-Lpq} together with   estimate \eqref{Es:u-Lpq} to obtain  
\begin{equation*}
    \begin{split}
        \|\,I_1\,\|_{L^{q,\infty}} 
        &\leq  C\|u\|_\X \int_{0}^{t/2} \frac{1}{\tau} \left(\frac{t-s}{\tau}\right)^{- \frac{2}{\alpha}} \,  s^{-\frac{2(\alpha-1)}{\alpha}+\frac{d}{\alpha}\frac{1}{q}} \di{s} \\
        &\leq  C\|u_0\|_{\X_0} \tau^{\frac{2-\alpha}{\alpha}} t^{\frac{d}{\alpha}\frac{1}{q}-1},
    \end{split}
\end{equation*}
where $C>0$ is a constant independent of $\tau$.

To estimate $\|\,I_2\,\|_{L^{q,\infty}}$, if $\tau \geq 1/2$, we combine \eqref{Es:nabla_K-convolution-Lpq} with \eqref{eq:nabla-u-p(q)} to obtain
\begin{equation*}
    \begin{split}
    \|I_2\|_{L^{q,\infty}}&\leq C\|u_0\|_{\X_0}\tau^{-\frac{d}{2\alpha q}}
    \int_{t/2}^{t}(t-s)^{-1+\frac{d}{2\alpha q}} s^{-1+\frac{d}{2\alpha q}}\di{s}\\
    &\leq C\|u_0\|_{\X_0} t^{\frac{d}{\alpha}\frac{1}{q}-1},
    \end{split}
\end{equation*}
where $C$ independent of $\tau$. 
If $ 0 < \tau < 1/2$, we split $I_2=I_{2,1}+I_{2,2}$, where
\begin{equation*}
    I_{2,1}=\int_{t/2}^{t-\tau t}\frac{1}{\tau}\nabla \cdot \nabla K^\alpha_{\frac{t-s}{\tau}}*u(s)\di{s}\ \text{ and } \
    I_{2,2}=\int_{t-\tau t}^{t}\frac{1}{\tau}\nabla K^\alpha_{\frac{t-s}{\tau}}*\nabla u(s)\di{s}.
\end{equation*}
For $I_{2,1}$, applying \eqref{Es:general-K-convolution-Lpq} with $p=d/(\alpha-1)$, together with \eqref{Es:u-Lpq}, we obtain
\begin{equation*}
    \begin{split}
        \|I_{2,1}\|_{L^{q,\infty}}
        &\leq C\|u\|_\X\tau^{\frac{1}{\alpha}-\frac{d}{\alpha}\frac{1}{q}}
        \int_{t/2}^{t-\tau t}(t-s)^{-\frac{\alpha+1}{\alpha}+\frac{d}{\alpha}\frac{1}{q}}s^{-\frac{\alpha-1}{\alpha}}\di{s}\\
        &\leq C\|u\|_\X \tau^{\frac{1}{\alpha} -\frac{d}{\alpha}\frac{1}{q}}
        t^{-\frac{\alpha-1}{\alpha}} (\tau t)^{-\frac{1}{\alpha} +\frac{d}{\alpha}\frac{1}{q}}\\
        &\leq C\|u_0\|_{\X_0} t^{\frac{d}{\alpha}\frac{1}{q}-1},
    \end{split}
\end{equation*}
where the time integral is controlled
since $q>d/(\alpha-1)\geq d$.
The estimate of $I_{2,2}$ follows by the same argument as in the case $\tau\geq 1/2$, noting that the integration interval has length $\tau t$. Indeed, 
\begin{equation*}
    \begin{split}
        \|I_{2,2}\|_{L^{q,\infty}}
        &\leq C\|u_0\|_{\X_0} \tau^{-\frac{d}{2\alpha q}}\int_{t-\tau t}^{t}(t-s)^{-1+\frac{d}{2\alpha q}} s^{-1+\frac{d}{2\alpha q}}\di{s}\\ 
        &\leq C\|u_0\|_{\X_0} t^{\frac{d}{\alpha}\frac{1}{q}-1}.
    \end{split}
\end{equation*}
Collecting these estimates yields
\begin{equation*}
    \|\nabla \cdot \Bt(u)\|_{L^{q,\infty}}\leq  C(1+\tau^{\frac{2-\alpha}{\alpha}})\|u_0\|_{\X_0}  t^{\frac{d}{\alpha}\frac{1}{q}-1}
\end{equation*}
for all $d/(\alpha-1)<q<\infty$, with $C$ independent of $t$ and $\tau$. 

Finally, combining this estimate with \eqref{Estimate-nabla-k-nabla-varphi0-2}, we obtain \eqref{Es:nabla_nabla-varphi}.
\end{proof}
 
The following proposition establishes the H\"older regularity in time of solutions to \eqref{eq:parabolic-parabolic} and \eqref{eq:parabolic-elliptic} in weak spaces. 
\begin{proposition}[\textbf{Temporal Regularity of Solutions}] \label[proposition]{Prop:Temporal-Regularity}
    Let $d \ge 2$, $\alpha \in (1,2]$, and let $r$ be as in \eqref{Definition:Value-r}. Then the following statements hold. 
    \begin{propositionnum}
        \item  Let $u$ be the solution of the parabolic-elliptic system \eqref{eq:parabolic-elliptic} satisfying the assumptions of \Cref{prop1-elliptic}. Then, for all $0<t_*<t$, 
        \begin{equation*} 
            \|u(t)-u(t_*)\|_{L^{r,\infty}}\leq   C t^{\frac{2-\alpha}{\alpha}} (t-t_*)^{1-\frac{1}{\alpha}} (t_*)^{\frac{d}{\alpha}\frac{1}{r}-\frac{2\alpha-1}{\alpha}},
        \end{equation*}
        where $C=C(u_0, \, \alpha, \, d, \,r)$  is independent of $t$ and $t_*$.
        \item Let $(u,\nabla\varphi)$ be the solution of the parabolic-parabolic system \eqref{eq:parabolic-parabolic} satisfying the assumptions of \Cref{prop1-parabolic}. Then, for all $0<t_*<t$, 
        \begin{equation*} 
            \|u(t)-u(t_*)\|_{L^{r,\infty}}\leq   C \big[1+\big(\tau+\tau^{1-\frac{1}{\alpha}}\big) \|\nabla \varphi_{0}\|_{\Y{_0}} \big] t^{\frac{2-\alpha}{\alpha}} (t-t_*)^{1-\frac{1}{\alpha}} (t_*)^{\frac{d}{\alpha}\frac{1}{r}-\frac{2\alpha-1}{\alpha}},
        \end{equation*}
        where $C=C(u_0, \, \alpha, \, d, \,r)$  is independent of $t$, $t_*$, and $\tau$.
    \end{propositionnum}
\end{proposition}
\begin{proof} 
From \eqref{eq:iterative-solution}, we write, for $0<t_*<t$,
\begin{equation*}
    \|u(t)-u(t_*)\|_{L^{r,\infty}} \leq  \|w_0(t)-w_0(t_*)\|_{L^{r,\infty}} + \|\At(u,u)(t)-\At(u,u)(t_*)\|_{L^{r,\infty}} + \|\olt(u)(t)-\olt(u)(t_*)\|_{L^{r,\infty}}.  
\end{equation*}

Next, we estimate each term separately.

\medskip\noindent\smallbullet\textbf{Step 1.}
Using the semigroup property of $K^{\alpha}_t$ and the identity  $\int_{\Rd}K^{\alpha}_{t} \di{x}=1$,  we write 
\begin{equation*}
    \begin{split}
        K^{\alpha}_{t}* u_0(x)-K^{\alpha}_{t_*}* u_0(x)
        &= \int_{\Rd} K^{\alpha}_{t-t_*}(y) \left(K^{\alpha}_{t_*}* u_0\right)\!(x-y)~ \di{y}-\left(K^{\alpha}_{t_*}* u_0\right)\!(x) \\
        &=\int_{\Rd} \left[ (K^{\alpha}_{t_*}* u_0)(x-y)-(K^{\alpha}_{t_*}* u_0)(x)\right] K^{\alpha}_{t-t_*}(y)\,\di{y}.
    \end{split}
\end{equation*}
Applying the mean value theorem yields 
\begin{equation*}
    K^{\alpha}_{t}* u_0(x)-K^{\alpha}_{t_*}* u_0(x)=-\int_{\Rd}\!\!\int_0^1\nabla K^{\alpha}_{t_*}* u_0(x-\theta y)\cdot y K^{\alpha}_{t-t_*}(y)\,\di{y}\,\di{\theta},
\end{equation*}
which give us
\begin{equation*}
    \|K^{\alpha}_{t}* u_0-K^{\alpha}_{t_*}* u_0\|_{L^{r,\infty}} \leq  C  \|y K^{\alpha}_{t-t_*}\|_{L^1} \|\nabla K^{\alpha}_{t_*}* u_0\|_{L^{r,\infty}}.
\end{equation*}

From \Cref{Lemma:Inequality-2005}, we have $\|y K^{\alpha}_{t-t_*}\|_{L^1}\leq  C(t-t_*)^{\frac{1}{\alpha}}$, where $C$ depends only on $\alpha$ and the space dimension $d$. 
Then,  combining this with estimate \eqref{eq:nabla-Kt-u0-Lr-norm}, we obtain 
\begin{equation*}
    \|w_0(t)-w_0(t_*)\|_{L^{r,\infty}} \leq  C \|u_0\|_{\X_{0}} (t-t_*)^{\frac{1}{\alpha}}   (t_*)^{\frac{d}{\alpha}\frac{1}{r}-\frac{2\alpha-1}{\alpha}}.
\end{equation*}

\medskip\noindent\smallbullet\textbf{Step 2.}
We decompose $\At(u,u)(t)-\At(u,u)(t_*)$ as follows: 
\begin{equation*} 
    \int_0^{t_*}\left(\nabla K^{\alpha}_{t_*-s}-\nabla K^{\alpha}_{t-s}\right)*\left(u\Bt(u)\right)(s)\,\di{s}-\int_{t_*}^t \nabla K^{\alpha}_{t-s}*\left(u\Bt(u)\right)(s)\,\di{s} = I_1+I_2.
\end{equation*}
To estimate $I_1$, note that, from the semigroup property, we express the difference of kernels as:  
\begin{equation*}
    \nabla K^{\alpha}_{t_*-s} - \nabla K^{\alpha}_{t-s}= -\left(K^{\alpha}_{t-t_*} - \delta_0\right) * \nabla K^{\alpha}_{t_*-s} = -\int_0^{t-t_*} \partial_\upsilon (K^{\alpha}_\upsilon * \nabla K^{\alpha}_{t_*-s})  \di{\upsilon},
\end{equation*}
where $\delta_0$ is the Dirac delta distribution. 
Moreover, using the fractional heat equation $\partial_\upsilon K^{\alpha}_\upsilon = -\Lambda^\alpha K^{\alpha}_\upsilon$, where $\Lambda = (-\Delta)^{1/2}$, we get
\begin{equation*}
    \nabla K^{\alpha}_{t_*-s}- \nabla K^{\alpha}_{t-s} = \int_0^{t-t_*} \Lambda^\alpha K^{\alpha}_\upsilon * \nabla K^{\alpha}_{t_*-s}  \di{\upsilon} = \int_0^{t-t_*} \Lambda K^{\alpha}_\upsilon * \Lambda^{\alpha-1} \nabla K^{\alpha}_{t_*-s}  \di{\upsilon}.
\end{equation*}
Substituting this into the expression for $I_1$ and interchanging integrals (justified by Fubini's Theorem) yields
\begin{equation*}
    I_1 = \int_0^{t-t_*} \Lambda K^{\alpha}_\upsilon * \left[ \int_0^{t_*} \Lambda^{\alpha-1} \nabla K^{\alpha}_{t_*-s} * \left(u \Bt (u)\right)(s) \di{s} \right] \di{\upsilon}.
\end{equation*}
Then, using \eqref{Es:general-K-convolution-Lpq}, we deduce 
\begin{equation*}
    \begin{split}
        \|I_{1}\|_{L^{r,\infty}} 
        &\leq  C \left(\int_{0}^{t-t_*} \upsilon^{-\frac{1}{\alpha}} ~ \di{\upsilon} \right)   \left(\int_0^{t_*} \|\Lambda^{\alpha-1} \nabla K^{\alpha}_{t_*-s}*\left(u\Bt(u)\right)(s)\|_{L^{r,\infty}}\,\di{s}\right)\\
        &\leq  C(t-t_*)^{1-\frac{1}{\alpha}} \int_0^{t_*} \|\Lambda^{\alpha-1} \nabla K^{\alpha}_{t_*-s}*\left(u\Bt(u)\right)(s)\|_{L^{r,\infty}}\,\di{s}\\
        &= C(t-t_*)^{1-\frac{1}{\alpha}} (I_{1,1}+I_{1,2}),
    \end{split}
\end{equation*}
where $I_{1,1}$ and $I_{1,2}$ are obtained splitting the integral at $s=t_*/2$.

For $I_{1,1}$, we use \eqref{Es:general-K-convolution-Lpq} and estimate \eqref{eq:bilinear-2}, to get 
\begin{equation*}
    \begin{split}
        I_{1,1} 
        &\leq  C \|u\|_\X^2 \int_0^{\frac{t_*}{2}} (t_*-s)^{-1} s^{\frac{d}{\alpha}\frac{1}{r}-\frac{3(\alpha-1)}{\alpha}} \,\di{s} \\
        &\leq  C \|u\|_{\X_r}^2 (t_*)^{\frac{d}{\alpha}\frac{1}{r}-\frac{3(\alpha-1)}{\alpha}}
    \end{split}
\end{equation*}
for all $\alpha \in (1,2]$, since $r< d/(\alpha-1)$. 

For ~$I_{1,2}$, we combine estimate \eqref{Es:general-K-convolution-Lpq} with the bound \eqref{eq:1}  with $u=v$. Then, we get 
\begin{equation*}
    I_{1,2}
    \leq  C  \left\|   u\right\|_{\X_r}^2\int_{\frac{t_*}{2}}^{t_*} (t_*-s)^{-\frac{\alpha-1}{\alpha}} s^{\frac{d}{\alpha} \frac{1}{r}-\frac{3\alpha-2}{\alpha}} \,\di{s} \leq  C \left\|   u\right\|_{\X_r}^2 (t_*)^{\frac{d}{\alpha}\frac{1}{r}-\frac{3(\alpha-1)}{\alpha}}. 
\end{equation*} 

For  $I_2$,  we use estimates \eqref{Es:nabla_K-convolution-Lpq} and \eqref{eq:bilinear-2} to obtain  
\begin{equation*}
     \begin{split}
        \|I_2\|_{L^{r,\infty}}
        & \leq  C \|u\|_\X^2 \int_{t_*}^t (t-s)^{-\frac{1}{\alpha}}s^{\frac{d}{\alpha}\frac{1}{r}-\frac{3(\alpha-1)}{\alpha}} \,\di{s} \\
        &\leq  C \|u\|_{\X_r}^2  (t-t_*)^{1-\frac{1}{\alpha}}(t_*)^{\frac{d}{\alpha}\frac{1}{r}-\frac{3(\alpha-1)}{\alpha}}.
     \end{split}
\end{equation*} 

\medskip\noindent\smallbullet\textbf{Step 3.}  
In the parabolic-elliptic case ($\tau=0$), as $\olt \equiv 0$, there is nothing to prove. 
For $\tau>0$, the argument for the bilinear term applies unchanged here, as the steps -- involving the application of the fractional heat semigroup $\nabla K^{\alpha}_{t-s}$ and time integration -- rely solely on the pointwise structures of estimates \eqref{eq:bilinear-L-1} and \eqref{eq:bilinear-L-3}, which are analogous to \eqref{eq:bilinear-2} and \eqref{eq:1}, respectively.
Consequently, we obtain
\begin{equation}
    \label{Est:difference-L}
    \|\olt(u)(t)-\olt(u)(t_*)\|_{L^{r,\infty}} \leq  C (\tau +\tau^{1-\frac{1}{\alpha}}) \|u\|_{\X_r} \|\nabla \varphi_{0}\|_{\Y{_0}}  (t-t_*)^{1-\frac1\alpha}(t_*)^{\frac{d}{\alpha}\frac{1}{r}-\frac{3(\alpha-1)}{\alpha}},
\end{equation}
where the constant $C$ is independent of $t$, $t_*$, and $\tau$. Note that the right-hand side of \eqref{Est:difference-L} tends to zero as $\tau \to 0$.

\medskip\noindent\smallbullet\textbf{Conclusion.}  
Combining the estimates for each term yields  
\begin{equation*}
    \|u(t)-u(t_*)\|_{L^{r,\infty}}\leq   C \big[1+\big(\tau+\tau^{1-\frac{1}{\alpha}}\big) \|\nabla \varphi_{0}\|_{\Y{_0}} \big] (t-t_*)^{1-\frac{1}{\alpha}} (t_*)^{\frac{d}{\alpha}\frac{1}{r}-\frac{2\alpha-1}{\alpha}}\big[(t-t_*)^{\frac{2-\alpha}{\alpha}}+(t_*)^{\frac{2-\alpha}{\alpha}} \big],
\end{equation*}
where the constant $C$ is independent of $t$, $t_*$, and $\tau$. %
This estimate covers both the parabolic-elliptic case ($\tau = 0$) and the parabolic-parabolic case ($\tau > 0$). 
Moreover, the constant $C$ depends on $\|u_0\|_{\X_{0}}$ rather than on $\|u\|_{\X_r}$, since, as in  \Cref{Theorem1}, the solution constructed in \Cref{Prop:Spatial-Regularity} and by \eqref{eq:nabla-Kt-u0-Lr-norm} satisfies, for some $C^{\prime}>0$, $\|u\|_{\X_r} \leq   C^{\prime} \|u_0\|_{\X_{0}}$. Therefore, $C$ depends only on $u_0$, $\alpha$, $d$, and $r$.

Finally, since $f(s)=s^{\frac{2-\alpha}{\alpha}}$ is a concave function on $\R_+^*$ for $\alpha \in (1,2]$, for any  $t_*$, $t-t_* > 0$, we have
\begin{equation*}
    (t-t_*)^{\frac{2-\alpha}{\alpha}} + (t_*)^{\frac{2-\alpha}{\alpha}} \leq  2\left(\frac{(t-t_*) + t_*}{2}\right)^{\frac{2-\alpha}{\alpha}} = 2^{\frac{2(\alpha-1)}{\alpha}} t^{\frac{2-\alpha}{\alpha}},
\end{equation*}
completing the proof. 
\end{proof}

\section{\texorpdfstring{Study of the $\boldsymbol{\tau \to 0}$ limit}{Study of the τ ↘ 0 limit}}
\label{sec:Stability}

Now, we analyze the asymptotic behavior of the linear operator $\Bt$, $\tau\ge 0$, as $\tau \to 0$, which plays a central role in the stability analysis.  
\begin{lemma}[\textbf{Asymptotics of $\boldsymbol{\Bt}$}] 
    \label[lemma]{Lemma:asymptotics-of-Bt}
    Let $d \ge 2$, $\alpha \in (1,2]$, and let $u$ be the solution of either the parabolic-elliptic system \eqref{eq:parabolic-elliptic} or the parabolic-parabolic system \eqref{eq:parabolic-parabolic} satisfying the regularity estimates of \Cref{prop1-elliptic,prop1-parabolic}, respectively. Then 
    \begin{equation}
        \label{eq:Bt_limit}
        \lim_{\tau\to0} \,\,\sup_{t>0} t^{\frac{\alpha-1}{\alpha}}\left\|\left(\Bt(u)-\Bo(u)\right)(t)\right\|_{L^{\infty}}=0.
    \end{equation}
    
    Moreover, if $\alpha \neq d$, then 
    \begin{equation}
        \label{eq:BtB0_limit-Y}
        \lim_{\tau\to0} \left\|\Bt(u)-\Bo(u)+K_{t/\tau}^\alpha * \Bo(u_0)\right\|_{\Y}=0.
    \end{equation}
\end{lemma}
\begin{proof}
As we are interested in $\tau \rightarrow 0$, we assume that $0<\tau<1/2$. Moreover, we define $\eta(\tau)=\tau^{1/2}$. 
Now, we decompose $ \Bt(u)-\Bo(u)$ by splitting the time integral as follows 
\begin{multline*}
    \hspace{1.4cm} \int_0^{t(1-\eta)}\frac{1}{\tau}\nabla K_{\frac{t-s}{\tau}}^{\alpha}*u(s)\,\di{s}
    +\int_{t(1-\eta)}^t \frac{1}{\tau}\nabla K_{\frac{t-s}{\tau}}^{\alpha}*u(t)\,\di{s}-\Bo(u)(t) \\
    +\int_{t(1-\eta)}^t \frac{1}{\tau}\nabla K_{\frac{t-s}{\tau}}^{\alpha}*(u(s)-u(t))\,\di{s}\equiv J_1+J_2+J_3. \hspace{1.4cm} 
\end{multline*}

\medskip\noindent\smallbullet\textbf{Estimate of $\boldsymbol{J_1}$.} 
Using estimates \eqref{Es:nabla_K-convolution-Lpq}  and \eqref{Es:u-Lpq}, we obtain, for $d/[2(\alpha-1)]\leq   r < d/(\alpha-1)$, 
\begin{equation*}
    \begin{split}
        \|J_1(t)\|_{L^\infty} &\leq  C  \tau^{\frac{1}{\alpha} \left(\frac{d}{r}+1 \right)-1} \int_0^{t(1-\eta)} (t-s)^{- \frac{1}{\alpha} \left(\frac{d}{r}+1 \right)} s^{-\frac{2(\alpha-1)}{\alpha}+\frac{d}{\alpha}\frac{1}{r}} \,\di{s} \\
        &\leq  C  \tau^{\frac{1}{\alpha} \left(\frac{d}{r}+1 \right)-1} (1-\eta)^{\frac{1}{\alpha}} t^{\frac{1}{\alpha}}\int_0^{t(1-\eta)} (t-s)^{- \frac{1}{\alpha} \left(\frac{d}{r}+1 \right)} s^{-2+ \frac{1}{\alpha} \left(\frac{d}{r}+1 \right)} \,\di{s}, 
    \end{split}
\end{equation*}
where in the second inequality we used $s^{1/\alpha} \leq t^{1/\alpha} (1-\eta)^{1/\alpha}$. 
Now, set $a \coloneqq \frac1\alpha\left(\frac dr+1\right)$. Since $r<d/(\alpha-1)$, we have $a>1$, and 
\begin{equation*}
    \begin{split}
        \int_0^{t(1-\eta)} (t - s)^{-a} s^{a - 2} \,\di{s}
        &= \frac{t^{-1}}{(a-1)}  (t-s)^{-a+1} s^{a-1}\bigg|_0^{t(1-\eta)}\\
        &= \frac{1}{a-1}\, t^{-1}\, \eta^{1-a}(1-\eta)^{a-1}. 
    \end{split}
\end{equation*}
Consequently, recalling that $\eta=\tau^{1/2}$, 
\begin{equation*}
    \begin{split}
        \|J_1(t)\|_{L^\infty} 
        &\leq  C \tau^{\frac{1}{2}\left(\frac{d}{\alpha} \frac{1}{r} - \frac{\alpha-1}{\alpha}\right)}  t^{-\frac{\alpha-1}{\alpha}}. 
    \end{split}
\end{equation*}
\medskip\noindent\smallbullet\textbf{Estimate of $\boldsymbol{J_2}$.}  
By changing of variables $\sigma = (t-s)/\tau$ in the first integral and from \eqref{Def:B0}, we obtain
\begin{equation*}
    \begin{split}
        J_2(t)&=\int_0^{\eta t/\tau} \nabla K^{\alpha}_{\sigma}*  u(t) \di{\sigma}-\int_0^{\infty} \nabla K^{\alpha}_{\sigma} * u(t)\, \di{\sigma} =-K^{\alpha}_{\frac{t\eta}{\tau}}*\Bo(u)(t).
    \end{split}
\end{equation*}
Then, from estimates \eqref{Es:K-convolution-Lpq} and \eqref{Es:Bo-p_infty-to-X}, taking $1/p=1/r-(\alpha-1)/d$, we obtain 
\begin{equation*}
    \begin{split}
        \|J_2(t)\|_{L^\infty} 
        &\leq  C\left(\frac{\tau}{\eta}\right)^{\frac{d}{\alpha} \frac{1}{p}}t^{-\frac{\alpha-1}{\alpha}} \\ &
        = C\tau^{\frac{1}{2}\left(\frac{d}{\alpha} \frac{1}{r} - \frac{\alpha-1}{\alpha}\right)} t^{-\frac{\alpha-1}{\alpha}}.
    \end{split}
\end{equation*} 

\medskip\noindent\smallbullet\textbf{Estimate of $\boldsymbol{J_3}$.}  
From \eqref{Es:nabla_K-convolution-Lpq} and \Cref{Prop:Temporal-Regularity}, we obtain, for $d/[2(\alpha-1)]< r <  d/(\alpha-1)$, 
\begin{equation*}
    \begin{split}
        \|J_3(t)\|_{L^\infty} 
        &\leq  C \tau^{\frac{1}{\alpha} \left(\frac{d}{r}+1 \right)-1} \int_{t(1-\eta)}^t  (t-s)^{-\frac{1}{\alpha} \left(\frac{d}{r}+1 \right)} \| u(s)-u(t)\|_{L^{r,\infty}} \,\di{s}\\
        &\leq  C \tau^{\frac{d}{\alpha}\frac{1}{r}-\frac{\alpha-1}{\alpha}} t^{\frac{2-\alpha}{\alpha}} \int_{t(1-\eta)}^t  \left(t-s\right)^{- \frac{d}{\alpha} \frac{1}{r}+1-\frac{2}{\alpha}}  s^{\frac{d}{\alpha}\frac{1}{r}-\frac{2\alpha-1}{\alpha}} \,\di{s}\\
        & \leq  C \left(\tau \eta^{-1}\right)^{\frac{d}{\alpha}\frac{1}{r}-\frac{\alpha-1}{\alpha}} \eta^{\frac{\alpha-1}{\alpha}} t^{-\frac{\alpha-1}{\alpha}} \\
        &\leq  C\tau^{\frac{1}{2}\left(\frac{d}{\alpha} \frac{1}{r} - \frac{\alpha-1}{\alpha}\right)} t^{-\frac{\alpha-1}{\alpha}}.
    \end{split}
\end{equation*}
Then, combining the estimates for $J_1$, $J_2$, and $J_3$, we obtain
\begin{equation}
    \label{eq:Bt_limit-II}
    \sup_{t>0} \, t^{\frac{\alpha-1}{\alpha}} \left\| \Bt(u) - \Bo(u) \right\|_{L^\infty} \leq  C\tau^{\frac{1}{2}\left(\frac{d}{\alpha} \frac{1}{r} - \frac{\alpha-1}{\alpha}\right)}
\end{equation}
where the limit \eqref{eq:Bt_limit} follows by choosing $r$ such that $\frac{d}{\alpha} \frac{1}{r} - \frac{\alpha-1}{\alpha} > 0$. 
\medskip

Now, we prove \eqref{eq:BtB0_limit-Y}, that is,
\begin{equation*}
    \lim _{\tau \rightarrow 0} \bigg( \operatorname*{ess\,sup}_{t>0, \; x \in \Rd} \, \big(t^{\frac{\alpha-1}{\alpha}}+|x|^{\alpha-1}\big)\, |(\Bt(u)-\Bo(u)+K_{t/\tau}^\alpha * \Bo(u_0))(x,t)|\bigg)=0, 
\end{equation*}
assuming that $d\neq\alpha$. 

By the continuity of $\Bo:\X\to\Y$, the definition of the initial-data spaces, and the commutation of $\Bo$ with the fractional heat semigroup, we obtain 
\begin{equation}
    \label{KB0-in-Y0}
    \|\Bo(u_0)\|_{\Y_0} = \| \Bo(K^\alpha_{(\cdot)}*u_0)  \|_{\Y}\leq C  \|K^\alpha_{(\cdot)}*u_0  \|_{\X}=C  \|u_0 \|_{\X_0}.
\end{equation}
Hence, $\Bo(u_0) \in \Y_0$ and $\|\Bo(u_0)\|_{\Y_{0}}\leq C \|u_0\|_{\X_{0}}$. 
Consequently, applying \eqref{Es:Lpq-Ktv0} with $q=\infty$, we obtain 
\begin{equation}
    \label{estimate-KB0}
    |K^{\alpha}_{t/\tau} * \Bo(u_0)| \leq C \tau^{\frac{\alpha-1}{\alpha}} \|u_0\|_{\X_0}\, t^{-\frac{\alpha-1}{\alpha}}.
\end{equation}
 
Thus, combining \eqref{eq:Bt_limit} with \eqref{estimate-KB0} yields the temporal estimate 
\begin{equation}
    \label{eq:time-Bt_limit}
    \lim_{\tau\to0} \,\,\operatorname*{ess\,sup}_{t>0, \; x \in \Rd} t^{\frac{\alpha-1}{\alpha}} \big|\!\big(\Bt(u)-\Bo(u)+K_{t/\tau}^\alpha * \Bo(u_0)\big)(t)\big|=0.
\end{equation}
Therefore, it remains to establish the corresponding spatial estimate, 
\begin{equation*}
    \lim _{\tau \rightarrow 0} \bigg( \operatorname*{ess\,sup}_{t>0, \; x \in \Rd} \, |x|^{\alpha-1}\, |(\Bt(u)-\Bo(u)+K_{t/\tau}^\alpha * \Bo(u_0))(x,t)|\bigg)=0. 
\end{equation*}

Using \eqref{Def:B0}, \eqref{Def:K*B0} and \eqref{Def:Bt} from \Cref{Chemical-gradient-convergence}, we decompose the difference $\Bt(u)-\Bo(u)+K_{t/\tau}^\alpha * \Bo(u_0)$ as 
\begin{equation*}
    \begin{split}
        \Bt(u)-\Bo(u)+K_{t/\tau}^\alpha * \Bo(u_0)&= 
        \int_0^{t/\tau} \nabla K^{\alpha}_{\sigma}* \left(u\left(t-\tau \sigma\right)-u(t)\right) \di{\sigma} \\
         &\hspace{2cm}-\left(K_{t/\tau}^\alpha * \Bo(u(t)-u_0)\right)
        \equiv I_1+I_2.
    \end{split}
\end{equation*}

\noindent\textbf{$\bullet$ Analysis of $\boldsymbol{I_1}$.} We rewrite $I_1$ in the original variables 
\begin{equation*}
    I_1 = \int_0^{t} \frac{1}{\tau} \nabla K^{\alpha}_{\frac{t-s}{\tau}}*\left(u(s)-u(t)\right) \di{s}.
\end{equation*}
Then, using the fundamental theorem of calculus and the first equation of the fractional Keller-Segel model, we obtain 
\begin{equation*}
    I_1 = \int_{0}^{t} \int_{s}^{t} \frac{1}{\tau} \nabla K^{\alpha}_{\frac{t-s}{\tau}} * (\Lambda^{\alpha} u(\upsilon)+\nabla \cdot (u \nabla \varphi)(\upsilon)) ~ \di{\upsilon}  \di{s}. 
\end{equation*}

Then, transferring the spatial derivatives to the kernel, we decompose $I_1=I_{1,1}+I_{1,2}$, where 
\begin{align*}
    I_{1,1} &= \int_{0}^{t} \int_{s}^{t} \frac{1}{\tau} \Lambda^{\alpha} \nabla K^{\alpha}_{\frac{t-s}{\tau}} *  u(\upsilon) ~ \di{\upsilon} \di{s},  \\[0.4ex]
    I_{1,2} &= \int_{0}^{t} \int_{s}^{t} \frac{1}{\tau} \nabla \cdot \nabla K^{\alpha}_{\frac{t-s}{\tau}} * (u  \nabla \varphi)(\upsilon) ~ \di{\upsilon} \di{s}.
\end{align*}

To estimate $I_{1,1}$, we use \eqref{Es:module-u} and \eqref{Es:Lambda-nu-D-gamma_K} with $\nu+|\gamma|=\alpha+1$, to obtain 
\begin{equation*}
    \begin{split}
        |I_{1,1}(x,t)| 
        &\leq  C  \|u_0\|_{\X_{0}} 
        \bigg(\int_0^{t} \frac{1}{\tau}\!\bigg(\frac{t-s}{\tau}\!\bigg)^{-\frac{d+\alpha+1}{\alpha}\left(1-\frac{1}{p}\right)} \!
        \!\int_{s}^{t}   \upsilon^{-\frac{2(\alpha-1)}{\alpha}\left(1-\frac{1}{q}\right)} \di{\upsilon} \di{s}  \bigg) \! \\
        &\hspace{5.5cm} \bigg(\int_{\Rd} |x-y|^{-\frac{d+\alpha+1}{p}} |y|^{-\frac{2(\alpha-1)}{q}} \di{y} \bigg). 
     \end{split}
\end{equation*}
Now, we use the bound 
\begin{equation*}
    \int_{s}^{t}   \upsilon^{-\frac{2(\alpha-1)}{\alpha}\left(1-\frac{1}{q}\right)} \di{\upsilon} \leq  s^{-\frac{2(\alpha-1)}{\alpha}\left(1-\frac{1}{q}\right)} (t-s)
\end{equation*} 
and, choosing $q$ in the range $1< q<2$ and setting $p =(d+\alpha+1)/[(\alpha-1)(1 - 2q^{-1})+d]$, apply \Cref{Lemma:Integral-Estimate-t,Lemma:Integral-Estimate-x} to obtain 
\begin{equation*}
    |I_{1,1}(x,t)| \leq  C  \|u_0\|_{\X_{0}} \tau^{\frac{2(\alpha-1)}{\alpha}\frac{1}{q}+\frac{2-\alpha}{\alpha}} |x|^{-(\alpha-1)}.
\end{equation*}  

To estimate $I_{1,2}$, we first derive a pointwise bound for the product 
$u \nabla \varphi$. By \eqref{Es:module-u} with $p=2$ and  \eqref{Bound-B0-x} (parabolic-elliptic case), or  \eqref{Bound-nabla-varphi-x-2} (parabolic-parabolic case), we have
\begin{equation}
    \label{estimate-u-nabla-varphi}
    |(u \nabla \varphi)(x,\upsilon)|
    \leq  C\big(\|u_0\|_{\X_0} +\|\nabla \varphi_{0}\|_{\Y_{0}} \big) |x|^{-2(\alpha-1)} \upsilon^{-\frac{\alpha-1}{\alpha}}. 
\end{equation}
Next, integrating the above estimate in $\upsilon$ over $[s,t]$, we obtain
\begin{equation}
    \label{estimate-I12}
    \int_s^t |(u \nabla \varphi)(x,\upsilon)| \di{\upsilon}
    \leq  C \big(\|u_0\|_{\X_0} +\|\nabla \varphi_{0}\|_{\Y_{0}} \big)  |x|^{-2(\alpha-1)} s^{-\frac{\alpha-1}{\alpha}} (t-s).
\end{equation}

Substituting \eqref{estimate-I12} and \eqref{Es:Lambda-nu-D-gamma_K} with $\nu+|\gamma|=2$ and $p=(d+2)/[d-(\alpha-1)]$, into the definition of $I_{1,2}$ yields 
\begin{equation*}
    |I_{1,2}(x,t)|  \leq   C \tau^{\frac{1}{\alpha}}  \big(\|u_0\|_{\X_0} +\|\nabla \varphi_{0}\|_{\Y_{0}} \big)   \left(\int_0^{t} (t-s)^{-\frac{1}{\alpha}} s^{-\frac{\alpha-1}{\alpha}}\di{s} \right) \left(\int_{\Rd} |x-y|^{-(d-\alpha+1)} |y|^{-2(\alpha-1)} \di{y} \right).
\end{equation*}
The spatial integral converges by \Cref{Lemma:Integral-Estimate-x}, since $\alpha \neq d$, and the time integral converges by \Cref{Lemma:Integral-Estimate-t}. 
Thus, we obtain
\begin{equation*} 
    |I_{1,2}(x,t)| \leq C  \tau^{\frac{1}{\alpha}}\big(\|u_0\|_{\X_0} +\|\nabla \varphi_{0}\|_{\Y_{0}} \big)  |x|^{-(\alpha-1)}.
\end{equation*}

Combining the previous bounds, we have  
\begin{equation*}
    |I_1(x,t)| \leq  C(\tau) |x|^{-(\alpha-1)}, 
\end{equation*}
where the $\tau$-dependent constant $C(\tau)$ satisfies $\underset{\tau \to 0}{\lim} C(\tau)=0$. 
\medskip

\noindent\textbf{$\bullet$ Analysis of $\boldsymbol{I_2}$.} 
We use the mild representation of $u$ to decompose $I_2$ as
\begin{equation*}
    I_2(x,t)=-K_{t/\tau}^\alpha* \Bo\bigl((K_t^\alpha-I)u_0\bigr)+K_{t/\tau}^\alpha* \Bo\left( \int_0^t\nabla K_{t-s}^\alpha*(u\nabla\varphi)(s) \di{s} \right)=I_{2,1}+I_{2,2}.
\end{equation*}

Since $\Bo$ commutes with $K_t^\alpha$, we have
\begin{equation*}
    \begin{split}
        I_{2,1}(x,t) &=- \left( K_{t/\tau+t}^\alpha-K_{t/\tau}^\alpha \right)*\Bo(u_0) \\
        & =\int_{t/\tau}^{(1+1/\tau)t} \Lambda^\alpha K_s^\alpha*\Bo(u_0) \di{s} \\
        & =\int_{t/\tau}^{(1+1/\tau)t} \Lambda^\alpha K_{s/2}^\alpha* (K_{s/2}^\alpha*\Bo(u_0)) \di{s}. 
    \end{split}
\end{equation*}

Using $|x|^{\alpha-1}\leq |x-y|^{\alpha-1}+|y|^{\alpha-1}$ and \Cref{Lemma:Inequality-2005}, we obtain
\begin{equation*}
    \begin{split}
        &\||\cdot|^{\alpha-1} I_{2,1}(t)\|_{L^{\infty}} \\
        &\hspace{1.7cm}\leq \int_{t/\tau}^{(1+1/\tau)t} \Bigl(\||\cdot|^{\alpha-1}\Lambda^\alpha K_{s/2}^\alpha\|_{L^1} \|K_{s/2}^\alpha*\Bo(u_0)\|_{L^\infty} + \|\Lambda^\alpha K_{s/2}^\alpha\|_{L^1} \ \||\cdot|^{\alpha-1} \Bo(K_{s/2}^\alpha*u_0)\|_{L^\infty} \Bigr) \di{s}\\
        &\hspace{1.7cm}\leq C \int_{t/\tau}^{(1+1/\tau)t} \Bigl(s^{-\frac{1}{\alpha}} \|K_{s/2}^\alpha*\Bo(u_0)\|_{L^\infty} +s^{-1} \||\cdot|^{\alpha-1} \Bo(K_{s/2}^\alpha*u_0)\|_{L^\infty} \Bigr) \di{s}.
    \end{split}
\end{equation*} 
By \eqref{estimate-KB0}, we have $\|K_{s/2}^\alpha*\Bo(u_0)\|_{L^{\infty}}\leq C \|u_0\|_{\X_0}\, s^{-\frac{\alpha-1}{\alpha}}$, while \eqref{KB0-in-Y0} and the definition of $\Y_0$ yield $\||x|^{\alpha-1}K_{s/2}^\alpha*\Bo(u_0)\|_{L^{\infty}}\leq C \|u_0\|_{\X_0}$.
Consequently,
\begin{equation*}
    \begin{split}
    \||x|^{\alpha-1} I_{2,1}(x,t)\|_{L^{\infty}}
    & \leq C \|u_0\|_{\X_0} \int_{t/\tau}^{(1+1/\tau)t} s^{-1} \di{s}\\
    &\leq C \|u_0\|_{\X_0} \log(1+\tau). 
\end{split}
\end{equation*} 

It remains to estimate $I_{2,2}$. Since $\Bo=\nabla\Lambda^{-\alpha}$, we can rewrite $I_{2,2}$ as 
\begin{equation*}
    I_{2,2}=\int_0^t \nabla\nabla \Lambda^{-\alpha} K_{t/\tau+t-s}^\alpha*(u\nabla\varphi)(s)\di{s}. 
\end{equation*}
By the fractional heat equation $\partial_t K^{\alpha}_{t} =-\Lambda^{\alpha} K^{\alpha}_{t}$  and estimate \eqref{Es:Lambda-nu-D-gamma_K} with $\nu+|\gamma|=2$ and $p=(d+2)/[d-(\alpha-1)]$, we obtain, for $s>0$ and $x\neq0$,
\begin{equation*}
    |\nabla\nabla\Lambda^{-\alpha}K_s^\alpha(x)| =\left|\int_s^\infty\nabla\nabla K_\sigma^\alpha(x) \,\di{\sigma}\right| \leq C\int_s^\infty \sigma^{-1-\frac{1}{\alpha}}|x|^{-(d-\alpha+1)}\di{\sigma}. 
\end{equation*}
Hence
\begin{equation}
    \label{Es:Lambda-D2-K}
    |\nabla\nabla\Lambda^{-\alpha}K_s^\alpha(x)|\leq C s^{-\frac{1}{\alpha}}|x|^{-(d-\alpha+1)}.
\end{equation}
Substituting \eqref{estimate-u-nabla-varphi} and \eqref{Es:Lambda-D2-K}  into the definition of $I_{2,2}$ yields 
\begin{equation*}
    |I_{2,2}(x,t)|  \leq   C (\|u_0\|_{\X_{0}}+ \|\nabla \varphi_{0}\|_{\Y_{0}}) \left(\int_0^{t} (t/\tau+t-s)^{-\frac{1}{\alpha}} s^{-\frac{\alpha-1}{\alpha}}\di{s} \right) \left(\int_{\Rd} |x-y|^{-(d-\alpha+1)} |y|^{-2(\alpha-1)} \di{y} \right).
\end{equation*}
The spatial integral is bounded by $C|x|^{-(\alpha-1)}$ by \Cref{Lemma:Integral-Estimate-x}, whereas the time integral satisfies
\begin{equation*}
    \begin{split}
        \int_0^t (t/\tau+t-s)^{-\frac{1}{\alpha}} s^{-\frac{\alpha-1}{\alpha}}\di{s}
        &\leq \left(\frac{t}{\tau}\right)^{-\frac{1}{\alpha}} \int_0^t s^{-\frac{\alpha-1}{\alpha}}\di{s}\\
        &\leq C\tau^{\frac{1}{\alpha}}.
    \end{split}
\end{equation*}
Therefore, 
\begin{equation*}
    |I_{2,2}(x,t)|  \leq   C ( \|u_0\|_{\X_{0}}+ \|\nabla \varphi_{0}\|_{\Y_{0}}) \tau^{\frac{1}{\alpha}}|x|^{-(\alpha-1)}.
\end{equation*}

Combining the bounds for $|I_{2,1}(x,t)|$ and $|I_{2,2}(x,t)|$, we obtain
\begin{equation*}
    |I_2(x,t)| \leq  C(\tau) |x|^{-(\alpha-1)}, 
\end{equation*}
where the $\tau$-dependent constant $C(\tau)$ satisfies $\underset{\tau \to 0}{\lim} C(\tau)=0$. 
\medskip

Finally, the temporal estimate \eqref{eq:time-Bt_limit} with the spatial estimates for $I_1$ and $I_2$ yields \eqref{eq:BtB0_limit-Y}, and we conclude. 
\end{proof}
\medskip 
\begin{proof}[Proof of \Cref{Theorem2}] 
The proof is divided into three steps. 
First, we establish the convergence of the cell densities in $\X$ by comparing their respective fixed-point equations and exploiting the contractive structure of the nonlinear operators.
Then, in the case $d\neq\alpha$, we combine this convergence result with the asymptotic behavior of the operator $\Bt$ to establish the convergence of the chemical gradients in $\Y^{(\theta)}$. 
Finally, still assuming  $d\neq\alpha$, we characterize the initial layer by isolating the contribution arising from the discrepancy between the initial chemical gradient and its elliptic counterpart. 

\medskip\noindent\smallbullet\textbf{Convergence of $\boldsymbol{u_{p}}$ to $\boldsymbol{u_{e}}$ in $\boldsymbol{\X}$.} 
Recall that the mild formulations \eqref{eq:Mild-solution-elliptic-u} and \eqref{eq:Mild-solution-parabolic-u} correspond to equation \eqref{eq:iterative-solution} with $\tau=0$ and $\tau>0$, respectively.
Then, by \Cref{Lemma:Contraction}, the solutions $u_e$ and $u_p$ are constructed as fixed points of these formulations, involving the operators $\At$ and $\olt$ defined in \eqref{Definition-At} and \eqref{Definition-L}, respectively. 
Consequently, the $\X$-norm of the difference $u_{p}-u_{e}$ is bound by 
\begin{equation}
    \label{solution-up-ue}
    \|u_{p}-u_{e}\|_{\X} \leq   \|\At(u_{p},u_{p}) - \Ao(u_{e},u_{e})\|_\X + \|\olt(u_p)\|_\X,
\end{equation}

For simplicity, we introduce the bilinear operator 
\begin{equation*}
    \mathcal{H}(u, w)(t) = -\int_{0}^{t} \nabla K^{\alpha}_{t-s} * (u(s) w(s))  \di{s}.
\end{equation*} 
With this notation, $\At(u, v) = \mathcal{H}(u, \Bt(v))$ and $\A_0(u, v) = \mathcal{H}(u, \Bo(v))$. Then, using the bilinearity of $\mathcal{H}$, we write
\begin{equation*}
    \begin{split}
        \|\At(u_{p},u_{p})  - \A_0 (u_{e},u_{e})\|_{\X}
        &\leq   \| \mathcal{H}(u_{p}-u_{e},\Bt(u_{p}))\|_{\X}
        +\|\mathcal{H}(u_{e},\Bt(u_{p}-u_{e}))\|_{\X} \\
        &\hspace{5cm}+\|\mathcal{H}(u_{e},(\Bt-\Bo)(u_{e}))\|_{\X}.
    \end{split}
\end{equation*}
By the continuity of $\At$ (see \Cref{Lemma:Continuity-A}), it follows that
\begin{equation*}
    \|\At(u_{p},u_{p})  - \A_0 (u_{e},u_{e})\|_{\X}
    \leq   C_{\At}( \|u_{p}\|_{\X}
    +\|u_{e}\|_{\X})\|u_{p}-u_{e}\|_{\X} +\|\mathcal{H}(u_{e},(\Bt-\Bo)(u_{e}))\|_{\X},
\end{equation*}
where $C_{\At}$ is independent of $\tau$. 

Recall that, in the proof of \Cref{Theorem1}, we set $\delta=(3/2)\|u_0\|_{\X_0}$, which, under the smallness assumptions on the initial data, satisfies $\| u_0\|_{\X_{0}} < \delta<(1-2C_{\olt})/(4C_{\At})$.  Thus, by \Cref{Lemma:Contraction}, we have $\|u_{p}\|_{\X} \leq   2 \delta$ and $\|u_{e}\|_{\X} \leq   2 \delta$. 
Consequently, $C_{\At}(\|u_p\|_{\X}+\|u_e\|_{\X}) \leq 4C_{\At}\delta<1$, and therefore
\begin{equation*}
    \|\At(u_{p},u_{p})  - \A_0 (u_{e},u_{e})\|_{\X} \leq   4C_{\At} \delta \|u_{p}-u_{e}\|_{\X} + \left\|\int_{0}^{t} \nabla K_{t-s}^{\alpha} *\left(u_{e}\left(\Bo-\Bt\right) (u_{e})\right) \di{s}\right\|_{\X}.
\end{equation*}
%
Moreover, by \Cref{Continuity-L} and the bound on $\|u_p\|_{\X}$, we obtain
\begin{equation*}
    \|\olt(u_p)\|_\X\leq  2\delta  \widetilde{C}_{\olt} \tau^{\frac{\alpha-1}{\alpha}}\|\nabla \varphi_0\|_{\Y_0}. 
\end{equation*}

Substituting these estimates into \eqref{solution-up-ue} and absorbing the term involving $\|u_p-u_e\|_{\X}$, we obtain 
\begin{equation*}
    \|u_{p}-u_{e}\|_{\X} \leq   \frac{1}{1-4C_{\At} \delta} \left(\left\|\int_{0}^{t} \nabla K_{t-s}^{\alpha} *\left(u_{e}\left(\Bo-\Bt\right) (u_{e})\right) \di{s}\right\|_{\X} + 2\delta  \widetilde{C}_{\olt} \tau^{\frac{\alpha-1}{\alpha}}\|\nabla \varphi_0\|_{\Y_0}\right). 
\end{equation*}
Since $C_{\At}$, $\widetilde{C}_{\olt}$ and $\delta$ are independent of $\tau$,  the convergence $u_p \to u_e$ as $\tau  \to  0$ follows once we show 
\begin{equation*}
    \lim _{\tau \rightarrow 0}\left\|\int_{0}^{t} \nabla K_{t-s}^{\alpha} *\left(u_{e}\left(\Bo-\Bt\right) (u_{e})\right) \di{s}\right\|_{\X}=0.  
\end{equation*} 
To this end, using the decay estimate of $u_e$, given by \eqref{Es:module-u}, we deduce that, for $1 \leq  p \leq  \infty$, 
\begin{equation*}
    |u_{e}(\Bo-\Bt)(u_{e})|(x,t) \leq   \|u_{e}\|_\X \Bigl(\sup_{t>0} t^{\frac{\alpha-1}{\alpha}} \|\Bt(u_{e})-\Bo(u_{e})(t)\|_{L^{\infty}}\Bigr)\, |x|^{-\frac{2(\alpha-1)}{p}}t^{\frac{2(\alpha-1)}{\alpha}\left(-\frac{3}{2}+\frac{1}{p}\right)}.  
\end{equation*}
This inequality is analogous to \eqref{geral-inequality}.
Then, arguing as in the proof of \Cref{Lemma:Continuity-A}, we obtain
\begin{equation*} 
    \left\|\int_{0}^{t} \nabla K_{t-s}^{\alpha} *\left(u_{e}\left(\Bo-\Bt\right) (u_{e})\right) \di{s}\right\|_{\X} \leq   C\|u_{e}\|_\X \Bigl(\sup_{t>0}{t^{\frac{\alpha-1}{\alpha}}}\|\Bt(u_e)-\Bo(u_e)(t)\|_{L^{\infty}}\Bigr). 
\end{equation*}

Choosing $\epsilon^\prime>0$ sufficiently small so that the regularity assumptions of \Cref{Lemma:asymptotics-of-Bt} are satisfied by $u_e$, we deduce from \eqref{eq:Bt_limit} that the right-hand side vanishes as $\tau \to 0$. Hence $\|u_p-u_e\|_{\X}\to0$ as $\tau \to  0$. 

The preceding estimates also provide a quantitative rate of convergence.
Indeed, for every $\kappa\in(0,1/2)$,
\begin{equation*}
    \|u_p-u_e\|_{\X} \leq C_\kappa \left(\tau^{\kappa\frac{\alpha-1}{\alpha}} +\tau^{\frac{\alpha-1}{\alpha}} \right).
\end{equation*}
Since $0<\tau<1$ and $0<\kappa<1$, it follows that 
\begin{equation}
    \label{Decay-delta-u-mu}
    \|u_p-u_e\|_{\X}\leq C_\kappa \tau^{\kappa\frac{\alpha-1}{\alpha}}
\end{equation}
for every $\kappa\in(0,1/2)$ and sufficiently small $\tau>0$.  

\medskip\noindent\smallbullet\textbf{Convergence of $\boldsymbol{\nabla \varphi_{p}}$ to $\boldsymbol{\nabla \varphi_{e}}$ in $\boldsymbol{\Y^{(\theta)}}$.} 
We now assume that $d\neq\alpha$. 
The gradients $\nabla \varphi_e$ and $\nabla \varphi_p$ are determined by the corresponding cell densities through the mild formulations \eqref{eq:Mild-solution-elliptic-phi} and \eqref{eq:Mild-solution-parabolic-phi}, respectively. 
Then, the $\Y^{(\theta)}$-norm of $\nabla \varphi_p - \nabla \varphi_e$ satisfies  
\begin{equation}
    \label{diference-solution-nabla-phi}
    \| \nabla \varphi_{p}-\nabla \varphi_{e}\|_{\Y^{(\theta)}} 
    \leq  \|K^{\alpha}_{t/\tau}* \nabla \varphi_0\|_{\Y^{(\theta)}}+\|\Bt(u_p)-\Bo(u_e) \|_{\Y^{(\theta)}}. 
\end{equation}

Combining estimates \eqref{Estimate-K-nabla-varphi-0-t} and \eqref{Bound-nabla-varphi0}, we obtain
\begin{equation*}
    |K^{\alpha}_{t/\tau} * \nabla \varphi_{0}| \leq C \tau^{(1-\theta)\frac{\alpha-1}{\alpha}} \|\nabla \varphi_{0}\|_{\Y{_0}} t^{-(1-\theta)\frac{\alpha-1}{\alpha}}|x|^{-\theta(\alpha-1)}.
\end{equation*}
Hence,
\begin{equation}
    \label{Bound-nabla-varphi0-II}
    \|K^{\alpha}_{t/\tau}* \nabla \varphi_0\|_{\Y^{(\theta)}} \leq \tau^{(1-\theta)\frac{\alpha-1}{\alpha}} \|\nabla \varphi_{0}\|_{\Y_{0}} \underset{\tau \to 0}{\longrightarrow} 0, 
\end{equation}
for every $\theta\in[0,1)$. 

Next,  we decompose the second term in RHS of \eqref{diference-solution-nabla-phi} as follows 
\begin{equation*}
   \|\Bt(u_p)-\Bo(u_e) \|_{\Y^{(\theta)}}\leq \|\Bt(u_p-u_e) \|_{\Y^{(\theta)}}+\|\Bt(u_e)-\Bo(u_e) \|_{\Y^{(\theta)}}.
\end{equation*}
By \Cref{Lemma:Bt0-L-infty} and estimate \eqref{Bound-Bt-x-2}, we obtain 
\begin{equation*}
    |\Bt(u_p-u_e)| \leq C \|u_{p} - u_{e}\|_{\X} t^{-(1-\theta)\frac{\alpha-1}{\alpha}}|x|^{-\theta(\alpha-1)},
\end{equation*}
with $C$ independent of $\tau$, $u_{p}$, and $u_{e}$.  
Thus, the convergence established in the previous step yields 
\begin{equation}
    \label{Bo-convergence}
    \lim _{\tau \rightarrow 0}  \|\Bt(u_p-u_e)\|_{\Y^{(\theta)}} =0. 
\end{equation}
Moreover, \eqref{Decay-delta-u-mu} gives
\begin{equation}
    \label{Bo-convergence-rate}
    \|\Bt(u_p-u_e)\|_{\Y^{(\theta)}} \leq C_\kappa \tau^{\kappa \frac{\alpha-1}{\alpha}}, 
\end{equation}
for every $\kappa\in(0,1/2)$.

To estimate the remaining term, we set
\begin{equation*}
    S_\tau:=\operatorname*{ess\,sup}_{t>0, \; x \in \Rd} |x|^{\alpha-1}|(\Bt(u_{e})-\Bo(u_{e}))(x,t)|.
\end{equation*}
Note that 
\begin{equation*}
    S_\tau \leq \operatorname*{ess\,sup}_{t>0, \; x \in \Rd}|x|^{\alpha-1}\left( |\Bo(u_e)(x,t)|+|\Bt(u_e)(x,t)|\right).
\end{equation*}
Then, using estimates \eqref{Bound-B0-x} and \eqref{Bound-Bt-x-2}, we obtain that 
\begin{equation*}
    S_\tau\leq C\|u_e\|_{\X}, 
\end{equation*}
and therefore $S_\tau$ is uniformly bounded with respect to $\tau$.

Moreover, from \Cref{Lemma:asymptotics-of-Bt} we have that 
\begin{equation*}
    T_\tau=\operatorname*{ess\,sup}_{t>0}  t^{\frac{\alpha-1}{\alpha}}\left\|(\Bt(u_e)-\Bo(u_e))(t)\right\|_{L^{\infty}}\underset{\tau \to 0}{\longrightarrow} 0.
\end{equation*}
Then, since $T_\tau\to 0$ as $\tau \to 0$ and $S_\tau$ is uniformly bounded, we obtain
\begin{equation}
    \label{eq:Bt_limit-Y_theta}
    \|\Bt(u_e)-\Bo(u_e)\|_{\Y^{(\theta)}} \leq T_\tau^{1-\theta} S_\tau^\theta \underset{\tau \to 0}{\longrightarrow} 0.
\end{equation}
Therefore, combining \eqref{Bound-nabla-varphi0-II}, \eqref{Bo-convergence}, and \eqref{eq:Bt_limit-Y_theta} in \eqref{diference-solution-nabla-phi}, we conclude that
\begin{equation*}
    \lim_{\tau\to0}
    \|\nabla\varphi_p-\nabla\varphi_e\|_{\Y^{(\theta)}}=0,
\end{equation*}
thereby completing the proof of \Cref{Theorem2(a)}.
\medskip
 
Next, to record the quantitative rate in the $\Y^{(\theta)}$-norm, we consider \eqref{Bound-nabla-varphi0-II}, \eqref{Bo-convergence-rate}, and \eqref{eq:Bt_limit-Y_theta}, together with \eqref{eq:Bt_limit-II}, to obtain
\begin{equation*}
    \|\nabla\varphi_p-\nabla\varphi_e\|_{\Y^{(\theta)}}  \leq C_\kappa \left(\tau^{(1-\theta)\frac{\alpha-1}{\alpha}} +\tau^{\kappa \frac{\alpha-1}{\alpha}} +\tau^{\kappa(1-\theta)\frac{\alpha-1}{\alpha}}\right).
\end{equation*}
Since $0<\tau<1$, $0<\kappa<1$, and $0<1-\theta\leq1$, the smallest exponent of $\tau$ is $\kappa(1-\theta)(\alpha-1)/\alpha$. Consequently, 
\begin{equation*}
    \|\nabla\varphi_p-\nabla\varphi_e\|_{\Y^{(\theta)}}  \leq C_{\kappa,\theta}\tau^{(1-\theta)\kappa\frac{\alpha-1}{\alpha}}, 
\end{equation*}
for every $\kappa\in (0,1/2)$, $\theta \in [0,1)$, and sufficiently small $\tau>0$. 
This completes the proof of \Cref{Theorem2(b)}.

\medskip\noindent\smallbullet\textbf{Initial-layer characterization.} 
We recall that $h_0=\nabla \varphi_0-\Bo(u_0)$ and use the mild representations of the chemical gradients to obtain
\begin{equation*}
    \begin{split}
        \nabla \varphi_{p}-\nabla \varphi_{e}
        & =  K^{\alpha}_{t/\tau}* h_0+\Bt(u_p)-\Bo(u_e) +K^{\alpha}_{t/\tau}*\Bo(u_0) \\
        & =  K^{\alpha}_{t/\tau}* h_0+\Bt(u_p-u_e) + \Bt(u_e)-\Bo(u_e) + K^{\alpha}_{t/\tau}*\Bo(u_0). 
    \end{split}
\end{equation*}
Then, 
\begin{equation*}
    \| \nabla \varphi_{p}-\nabla \varphi_{e}-K^{\alpha}_{t/\tau}* h_0\|_{\Y} 
    \leq  \|\Bt(u_p-u_e)\|_{\Y}+\|\Bt(u_e)-\Bo(u_e) + K^{\alpha}_{t/\tau}*\Bo(u_0)  \|_{\Y}. \\ 
\end{equation*}
By \Cref{Lemma:Bt0-L-infty} and estimate \eqref{Bound-Bt-x-2}, the operator $\Bt:\X\to\Y$ is uniformly bounded in $\tau$. Thus, the convergence of the cell densities established in the first step yields 
\begin{equation*}
    \|\Bt(u_p-u_e)\|_{\Y} \leq C\|u_p-u_e\|_{\X} \underset{\tau\to0}{\longrightarrow}0.
\end{equation*} 
The remaining term vanishes as $\tau\to0$ by \eqref{eq:BtB0_limit-Y}, completing the proof.

\end{proof}
\begin{remark}[\textbf{Convergence in stronger topologies}]
The convergence in \Cref{Theorem2} can also be strengthened under additional assumptions on the initial datum. More precisely, adapting the argument of \citet*[Theorem~4.2]{Biler-On-parabolic-elliptic-limit-doubly-parabolic} to the present fractional setting, we obtain the following. Let $\mathcal{V}$ be a shift-invariant Banach space of local measures and assume, in addition to the hypotheses of \Cref{Theorem2}, that $u_0\in\X_0\cap\mathcal{V}$ and that $\|u_0\|_{\X_0}$ is sufficiently small. Then the corresponding parabolic-elliptic and parabolic-parabolic solutions satisfy
\begin{equation*}
    \sup_{t>0} \|u_e(t)\|_{\mathcal{V}}+\sup_{t>0} \|u_p(t)\|_{\mathcal{V}} <\infty,
\end{equation*}
and
\begin{equation*}
    \lim_{\tau \to 0} \sup_{t>0} \|u_p(t)-u_e(t)\|_{\mathcal{V}} =0.
\end{equation*}
The same conclusion holds for $\mathcal{V}=L^1(\Rd)$ when $u_0\geq0$; for signed initial data, one additionally requires $\|u_0\|_{L^1}$ to be sufficiently small.

Indeed, the key estimate in the proof of \citet*{Biler-On-parabolic-elliptic-limit-doubly-parabolic} remains valid in the present fractional setting. Using the defining properties of $\mathcal{V}$ together with estimate \eqref{Es:general-derivative-K-Lpq} and \Cref{Lemma:Bt0-L-infty,Lemma:Integral-Estimate-t}, we obtain
\begin{equation*}
   \|\At(v,u)(t)\|_{\mathcal{V}} \leq   C \Bigl(\sup_{t>0} \|v(t)\|_{\mathcal{V}}\Bigr) \|u\|_{\X}.  
\end{equation*} 
Similarly, using \eqref{Estimate-K-nabla-varphi-0-t} to control the contribution of the initial chemical gradient, we obtain
\begin{equation*}
    \|\olt(v)(t)\|_{\mathcal{V}} \leq C\tau^{\frac{\alpha-1}{\alpha}} \|\nabla\varphi_0\|_{\Y_0} \left(\sup_{s>0}\|v(s)\|_{\mathcal{V}}\right),
\end{equation*}
where, in both estimates, $C>0$ depends only on $\mathcal{V}$, $d$, and $\alpha$.
The remainder of the argument follows as in the proof of \citet*[Theorem~4.2]{Biler-On-parabolic-elliptic-limit-doubly-parabolic}.

In particular, taking $\mathcal{V}=L^p(\Rd)$, $1<p\leq\infty$, yields uniform-in-time convergence in $L^p(\Rd)$; for $p=\infty$, the convergence is uniform in both space and time.
\end{remark}

\section*{Acknowledgments}

CA was financed by the São Paulo Research Foundation, FAPESP-Brazil grant 2024/17350-9. GP was partially supported by CNPq-Brazil grant 304269/2026-3.

\printbibliography

@article{KS-Review-2020,
AUTHOR = {Arumugam, Gurusamy and Tyagi, Jagmohan},
     TITLE = {Keller-{S}egel chemotaxis models: A review},
   JOURNAL = {Acta Appl. Math.},
  FJOURNAL = {Acta Applicandae Mathematicae},
    VOLUME = {171},
      YEAR = {2021},
     PAGES = {Paper No. 6, 82},
      ISSN = {0167-8019},
   MRCLASS = {92C17 (35A01 35B44 35D30 35K40 65M06 65M08)},
  MRNUMBER = {4188348},
       DOI = {10.1007/s10440-020-00374-2},
       URL = {https://doi.org/10.1007/s10440-020-00374-2},
}

@article{Biler-On-parabolic-elliptic-limit-doubly-parabolic,
    AUTHOR = {Biler, Piotr and Brandolese, Lorenzo},
     TITLE = {On the parabolic-elliptic limit of the doubly parabolic
              {K}eller-{S}egel system modelling chemotaxis},
   JOURNAL = {Studia Math.},
  FJOURNAL = {Studia Mathematica},
    VOLUME = {193},
      YEAR = {2009},
    NUMBER = {3},
     PAGES = {241--261},
      ISSN = {0039-3223,1730-6337},
   MRCLASS = {35K45 (35B25 35B45 35K57 92C17)},
  MRNUMBER = {2515582},
MRREVIEWER = {Lubomira\ G.\ Softova},
       DOI = {10.4064/sm193-3-2},
       URL = {https://doi.org/10.4064/sm193-3-2},
}

@article {Biler-fractional-2017,
    AUTHOR = {Biler, Piotr and Cie\'{s}lak, Tomasz and Karch, Grzegorz and Zienkiewicz, Jacek},
     TITLE = {Local criteria for blowup in two dimensional chemotaxis models},
   JOURNAL = {Discrete Contin. Dyn. Syst.},
  FJOURNAL = {Discrete and Continuous Dynamical Systems. Series A},
    VOLUME = {37},
      YEAR = {2017},
    NUMBER = {4},
     PAGES = {1841--1856},
      ISSN = {1078-0947},
   MRCLASS = {92C17 (35B44 35M31 35R11)},
  MRNUMBER = {3640577},
       DOI = {10.3934/dcds.2017077},
       URL = {https://doi.org/10.3934/dcds.2017077},
}

@article{Bournaveas-2010-one-dimensional-fractional,
AUTHOR = {Bournaveas, Nikolaos and Calvez, Vincent},
     TITLE = {The one-dimensional {K}eller-{S}egel model with fractional diffusion of cells},
   JOURNAL = {Nonlinearity},
  FJOURNAL = {Nonlinearity},
    VOLUME = {23},
      YEAR = {2010},
    NUMBER = {4},
     PAGES = {923--935},
      ISSN = {0951-7715},
   MRCLASS = {35R11 (35A20 35B44 92C37)},
  MRNUMBER = {2608595},
       DOI = {10.1088/0951-7715/23/4/009},
       URL = {https://doi.org/10.1088/0951-7715/23/4/009},
}

@article{Jan-2017,
AUTHOR = {Burczak, Jan and Granero-Belinch\'{o}n, Rafael},
     TITLE = {Boundedness and homogeneous asymptotics for a fractional logistic {K}eller-{S}egel equations},
   JOURNAL = {Discrete Contin. Dyn. Syst. Ser. S},
  FJOURNAL = {Discrete and Continuous Dynamical Systems. Series S},
    VOLUME = {13},
      YEAR = {2020},
    NUMBER = {2},
     PAGES = {139--164},
      ISSN = {1937-1632},
   MRCLASS = {35R11 (35B65 35Q92 35S10 92C17)},
  MRNUMBER = {4043686},
       DOI = {10.3934/dcdss.2020008},
       URL = {https://doi.org/10.3934/dcdss.2020008},
}

@article {Childress,
    AUTHOR = {Childress, S. and Percus, J. K.},
     TITLE = {Nonlinear aspects of chemotaxis},
   JOURNAL = {Math. Biosci.},
  FJOURNAL = {Mathematical Biosciences},
    VOLUME = {56},
      YEAR = {1981},
    NUMBER = {3-4},
     PAGES = {217--237},
      ISSN = {0025-5564,1879-3134},
   MRCLASS = {92A09 (35K55)},
  MRNUMBER = {632161},
MRREVIEWER = {John\ J.\ Tyson},
       DOI = {10.1016/0025-5564(81)90055-9},
       URL = {https://doi.org/10.1016/0025-5564(81)90055-9},
}

@article{Escudero-2006-Fractional-model,
 AUTHOR = {Escudero, Carlos},
     TITLE = {The fractional {K}eller-{S}egel model},
   JOURNAL = {Nonlinearity},
  FJOURNAL = {Nonlinearity},
    VOLUME = {19},
      YEAR = {2006},
    NUMBER = {12},
     PAGES = {2909--2918},
      ISSN = {0951-7715},
   MRCLASS = {35K45 (35K55 92C15 92C17)},
  MRNUMBER = {2273765},
       DOI = {10.1088/0951-7715/19/12/010},
       URL = {https://doi.org/10.1088/0951-7715/19/12/010},
}

@article{Estrada-Rodriguez-2018,
    AUTHOR = {Estrada-Rodriguez, Gissell and Gimperlein, Heiko and Painter, Kevin J.},
     TITLE = {Fractional {P}atlak-{K}eller-{S}egel equations for chemotactic
              superdiffusion},
   JOURNAL = {SIAM J. Appl. Math.},
  FJOURNAL = {SIAM Journal on Applied Mathematics},
    VOLUME = {78},
      YEAR = {2018},
    NUMBER = {2},
     PAGES = {1155--1173},
      ISSN = {0036-1399},
   MRCLASS = {92C17 (26A33 35K40 35Q92 35R11)},
  MRNUMBER = {3784126},
MRREVIEWER = {Robert Willie},
       DOI = {10.1137/17M1142867},
       URL = {https://doi.org/10.1137/17M1142867},
}

@book {Table-of-integrals,
    AUTHOR = {Gradshteyn, I. S. and Ryzhik, I. M.},
     TITLE = {Table of integrals, series, and products},
   EDITION = {Eighth},
   EDITION = {seventh},
      NOTE = {Translated from the Russian,
              Translation edited and with a preface by Daniel Zwillinger and
              Victor Moll},
 PUBLISHER = {Elsevier/Academic Press, Amsterdam},
      YEAR = {2015},
     PAGES = {xlvi+1133},
      ISBN = {978-0-12-384933-5},
   MRCLASS = {00A22 (33-00)},
  MRNUMBER = {3307944},
}

@book{Grafakos-Classical-Fourier-analysis,
      author        = {Grafakos, Loukas},
      title         = {Classical Fourier analysis; 2nd ed.},
      publisher     = {Springer},
      address       = {Dordrecht},
      series        = {Graduate Texts in Mathematics},
      year          = {2008},
      url           = {https://cds.cern.ch/record/1621209},
}

@book{Guo-2015-Partial-Differential-Equations,
   AUTHOR = {Guo, Boling and Pu, Xueke and Huang, Fenghui},
     TITLE = {Fractional partial differential equations and their numerical solutions},
      NOTE = {Originally published by Science Press in 2011},
 PUBLISHER = {World Scientific Publishing Co. Pte. Ltd., Hackensack, NJ},
      YEAR = {2015},
     PAGES = {x+336},
      ISBN = {978-981-4667-04-3},
   MRCLASS = {35-02 (35R11 65-02 65M06)},
  MRNUMBER = {3380802},
MRREVIEWER = {Kai Diethelm},
       DOI = {10.1142/9543},
       URL = {https://doi.org/10.1142/9543},
}

@article {stability-2025,
    AUTHOR = {He, Jing and Jiang, Ziwen and Wang, Lizhen},
     TITLE = {Existence and stability for the {C}auchy problems of nonlocal
              {K}eller-{S}egel equations in pseudomeasure space},
   JOURNAL = {Math. Methods Appl. Sci.},
  FJOURNAL = {Mathematical Methods in the Applied Sciences},
    VOLUME = {48},
      YEAR = {2025},
    NUMBER = {12},
     PAGES = {12331--12348},
      ISSN = {0170-4214,1099-1476},
   MRCLASS = {92C17 (35S05 46E35)},
  MRNUMBER = {4930845},
MRREVIEWER = {Feng\ Dai},
       DOI = {10.1002/mma.11030},
       URL = {https://doi.org/10.1002/mma.11030},
}

@article {Horstmann03from1970,
    AUTHOR = {Horstmann, Dirk},
     TITLE = {From 1970 until present: the {K}eller-{S}egel model in chemotaxis and its consequences. {I}},
   JOURNAL = {Jahresber. Deutsch. Math.-Verein.},
  FJOURNAL = {Jahresbericht der Deutschen Mathematiker-Vereinigung},
    VOLUME = {105},
      YEAR = {2003},
    NUMBER = {3},
     PAGES = {103--165},
      ISSN = {0012-0456},
   MRCLASS = {35K57 (35B30 35J20 35J60 92C17)},
  MRNUMBER = {2013508},
}

@article{Keller1970Initiation,
  AUTHOR = {Keller, Evelyn F. and Segel, Lee A.},
     TITLE = {Initiation of slime mold aggregation viewed as an instability},
   JOURNAL = {J. Theoret. Biol.},
  FJOURNAL = {Journal of Theoretical Biology},
    VOLUME = {26},
      YEAR = {1970},
    NUMBER = {3},
     PAGES = {399--415},
      ISSN = {0022-5193},
   MRCLASS = {92C17 (35Q92 82C24 92C45)},
  MRNUMBER = {3925816},
       DOI = {10.1016/0022-5193(70)90092-5},
       URL = {https://doi.org/10.1016/0022-5193(70)90092-5},
}

@article {Kurokiba-Singular-limit-I,
    AUTHOR = {Kurokiba, Masaki and Ogawa, Takayoshi},
     TITLE = {Singular limit problem for the {K}eller-{S}egel system and
              drift-diffusion system in scaling critical spaces},
   JOURNAL = {J. Evol. Equ.},
  FJOURNAL = {Journal of Evolution Equations},
    VOLUME = {20},
      YEAR = {2020},
    NUMBER = {2},
     PAGES = {421--457},
      ISSN = {1424-3199,1424-3202},
   MRCLASS = {35K45 (35B30 35B65 35K59)},
  MRNUMBER = {4105106},
       DOI = {10.1007/s00028-019-00527-3},
       URL = {https://doi.org/10.1007/s00028-019-00527-3},
}

@article {Kurokiba-Singular-limit-II,
    AUTHOR = {Kurokiba, Masaki and Ogawa, Takayoshi},
     TITLE = {Singular limit problem for the two-dimensional
              {K}eller-{S}egel system in scaling critical space},
   JOURNAL = {J. Differential Equations},
  FJOURNAL = {Journal of Differential Equations},
    VOLUME = {269},
      YEAR = {2020},
    NUMBER = {10},
     PAGES = {8959--8997},
      ISSN = {0022-0396,1090-2732},
   MRCLASS = {35K45 (35B65 35K59 35Q60)},
  MRNUMBER = {4114958},
       DOI = {10.1016/j.jde.2020.06.012},
       URL = {https://doi.org/10.1016/j.jde.2020.06.012},
}

@article {Maximal-regularity-and-a-singular-limit-problem-I,
    AUTHOR = {Kurokiba, Masaki and Ogawa, Takayoshi},
     TITLE = {Maximal regularity and a singular limit problem for the
              {P}atlak-{K}eller-{S}egel system in the scaling critical space
              involving {$BMO$}},
   JOURNAL = {Partial Differ. Equ. Appl.},
  FJOURNAL = {Partial Differential Equations and Applications},
    VOLUME = {3},
      YEAR = {2022},
    NUMBER = {1},
     PAGES = {Paper No. 3, 56},
      ISSN = {2662-2963,2662-2971},
   MRCLASS = {35K58 (30H25 30H35 35B25 35B65 35Q92)},
  MRNUMBER = {4351149},
       DOI = {10.1007/s42985-021-00134-3},
       URL = {https://doi.org/10.1007/s42985-021-00134-3},
}

@book{Recent-developments-Navier-Stokes-BOOK,
    AUTHOR = {Lemari\'e-Rieusset, Pierre Gilles},
     TITLE = {Recent developments in the {N}avier-{S}tokes problem},
    SERIES = {Chapman \& Hall/ CRC Research Notes in Mathematics},
    VOLUME = {431},
 PUBLISHER = {Chapman \& Hall/CRC, Boca Raton, FL},
      YEAR = {2002},
     PAGES = {xiv+395},
      ISBN = {1-58488-220-4},
   MRCLASS = {35Q30 (46N20 76D03 76D05)},
  MRNUMBER = {1938147},
MRREVIEWER = {Joel\ David\ Avrin},
       DOI = {10.1201/9781420035674},
       URL = {https://doi.org/10.1201/9781420035674},
}

@article {Small-data-parabolic-parabolic-and-parabolic-elliptic,
    AUTHOR = {Lemari\'e-Rieusset, Pierre Gilles},
     TITLE = {Small data in an optimal {B}anach space for the
              parabolic-parabolic and parabolic-elliptic {K}eller-{S}egel
              equations in the whole space},
   JOURNAL = {Adv. Differential Equations},
  FJOURNAL = {Advances in Differential Equations},
    VOLUME = {18},
      YEAR = {2013},
    NUMBER = {11-12},
     PAGES = {1189--1208},
      ISSN = {1079-9389},
   MRCLASS = {35K45 (35A01 35B35 35K57 35M31)},
  MRNUMBER = {3129022},
       URL = {http://projecteuclid.org/euclid.ade/1378327383},
}

@article{Hardy-Littlewood-Sobolev,
 ISSN = {0003486X, 19398980},
 author = {Elliott H. Lieb},
 journal = {Annals of Mathematics},
 number = {2},
 pages = {349--374},
 publisher = {[Annals of Mathematics, Trustees of Princeton University on Behalf of the Annals of Mathematics, Mathematics Department, Princeton University]},
 title = {Sharp Constants in the Hardy-Littlewood-Sobolev and Related Inequalities},
 urldate = {2026-11-14},
 volume = {118},
 year = {1983}
}

@article{Miao-2008-Well-posedness,
	AUTHOR = {Miao, Changxing and Yuan, Baoquan and Zhang, Bo},
     TITLE = {Well-posedness of the {C}auchy problem for the fractional power dissipative equations},
   JOURNAL = {Nonlinear Anal.},
  FJOURNAL = {Nonlinear Analysis. Theory, Methods \& Applications. An International Multidisciplinary Journal},
    VOLUME = {68},
      YEAR = {2008},
    NUMBER = {3},
     PAGES = {461--484},
      ISSN = {0362-546X},
   MRCLASS = {35K55 (35B30 35K15)},
  MRNUMBER = {2372358},
       DOI = {10.1016/j.na.2006.11.011},
       URL = {https://doi.org/10.1016/j.na.2006.11.011},
}

@article {The-fast-signal-diffusion-limit,
    AUTHOR = {Mizukami, Masaaki},
     TITLE = {The fast signal diffusion limit in a {K}eller-{S}egel system},
   JOURNAL = {J. Math. Anal. Appl.},
  FJOURNAL = {Journal of Mathematical Analysis and Applications},
    VOLUME = {472},
      YEAR = {2019},
    NUMBER = {2},
     PAGES = {1313--1330},
      ISSN = {0022-247X,1096-0813},
   MRCLASS = {35K51 (35B25 35M33)},
  MRNUMBER = {3906426},
       DOI = {10.1016/j.jmaa.2018.11.077},
       URL = {https://doi.org/10.1016/j.jmaa.2018.11.077},
}

@article {Maximal-regularity-and-a-singular-limit-problem-II,
    AUTHOR = {Ogawa, Takayoshi and Suguro, Takeshi},
     TITLE = {Maximal regularity of the heat evolution equation on spatial
              local spaces and application to a singular limit problem of
              the {K}eller-{S}egel system},
   JOURNAL = {Math. Ann.},
  FJOURNAL = {Mathematische Annalen},
    VOLUME = {387},
      YEAR = {2023},
    NUMBER = {1-2},
     PAGES = {389--431},
      ISSN = {0025-5831,1432-1807},
   MRCLASS = {35K57 (35K05 58J35)},
  MRNUMBER = {4631051},
MRREVIEWER = {Mariusz\ Ciesielski},
       DOI = {10.1007/s00208-022-02469-7},
       URL = {https://doi.org/10.1007/s00208-022-02469-7},
}

@book{book-base,
   AUTHOR = {Perthame, Beno\^{i}t},
     TITLE = {Transport equations in biology},
    SERIES = {Frontiers in Mathematics},
 PUBLISHER = {Birkh\"{a}user Verlag, Basel},
      YEAR = {2007},
     PAGES = {x+198},
      ISBN = {978-3-7643-7841-7},
   MRCLASS = {35-02 (35Q80 92C17 92C50 92D25)},
  MRNUMBER = {2270822},
MRREVIEWER = {Reinhard Illner},
}

@article {Stability-property-of-the-two-dimensional,
    AUTHOR = {Raczy\'nski, Andrzej},
     TITLE = {Stability property of the two-dimensional {K}eller-{S}egel
              model},
   JOURNAL = {Asymptot. Anal.},
  FJOURNAL = {Asymptotic Analysis},
    VOLUME = {61},
      YEAR = {2009},
    NUMBER = {1},
     PAGES = {35--59},
      ISSN = {0921-7134,1875-8576},
   MRCLASS = {35K45 (35B35 35K57 92C17)},
  MRNUMBER = {2483520},
MRREVIEWER = {Lucilla\ Corrias},
       DOI = {10.3233/asy-2008-0907},
       URL = {https://doi.org/10.3233/asy-2008-0907},
}

@article {inequality-2005,
    AUTHOR = {Schonbek, Maria and Schonbek, Tomas},
     TITLE = {Moments and lower bounds in the far-field of solutions to
              quasi- geostrophic flows},
   JOURNAL = {Discrete Contin. Dyn. Syst.},
  FJOURNAL = {Discrete and Continuous Dynamical Systems. Series A},
    VOLUME = {13},
      YEAR = {2005},
    NUMBER = {5},
     PAGES = {1277--1304},
      ISSN = {1078-0947,1553-5231},
   MRCLASS = {35Q35 (35B40 76B03)},
  MRNUMBER = {2166670},
       DOI = {10.3934/dcds.2005.13.1277},
       URL = {https://doi.org/10.3934/dcds.2005.13.1277},
}

@book{PDE-Models,
   AUTHOR = {Triebel, Hans},
     TITLE = {P{DE} models for chemotaxis and hydrodynamics in supercritical
              function spaces},
    SERIES = {EMS Series of Lectures in Mathematics},
 PUBLISHER = {European Mathematical Society (EMS), Z\"{u}rich},
      YEAR = {2017},
     PAGES = {x+130},
      ISBN = {978-3-03719-172-9},
   MRCLASS = {35-02 (35Q35 35Q92 42B35 46E35 76D05 92C17)},
  MRNUMBER = {3642486},
MRREVIEWER = {Reinhard Redlinger},
       DOI = {10.4171/172},
       URL = {https://doi.org/10.4171/172},
}

\end{document}